\pdfoutput=1
\documentclass[11pt,reqno]{amsart}
\usepackage[T1]{fontenc}
\usepackage[utf8]{inputenc}
\usepackage{lmodern}
\usepackage[margin=1in]{geometry}
\usepackage{amsmath,amssymb,amsthm,mathtools}
\usepackage{enumitem}
\usepackage{booktabs,array,longtable}
\usepackage[hidelinks]{hyperref}
\numberwithin{equation}{section}
\theoremstyle{plain}
\newtheorem{theorem}{Theorem}[section]
\newtheorem{lemma}[theorem]{Lemma}
\newtheorem{proposition}[theorem]{Proposition}

\theoremstyle{definition}
\newtheorem{definition}[theorem]{Definition}
\newtheorem{remark}[theorem]{Remark}
\newtheorem{example}[theorem]{Example}
\newcommand{\Z}{\mathbb{Z}}
\newcommand{\Q}{\mathbb{Q}}
\newcommand{\R}{\mathbb{R}}
\newcommand{\N}{\mathbb{N}}

\newcommand{\coef}[2]{[#1]\,#2}
\newcommand{\nadj}{\not\sim}
\newcommand{\Step}[1]{\smallskip\noindent\textbf{Step #1.}\ }
\newcommand{\EXT}[1]{\textsf{[EXT~#1]}}

\usepackage{microtype}
\makeatletter
\renewcommand\paragraph{\@startsection{paragraph}{4}{\z@}{.6\baselineskip}{-.5em}{\normalfont\itshape}}
\makeatother
\usepackage{url}
\usepackage{tikz}
\newcommand{\CLAW}{\unskip}\newcommand{\NET}{\unskip}\newcommand{\ALPHA}{\unskip}
\newcommand{\hCLAW}{\unskip}\newcommand{\hNET}{\unskip}\newcommand{\hALPHA}{\unskip}
\newcommand{\hCONN}{\unskip}\newcommand{\hDOM}{\unskip}\newcommand{\hMAX}{\unskip}
\renewcommand{\EXT}[1]{\textup{(#1)}}
\theoremstyle{plain}
\newtheorem*{theoremA}{Theorem A}
\newtheorem*{theoremB}{Theorem B}
\newtheorem*{maintheorem}{Main Theorem}
\hypersetup{pdftitle={Chromatic symmetric functions of claw-free, net-free graphs},pdfauthor={Adithya Prabha and Yash Pattekar}}
\title[Claw-free, net-free graphs]{Chromatic symmetric functions of\\ claw-free, net-free graphs}
\author{Adithya Prabha}
\address[Adithya Prabha]{University of California, Berkeley}
\email{adithya\_prabha@berkeley.edu}
\author{Yash Pattekar}
\address[Yash Pattekar]{University of California, Berkeley}
\email{yashp@berkeley.edu}
\date{22 December 2026}
\begin{document}

\begin{abstract}
Foley, Ho\`ang and Merkel conjectured that every graph with no induced claw and no induced net has an $e$-positive
chromatic symmetric function. We prove this for graphs of independence number at most three, by a weighted insertion on
heaps. We also show that a connected graph in the class with independence number at least four is a proper circular arc
graph or has a homogeneous pair of cliques that contains an induced four-cycle. An averaging identity for such pairs then
reduces the conjecture to a theorem in a recent preprint of Vailaya, that proper circular arc graphs are $e$-positive. A proof of the full
statement in Lean~4 imports his formalization of that theorem.
\end{abstract}
\maketitle

\section{Introduction}\label{P:sec:intro}

\subsection*{The conjecture}

The chromatic symmetric function $X_G$ of a finite simple graph $G$ was introduced by Stanley \cite{Stanley95}. It is the
sum, over all proper colourings of $G$ by positive integers, of the monomials that record how often each colour is
used. It is a symmetric function, homogeneous of degree $|V(G)|$, and so it can be written in exactly one way as a
linear combination $X_G=\sum_\lambda c_\lambda(G)\,e_\lambda$ of products $e_\lambda$ of elementary symmetric functions,
where $\lambda$ runs over the partitions of $|V(G)|$. The graph $G$ is called \emph{$e$-positive} if no coefficient
$c_\lambda(G)$ is negative. Formal definitions are given in Section~\ref{F:sec:defs}.

The \emph{claw} is the star with three leaves. The \emph{net} is a triangle with one pendant vertex attached to
each of its vertices. Foley, Ho\`ang and Merkel made the following conjecture \cite[Conjecture~22]{FHM19}, which is
Conjecture~4.3 of the preprint version arXiv:1808.03391v1:
\begin{quote}
``If $G$ is not $e$-positive, then $G$ contains an induced claw or an induced net.''
\end{quote}
It is the contrapositive of one half of their Conjecture~21 (Conjecture~4.2 of the preprint). They call a graph
\emph{strongly $e$-positive} if all its induced subgraphs are $e$-positive, and Conjecture~21 reads: ``A graph is strongly
$e$-positive if and only if it is (claw, net)-free.'' The two conjectures are equivalent. An induced subgraph of a
graph with no induced claw and no induced net again has neither, so Conjecture~22 gives one direction of Conjecture~21.
The other direction holds because the claw and the net are not $e$-positive.

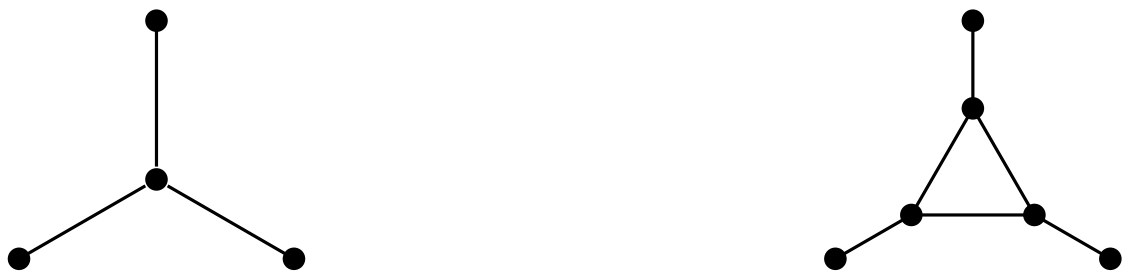
\begin{figure}[ht]
\centering\vspace{-3pt}
\begin{tikzpicture}[x=1cm,y=1cm,line width=.6pt,dot/.style={circle,fill,inner sep=1.5pt}]
  \node[dot] (o) at (0,0) {};
  \foreach \a in {90,210,330} \draw (o) -- (\a:1.05) node[dot] {};
  \node at (0,-1.1) {claw,\quad $c_{(2,2)}=-2$};
  \begin{scope}[xshift=5.4cm]
    \foreach \a in {90,210,330} \draw (\a:.47) node[dot] {} -- (\a:1.05) node[dot] {};
    \draw (90:.47) -- (210:.47) -- (330:.47) -- cycle;
    \node at (0,-1.1) {net,\quad $c_{(3,3)}=-6$};
  \end{scope}
\end{tikzpicture}
\caption{The claw and the net, each with one negative coefficient of its chromatic symmetric function
(computed in Section~\ref{A:sec:hyp}).}\label{P:fig:clawnet}
\end{figure}

The last fact is also the reason why these two graphs are excluded (Figure~\ref{P:fig:clawnet}). The claw has $c_{(2,2)}=-2$. The net has no
induced claw, and it has $c_{(3,3)}=-6$; both values are computed in Section~\ref{A:sec:hyp}. In the literature the claw is
described as the smallest graph that is not $e$-positive \cite{Kravitz26}, and the net as the example, originally given by
Stanley, of a claw-free graph that is not $e$-positive \cite{FHM19}. The expansion
$X_{\mathrm{net}}=6e_{(3,2,1)}-6e_{(3,3)}+6e_{(4,1,1)}+12e_{(4,2)}+18e_{(5,1)}+12e_{(6)}$ is given by Stanley \cite[p.~187, with Fig.~5 on p.~188]{Stanley95} and agrees with our own exact computation. So excluding the claw alone is not enough, and a
class of $e$-positive graphs that is closed under taking induced subgraphs can contain neither graph. The conjecture says that
there is no further obstruction for such classes.

\subsection*{Results}

We prove three statements. Their precise forms are Theorems~\ref{F:thm:A}, \ref{F:thm:B} and~\ref{F:thm:main}.
The \emph{independence number} of a graph is the largest number of pairwise non-adjacent vertices. A \emph{proper circular
arc graph} is the intersection graph of finitely many arcs of a circle, none of which contains another
(Definition~\ref{F:def:pca}).
\begin{theoremA}[Theorem~\ref{F:thm:A}]
Every graph with no induced claw, no induced net and independence number at
most $3$ is $e$-positive.
\end{theoremA}
\begin{theoremB}[Theorem~\ref{F:thm:B}]
If every proper circular arc graph is $e$-positive, then every connected graph with
no induced claw, no induced net and independence number at least $4$ is $e$-positive.
\end{theoremB}
\begin{maintheorem}[Theorem~\ref{F:thm:main}]
If every proper circular arc graph is $e$-positive, then every graph with no induced claw
and no induced net is $e$-positive.
\end{maintheorem}
Theorem~A does not depend on any result about proper circular arc graphs. The form of Theorem~B proved in the text is
slightly stronger: it also covers all graphs obtained from $G$ by replacing vertices by cliques
(Theorem~\ref{B:thm:B}). The main theorem follows from Theorems~A and~B, because the chromatic symmetric function is
multiplicative over connected components.

The hypothesis on proper circular arc graphs is a theorem of Vailaya \cite[Lemma~6 and Theorem~21]{Vailaya26}: Theorem~21
there proves $e$-positivity for a proper circular arc graph presented as a trace of a natural unit interval graph, and Lemma~6
shows that every proper circular arc graph has such a presentation. Thus the conjecture of Foley, Ho\`ang and Merkel is proved,
given Vailaya's theorem. His paper is a preprint. We use its result as an external input, marked \EXT{V}, and neither reprove it
nor claim to have verified its written proof.

\subsection*{Formalization}

The full statement has been formalized. The Lean~4 theorem \texttt{FHM.fhm} says that for every finite simple graph, if it
is claw-free and net-free, then it is $e$-positive. It has been checked by the Lean kernel. The sources are in the accompanying archive, which is publicly available at \href{https://doi.org/10.5281/zenodo.25544627}{\nolinkurl{10.5281/zenodo.25544627}} under the Apache~2.0 license. For these sources (Lean~4.34.0, Mathlib at commit \texttt{5ed2965} and the library \texttt{ProperCircularArc} at commit \texttt{9c0f9ab}; the full identifiers are in Section~\ref{L:sec:summary}), the Lean command
\texttt{\#print axioms FHM.fhm} reports exactly the three standard axioms \texttt{propext}, \texttt{Classical.choice} and \texttt{Quot.sound} (Section~\ref{L:sec:summary}). The formal
proof of the theorem on proper circular arc graphs is not ours. It is Vailaya's own Lean formalization, which our
development imports at a pinned commit. The formal statement therefore carries no hypothesis on proper circular arc graphs, whereas the
written proof in this paper is conditional on Vailaya's preprint. Section~\ref{L:sec:lean} describes the formalization, its
definitions and its limits.

\subsection*{Method}

The two parts use different methods. In Part~A the independence number is at most $3$, so every colour class
has at most three vertices. We express each coefficient $c_\lambda(G)$ as the coefficient of a square-free monomial in the ring generated by commuting
variables $z_v$, one for each vertex, with $z_v^2=0$; this is a form of a homomorphism due to Stanley. Only partitions with at
most three parts occur, partitions with exactly three parts reduce to smaller graphs, and the one-part case is a count of acyclic orientations with
one sink. The main work concerns partitions with two parts. For these we use heaps, that is, sets of pieces with an acyclic orientation, whose
pieces are pairs of non-adjacent vertices, together with some correction pieces on six vertices. The exclusion of the claw and
the net is used to show that these pieces satisfy the identities needed, with correction pieces of non-negative multiplicity, and again in the
insertion described next. The heaps give
$c_{(b,b)}(G)\ge0$. For $\lambda=(b+d,b)$ with $d\geq 1$ the coefficient is a difference of two weighted counts of heaps. We bound it below by zero by a weighted
insertion (Section~\ref{A:sec:insertion}): each object of the second kind is distributed over objects of the first
kind, by inserting stable triples one at a time, and the weights are chosen so that every object of the first kind receives total
weight at most one.

In Part~B a \emph{homogeneous pair of cliques} is a pair of disjoint cliques $(A,B)$, possibly empty, such that every other vertex is adjacent to all or none of $A$, and to
all or none of $B$. For a connected graph with no induced claw, no induced net and independence number at least
$4$ we show that it is a proper circular arc graph unless it has a homogeneous pair of cliques that contains an induced $4$-cycle
(Theorem~\ref{B:thm:structure}). In the second case an averaging identity (Theorem~\ref{B:thm:avg}) writes $X_G$ as a convex combination
of functions $X_{G_k}$ in which the edges between $A$ and $B$ have been rearranged in a simple way. Each $G_k$ is obtained from a proper induced subgraph
of $G$ by replacing vertices by cliques (Lemma~\ref{B:lem:reduction}), so the statement is proved for all graphs obtained in this way at once, and an induction on the number of vertices of
the subgraph ends at proper circular arc graphs. The averaging identity is not new in substance. It goes back to
Guay-Paquet \cite{GP13}, and Crew, Haithcock, Reynes and Spirkl \cite{CHRS22} used it with homogeneous pairs of cliques arising from
induced $4$-cycles and suggested extending this to further classes of graphs. The structural part is
close to known theorems on claw-free graphs. Section~\ref{R:sec:related} states these debts in detail.

\subsection*{Organization of the paper}

Section~\ref{R:sec:related} reviews the background and related work. Section~\ref{O:sec:overview} gives an overview of the proof.
Sections~\ref{F:sec:statements} and~\ref{F:sec:defs} contain the statements, the two external results used and
the definitions. Part~A proves Theorem~A, and Part~B proves Theorem~B and the main theorem. Section~\ref{L:sec:lean} describes the Lean
formalization, and Appendix~\ref{L:sec:appendix} gives the details of the formal verification.

\setcounter{tocdepth}{1}
\enlargethispage{2\baselineskip}
\tableofcontents

\section{Background and related work}\label{R:sec:related}

This section compares the results of the paper with earlier work. We cite statements in the versions that were
consulted, which for many papers is the arXiv version. Where an original was not accessible to us, we say so and name
the source through which the statement was read.

\subsection{Chromatic symmetric functions and \texorpdfstring{$e$}{e}-positivity}

Stanley introduced the chromatic symmetric function in 1995 \cite{Stanley95}. The question which graphs are $e$-positive
is mostly studied in connection with a conjecture of Stanley and Stembridge \cite{StanleyStembridge93,Stanley95}: the
incomparability graph of a $(3+1)$-free poset is $e$-positive. Guay-Paquet reduced this conjecture to a smaller
class \cite[Theorem~5.1]{GP13}: ``If every $(3+1)$- and $(2+2)$-free poset is $e$-positive, then every $(3+1)$-free
poset is $e$-positive.'' Hikita proved the conjecture \cite[Corollary~1.8]{Hikita25}, using this reduction. Griffin, Mellit,
Romero, Weigl and Wen \cite{GMRWW25} state in their abstract that they ``obtain another proof of the Stanley--Stembridge
conjecture and rederive Hikita's formula''.

For graphs that are not incomparability graphs the situation is less uniform. The claw is not $e$-positive; its expansion is
$e_{(2,1,1)}-2e_{(2,2)}+5e_{(3,1)}+4e_{(4)}$ \cite[Example~2.4]{DFvW20}. Being claw-free is not sufficient: the net is claw-free
and not $e$-positive. This example is in Stanley's 1995 paper \cite[p.~187 and Fig.~5]{Stanley95}, where the graph is called a non-$e$-positive clawfree graph, and is attributed to it by Foley, Ho\`ang and Merkel \cite{FHM19} and by Bayer, Castellano
and Celano \cite{BCC26}. Hamel, Ho\`ang and Tuero \cite[Lemma~3.1]{HHT17} show that being
claw-free with independence number at most $3$ is not sufficient either. Their example is again the net, which they call the
$3$-sun. So net-freeness cannot be dropped from Theorem~\ref{F:thm:A}.

\subsection{The Foley--Ho\`ang--Merkel conjecture}

Foley, Ho\`ang and Merkel \cite{FHM19} stated the conjecture considered here as Conjecture~22, and its version for strongly
$e$-positive graphs as Conjecture~21. They write: ``All (claw, net)-free graphs up to and including $9$ vertices were verified by
computer to be $e$-positive.'' A third conjecture of the same paper, Conjecture~23, says that adding a true twin of a vertex preserves
$e$-positivity. It was disproved by Li, Li, Wang and Yang \cite{LLWY20}. Foley, Ho\`ang and Merkel write that Conjecture~23 would be implied by Conjecture~22. This holds for graphs with no induced claw and no induced net, since adding a true twin creates neither of these; but an $e$-positive graph may contain an induced claw, and Conjecture~22 says nothing about such a graph. The counterexamples of \cite[Theorem~3.6]{LLWY20} are obtained from a $4$-cycle with a path attached at one vertex, and they contain induced claws. So they do not contradict Conjectures~21 and~22.

The following partial results were known.
\begin{itemize}
\item \emph{Independence number at most $2$.} These graphs are $e$-positive. Foley, Ho\`ang and Merkel list this as known
\cite[Theorem~4, item~4]{FHM19} and attribute it to the second volume of Stanley's \emph{Enumerative Combinatorics} \cite{StanleyEC2}, which we have not
seen; see also \cite[Lemma~2.6]{HHT17}. Crew and Zhang \cite{CZ22} obtain a simple proof as a corollary of a result on sums of coefficients. This
is contained in Theorem~\ref{F:thm:A}.
\item \emph{Forbidding a further graph.} Every (claw, co-claw)-free graph that is not isomorphic to the net is $e$-positive
\cite[Corollary~17]{FHM19}; the proof is partly by computer. All (claw, paw)-free and all (claw, co-paw)-free graphs are
$e$-positive \cite[Theorems~3.2 and~3.3]{HHT17}. The net contains an induced paw and an induced co-paw, so the last two classes consist of
net-free graphs. They are subclasses of the class in the conjecture. Both contain graphs of arbitrarily large independence number, for example graphs without edges, so they are
not special cases of Theorem~\ref{F:thm:A}.
\item \emph{Two families of (claw, $2K_2$)-free graphs.} Li and Yang \cite{LiYang21} prove that generalized pyramid graphs and $2K_2$-free unit
interval graphs are $e$-positive.
\item \emph{Unit interval graphs with independence number $3$.} Cho and Hong \cite{ChoHong22} prove $e$-positivity for this class. Unit interval
graphs are claw-free and net-free \cite{BD03}, so this is a special case of Theorem~\ref{F:thm:A}.
\item \emph{Incomparability graphs of $(3+1)$-free posets,} by the theorem of Hikita \cite{Hikita25}, and \emph{proper circular
arc graphs,} by the theorem of Vailaya \cite{Vailaya26} discussed in Section~\ref{R:sec:pca}.
\end{itemize}

Neither of the last two theorems contains Theorem~\ref{F:thm:A}. The cycle $C_7$ has independence number $3$, no
induced claw and no induced net, and it is not an incomparability graph. (Cycles were already known to be $e$-positive \cite[Theorem~4, item~2]{FHM19}, and they are
proper circular arc graphs.) The seven-vertex graph $H$ of Example~\ref{B:ex:alpha} has independence number $3$, no induced claw and no induced net, and it is not a proper
circular arc graph. It is not an incomparability graph either, because it contains an induced $5$-cycle; the complement of a
$5$-cycle is a $5$-cycle, and an odd cycle of length at least $5$ has no transitive orientation, since each of its vertices would have to be a source or a sink, alternately
around the cycle. The graph $H$ is small enough to be covered by the computation of Foley, Ho\`ang and Merkel.
It shows only that the two theorems together do not imply Theorem~\ref{F:thm:A}.

The most recent statement on the status of the conjecture that we found is in the abstract of Bayer, Castellano and Celano, dated
16~December 2026 \cite{BCC26}: ``It remains open whether graphs that are claw-free and net-free are $e$-positive (and hence
Schur-positive), as conjectured by Foley--Ho\`ang--Merkel (2018).'' They prove that, for claw-free graphs, the coefficients of the Schur functions
$s_\lambda$ with $\lambda=(\lambda_1,\lambda_2,1,\dots,1)$ are non-negative.

A weaker property than $e$-positivity is Schur-positivity. It was conjectured to hold for all claw-free graphs, and this was refuted in 2026.
Matherne and Morales \cite{MM26} gave two claw-free graphs on $12$ vertices that are not Schur-positive. Prajapati \cite{Prajapati26}
reports that all connected claw-free graphs on at most $11$ vertices are Schur-positive and that exactly two on $12$ vertices are
not. Wang, Zhang and Zhao \cite{WZZ26} construct two infinite families of counterexamples. These examples do not bear on the conjecture of
Foley, Ho\`ang and Merkel, because all of them contain induced nets. For the two graphs on $12$ vertices this was checked by a
computation made in the course of this work; the graphs in the infinite families contain one of these two graphs as an induced subgraph.

\subsection{Proper circular arc graphs}\label{R:sec:pca}

Vailaya \cite{Vailaya26} proves that every proper circular arc graph is $e$-positive. In the text of the preprint this is the combination of
two statements. Lemma~6 says that every proper circular arc graph is the trace $\operatorname{tr}\mathbf G$ of a natural unit interval
graph $G$ on $n+k$ vertices with marked first and last $k$ vertices, each of the two sets being a clique. Theorem~21 says that a proper circular arc graph presented in this
way is $e$-positive. The introduction of the preprint adds that this establishes ``the $q=1$ case of the conjecture of Ellzey and of
Alexandersson and Panova''. The preprint does not mention claws, nets, or the conjecture of Foley, Ho\`ang and Merkel.

The preprint states that its change-of-basis theorem, $e$-positivity results and tableau formulas ``have been formalized in Lean~4'', and it links to a
repository. In the formal statement the theorem on proper circular arc graphs has no hypothesis on a presentation as a trace, so it
corresponds to Lemma~6 and Theorem~21 together. This is the statement that we use, with the definition of
proper circular arc graphs given there (Definition~\ref{F:def:pca} and Remark~\ref{F:rem:formal}).

\subsection{The structure of claw-free, net-free graphs}

Our Theorem~\ref{B:thm:structure} says that for a connected claw-free, net-free graph $G$ with $\alpha(G)\ge4$ the following are
equivalent: (a) $G$ is a proper circular arc graph; (b) $G$ has no crossing homogeneous pair of cliques; (c) every induced $4$-cycle of $G$ is
dominating. Here $\alpha(G)$ is the independence number; a set of vertices is \emph{dominating} if every vertex outside it has a neighbour in it; and a homogeneous pair of cliques $(A,B)$ is \emph{crossing} if $A\cup B$ contains an induced $4$-cycle (Definitions~\ref{B:def:hom} and~\ref{B:def:C4}). We did not find this three-way equivalence stated in the sources we consulted. It is, however, close to several known results.

\paragraph{Brandst\"adt and Dragan.}
All graphs in \cite{BD03} are connected, and a (claw, net)-free graph is called CN-free there. A set $S$ of vertices \emph{doubly dominates} $G$ if every vertex outside $S$ has at
least two neighbours in $S$. A \emph{dominating pair} is a pair of vertices $u,v$ such that every induced path between $u$ and $v$
dominates $G$. Theorem~2.8 of \cite{BD03} reads:
\begin{quote}
``Every CN-free graph $G$ has an induced doubly dominating cycle or a dominating pair.''
\end{quote}
Here a cycle may be a triangle, and in one case of the proof the cycle found is a triangle. Lemma~2.1 of \cite{BD03} says that every induced
cycle of length at least $5$ doubly dominates $G$. The paper also notes that all proper circular arc graphs are CN-free.

Condition (c) can be put in the same terms. In a claw-free graph a dominating induced $4$-cycle is doubly dominating: if a vertex $u$ had
exactly one neighbour $c_i$ on the cycle, then $c_i$, $u$, $c_{i-1}$ and $c_{i+1}$ would induce a claw. Together with Lemma~2.1 of \cite{BD03}, condition (c)
therefore says that \emph{every} induced cycle of length at least $4$ is doubly dominating. Theorem~2.8, in contrast, asserts the
existence of one doubly dominating cycle or of a dominating pair. It holds for every connected graph of the class, whether or not the graph is a proper
circular arc graph, and so it does not distinguish the two cases. For example, let $F$ be the graph with vertices $u',u,a_1,a_2,b_1,b_2,v,v'$ and edges
$u'u$, $ua_1$, $ua_2$, $a_1a_2$, $a_1b_1$, $a_2b_2$, $b_1b_2$, $b_1v$, $b_2v$, $vv'$. It is connected, claw-free and net-free, and
$\{u',v',a_1,b_2\}$ is a stable set. Its vertices $u',v'$ form a dominating pair, but the induced
$4$-cycle $a_1a_2b_2b_1$ contains no neighbour of $u'$, so $F$ is not a proper circular arc graph, by (a)$\Rightarrow$(c). The path on seven vertices is a proper circular arc graph, and its end
vertices form a dominating pair. The paper \cite{BD03} contains no reduction to proper circular arc graphs and does not mention homogeneous
pairs. There is one overlap. Let $G$ be connected, claw-free and net-free with $\alpha(G)\ge4$, suppose that the induced $4$-cycle $C=c_1c_2c_3c_4$ is dominating, and let $\{e_1,e_2,e_3,e_4\}$ be a stable set as in
Lemma~\ref{B:lem:C4}(II), so that the neighbours of $e_i$ on $C$ are exactly $c_i$ and $c_{i+1}$. Then $C$ together with $e_1$ and $e_2$, one vertex from each of two
consecutive sides of the cycle and both from the same stable set, induces the graph called $S_3^-$ in \cite[Fig.~2]{BD03}, which is doubly dominating by Lemma~2.2 of \cite{BD03}. Theorem~\ref{B:thm:B} has no counterpart there, since \cite{BD03} does not
consider symmetric functions.

\paragraph{Nobili and Sassano.}
The paper \cite{NS15} treats the same class as Theorem~\ref{F:thm:B}: connected claw-free, net-free graphs with $\alpha(G)\ge4$. Lemma~4.2 of \cite{NS15}
says that in such a graph the neighbourhood of every vertex is covered by two cliques, that is, the graph is \emph{quasi-line}. A
\emph{clique-strip} is a connected graph with a partition of its vertex set into cliques $H_0,\dots,H_p$ such that $H_i$ is adjacent to $H_j$ only if $|i-j|=1$. A pair of cliques
$(X,Y)$ is \emph{semi-homogeneous} if every other vertex is adjacent to all of $X$, or to all of $Y$, or to no vertex of
$X\cup Y$. It is \emph{square-semi-homogeneous} if $X$ and $Y$ are disjoint and every induced $4$-cycle contained in $X\cup Y$ meets $X$ and $Y$ in a semi-homogeneous pair. The structural
part of Theorem~4.3 of \cite{NS15}, which is stated for a canonical stable set with at least four elements, says that $G$ contains a clique $X$ such that $G-X$ is the union of at most two clique-strips, and that
any two consecutive cliques in one of the clique-strips form a square-semi-homogeneous pair.

This is a decomposition that holds for all graphs of the class. The paper does not mention proper circular arc graphs, states no converse, and
does not state any of the equivalences of Theorem~\ref{B:thm:structure}. The notions of homogeneous and semi-homogeneous pair are related as follows. A homogeneous pair of cliques is
semi-homogeneous, because a vertex that is adjacent to all or none of each clique satisfies one of the three alternatives. The converse fails: add to
the graph $F$ above a vertex $a_3$ adjacent to $u,a_1,a_2,b_1$; then $(\{a_1,a_2\},\{b_1,b_2\})$ is semi-homogeneous, but $a_3$ is adjacent to $b_1$ and not to $b_2$.
Lemma~\ref{B:lem:closure} enlarges a pair arising from a non-dominating $4$-cycle to a homogeneous one, and this step has no counterpart in \cite{NS15}. On the other hand, a
part of our Lemma~\ref{B:lem:C4} is close to a claim in the proof of Theorem~4.3 of \cite{NS15}, where, in a certain
situation, a dominating $4$-cycle is found and the stable set is shown to have exactly four elements. The paper contains no symmetric functions, and Theorem~\ref{B:thm:B} neither uses it nor
follows from it.

\paragraph{Quasi-line graphs and circular interval graphs.}
The closest earlier results belong to the structure theory of claw-free graphs of Chudnovsky and Seymour, who introduced circular interval graphs (see \cite{CS08III}). We have not
seen the original papers and rely on quotations. \emph{Circular interval graphs} are the same as proper circular arc graphs \cite[Section~2]{OPS11}. King and Reed
\cite[Theorem~4]{KR11} attribute to Chudnovsky and Seymour (referring to their survey \emph{The structure of claw-free graphs} of 2005, which we have not seen) the following theorem:
\begin{quote}
``Any connected quasi-line graph containing no nonlinear homogeneous pair of cliques is either a circular interval graph or a composition
of linear interval strips.''
\end{quote}
A homogeneous pair of cliques $(A,B)$ is nonlinear if the subgraph induced on $A\cup B$ contains an induced $4$-cycle
\cite[Section~3.1.3]{CKPS11}.
Such a cycle has two vertices in each clique, so ``nonlinear'' means the same as ``crossing'' in Definition~\ref{B:def:hom}.

Two further results are of the same kind. A \emph{proper W-join} is a homogeneous pair of non-empty cliques $(A,B)$ in which every vertex of $A$ has both a neighbour and a non-neighbour
in $B$, and conversely. A graph has a crossing homogeneous pair of cliques if and only if it has a proper W-join. In one direction, a proper W-join contains
an induced $4$-cycle \cite[Lemma~2.8]{OPS11}. In the other, delete repeatedly from $A$ and $B$ the vertices that are adjacent to all or none of the other clique; the pair stays homogeneous, and
the four vertices of a crossing are never deleted. Oriolo, Pietropaoli and Stauffer \cite[Lemma~2.7]{OPS11} prove that a fuzzy circular interval graph without proper homogeneous pairs of cliques is a circular interval
graph. Hermelin, Mnich, van Leeuwen and Woeginger \cite[Lemma~5.4]{HMLW19} prove: ``Let graph $G$ be a thickening of a circular interval trigraph. Then $G$ is a proper
circular-arc graph or $G$ contains a proper W-join.'' Their Theorem~6.8 describes the connected claw-free graphs with $\alpha(G)>3$ that have neither twins nor proper W-joins: such a graph
is a thickening of an XX-trigraph, or a proper circular arc graph, or admits a strip-structure with strips from an explicit list.

\paragraph{What Theorem~\ref{B:thm:structure} adds.}
By Lemma~4.2 of \cite{NS15} the graphs considered here are quasi-line. So the theorem quoted by King and Reed already gives that a graph of our class
without a crossing homogeneous pair of cliques is a proper circular arc graph or a composition of linear interval strips. The implication (b)$\Rightarrow$(a) of Theorem~\ref{B:thm:structure}
sharpens this within the class: the second outcome yields nothing beyond proper circular arc graphs. The proof given here is self-contained and does not use the structure theory of claw-free
graphs. The theorem also adds the criterion (c) in terms of $4$-cycles. We do not claim a new kind of dichotomy, and we have not investigated
whether the strip outcome can be excluded by a short argument from the known theorems.

\subsection{Homogeneous pairs and the averaging identity}

The identity of Theorem~\ref{B:thm:avg} is known in substance. Guay-Paquet \cite[Propositions~3.1 and~4.1]{GP13} proves it for incomparability graphs
of $(3+1)$-free posets, where the weights are given by a random matching between the two sides. Crew, Haithcock, Reynes and Spirkl
\cite{CHRS22} prove a general principle for lifting linear relations between chromatic symmetric functions to graphs with homogeneous sets (their Corollary~26). In their Section~5.3 they apply it to Guay-Paquet's
relation. Their graph is there an incomparability graph, but the steps in question use only that the two sets form a homogeneous pair of cliques. What the present text
adds is an explicit statement for arbitrary graphs and a direct proof by counting matchings.

The strategy of Part~B is also theirs in outline. They prove \cite[Lemma~28]{CHRS22} that in the incomparability graph of a $(3+1)$-free poset every induced $4$-cycle extends to a homogeneous pair of cliques, and they combine this with
the averaging argument. In their Section~6 they write that it ``seems plausible'' that their proof ``can work in a larger class of graphs'', and that for claw-free graphs the extension property ``may be
true upon adding a much smaller number of forbidden induced subgraphs''. Part~B carries out this suggestion for connected claw-free, net-free graphs with independence number at least~$4$ and for
$4$-cycles that are not dominating. For a dominating $4$-cycle no such extension exists, by the argument for (c)$\Rightarrow$(b) in the proof of Theorem~\ref{B:thm:structure}. Guay-Paquet's reduction ends at
$(3+1)$- and $(2+2)$-free posets; here the induction ends at proper circular arc graphs.

Replacing a homogeneous pair by a small one also has a precedent. Oriolo, Pietropaoli and Stauffer \cite[Theorem~4.3]{OPS11} replace, in a connected graph, a proper homogeneous pair of cliques by a fixed gadget
on four vertices and show that this preserves, in both directions, the property of being a fuzzy circular interval graph. Our Lemma~\ref{B:lem:reduction} keeps three vertices of the pair,
as an induced subgraph, and records multiplicities.

\subsection{Techniques of Part~A}

\paragraph{The square-zero ring.}
Lemma~\ref{A:lem:coeff} is a special case of a method of Stanley \cite{Stanley98}. We have not seen the original; the method is described by Paunov \cite[Section~2]{Paunov17} and by Rok
and Szenes \cite[Section~2]{RS23}. It sends the elementary symmetric function $e_i$ to the sum of the monomials of the stable sets
with $i$ elements. Positivity properties of $X_G$ and of the graphs obtained from $G$ by replacing vertices by cliques are then expressed by the images of the monomial symmetric functions
\cite[Theorem~2.2]{RS23}. We work modulo the squares of the variables, because only the square-free monomial containing every vertex once is needed. For two-part
partitions, Rok and Szenes \cite[Section~4.1]{RS23} apply this homomorphism to the formula $m_{(n,k)}=p_np_k-p_{n+k}$, valid for $n>k$. For independence number at most~$3$ we
use a different expression, in Lemma~\ref{A:lem:twoparts}. For incomparability graphs of $(3+1)$-free posets, the non-negativity of $c_{(n-2,2)}$ and of some other families of coefficients is due to Paunov and Szenes \cite[Theorem~1.21]{PS17}.

\paragraph{Heaps, acyclic orientations and sinks.}
Heaps were introduced by Viennot \cite{Viennot86} (not seen by us; the main identities are restated by Bernardi and Nadeau \cite[Theorem~2.4]{BN20}).
Bernardi and Nadeau use heaps whose pieces are vertices to interpret the chromatic polynomial and the chromatic symmetric function. Lemma~\ref{A:lem:log} counts acyclic orientations with one prescribed sink and
shows that the number does not depend on the sink. This is related to a theorem of Greene and Zaslavsky \cite{GZ83}, which we know through Gebhard and Sagan \cite[Theorem~1.2]{GS00}, who give three further proofs.
Hwang \cite{Hwang24} uses heaps to describe colourings of incomparability graphs of natural unit interval orders, and he gives combinatorial descriptions of the coefficients $c_\lambda$ for $\lambda$ of two-column or
hook shape; the pieces there are the elements of the poset, that is, vertices. Josuat-Verg\`es \cite{JV13} specializes generators $x_{ij}$ indexed by pairs to products $a_ia_j$ of commuting variables with
$a_i^2=0$. This is a precedent for heaps whose pieces are pairs in a square-zero ring, but the commutation rule there is different: it depends on whether two segments
cross. In Part~A two disjoint non-adjacent pairs commute if their union contains three pairwise non-adjacent vertices.

\paragraph{Coefficients for all graphs.}
Kravitz \cite[Theorem~1.1]{Kravitz26} proves that the partitions $\lambda$ for which $c_\lambda(G)\ge0$ holds for every graph $G$ are exactly the hook partitions. So the cases $\lambda=(n)$ and $\lambda=(n-1,1)$ of
Theorem~\ref{F:thm:A} need no hypothesis on the graph.

\subsection{What is new here, to our knowledge}

We are not aware of a published proof of Theorem~\ref{F:thm:A}, or of a published derivation of the conjecture of Foley, Ho\`ang and Merkel, or of its part with independence number at least $4$, from the
$e$-positivity of proper circular arc graphs. In the sources we consulted we did not find heaps whose pieces are
non-adjacent pairs with the commutation rule of Part~A, or the weighted insertion of Section~\ref{A:sec:insertion}, or the equivalence of Theorem~\ref{B:thm:structure} in the form
stated. The averaging identity, the general strategy of Part~B, the homomorphism behind Part~A and the theorem on proper circular arc graphs are due to others, as described above.

These statements are limited by the search on which they rest. Our own searches on 22~December 2026 used arXiv only. A separate priority search dated 22~December 2026 found no complete proof, no disproof and no substantive announcement of a solution of the
conjecture. The claims of that search that could be checked against arXiv and journal pages were confirmed, with minor
corrections. That search did not list the closest earlier structure theory, described above under quasi-line graphs, which was found only when it was checked. Citation indexes, MathOverflow and several other sites could not be reached for the check, and the search itself could not read the
lists of citing papers in Google Scholar. The following works were not seen in the original and are cited through other sources: Stanley's paper of 1998 and his \emph{Enumerative Combinatorics}, the paper of Stanley and Stembridge, Macdonald's
book, and the papers of Viennot, of Greene and Zaslavsky, and of Chudnovsky and Seymour. The journal versions of \cite{Hikita25} and \cite{Hwang24} were not seen either; their data are taken from the bibliography of \cite{Vailaya26}. \cite{Stanley95} is cited only for Theorem~2.5, Conjecture~5.1 and the example of the net; the rest of that article was not consulted. An earlier result under a different terminology may have been
missed.

\section{Overview of the proof}\label{O:sec:overview}

This section describes the proof informally. It contains no argument on which a later section depends. Precise definitions are
in Section~\ref{F:sec:defs}, and all proofs are in Parts~A and~B. Throughout, $\alpha(G)$ is the independence number,
$c_\lambda(G)$ is the coefficient of $e_\lambda$ in $X_G$, and PCA abbreviates ``proper circular arc''.

\subsection{Architecture}\label{O:sec:arch}

The chromatic symmetric function of a disjoint union is the product of those of the parts, and a product of $e$-positive
functions is $e$-positive (Lemma~\ref{B:lem:mult}). So it suffices to treat the connected components of a claw-free, net-free
graph one at a time. They are divided by independence number.
\begin{itemize}
\item If $\alpha\le3$, Theorem~\ref{F:thm:A} (Theorem~A) applies. Its proof, in Part~A, is a direct counting argument. It does
not use connectedness, and it uses no result on PCA graphs.
\item If $\alpha\ge4$, Theorem~\ref{F:thm:B} (Theorem~B) applies. Its proof, in Part~B, reduces the statement to PCA graphs, and
for these it quotes the external theorem \EXT{V} \cite{Vailaya26}.
\end{itemize}
Theorem~\ref{B:thm:main} puts the two together. The external theorem enters at one place only, Case~1 of the proof of
Theorem~\ref{B:thm:B}, where it is applied to PCA graphs. Theorems~\ref{B:thm:B} and~\ref{B:thm:main} are conditional on it; Theorem~A is not.

The division lies between $3$ and $4$ because each method needs its own side. Part~A expresses all coefficients through
three formal roots, which is possible because a colour class has at most three vertices; for the graph with four vertices and
no edges the basic formula, Lemma~\ref{A:lem:coeff}, is already false (Section~\ref{A:sec:hyp}). Part~B rests on a dichotomy:
the graph is PCA, or it has a certain pair of cliques that allows a reduction. Example~\ref{B:ex:alpha} gives a connected
claw-free, net-free graph on seven vertices with $\alpha=3$ for which both alternatives fail. That graph is still $e$-positive,
by Theorem~A; it shows a limit of the method and not of the conclusion.

\subsection{Part A: independence number at most three}\label{O:sec:A}

\paragraph{Few parts.} A proper colouring divides the vertex set $V$ into stable sets, and here each has at most three elements.
A consequence is that $c_\lambda(G)=0$ if $\lambda$ has more than three parts (Lemma~\ref{A:lem:coeff}). If $\lambda$ has exactly
three parts, then $c_\lambda(G)$ is a sum of coefficients $c_\mu(G-T)$, where $T$ runs over the stable sets of size three and $\mu$ arises
from $\lambda$ by lowering every part by one (Lemma~\ref{A:lem:threeparts}); this case follows by induction on the number of
vertices. The work is in the partitions with one or two parts.

\paragraph{The complement and the square-zero ring.} It is convenient to work in the complement $B$ of $G$. Stable sets of $G$ of
sizes two and three are the edges and triangles of $B$; they are called \emph{pairs} and \emph{triples}. The hypotheses become
statements about $B$ (Lemma~\ref{A:lem:translate}): there is no complete graph on four vertices; every vertex outside a triple is
$B$-adjacent to one or two of its three vertices; and a certain six-vertex configuration, the \emph{sun}, does not occur.

Give each vertex $v$ a variable $z_v$ with $z_v^2=0$. A product of monomials is then non-zero only if the vertex sets
involved are disjoint, so the coefficient of $z^V=\prod_vz_v$ in a product counts ways of dividing $V$ into pieces. Let $s_i$ be the sum of the
monomials of the stable sets of size $i$. Then $s_i=0$ for $i\ge4$, and we may treat $1+s_1x+s_2x^2+s_3x^3$ as if it factored as
$(1+r_1x)(1+r_2x)(1+r_3x)$. Formally, there is a ring homomorphism $\phi$ from the symmetric polynomials in three variables
$r_1,r_2,r_3$, the \emph{formal roots}, that sends the $i$-th elementary symmetric polynomial to $s_i$ (Lemma~\ref{A:lem:roots}).
Homomorphisms of this kind go back to Stanley (\cite{Stanley98}, as quoted in \cite{RS23}). Lemma~\ref{A:lem:coeff} states that $c_\lambda(G)$ is
the coefficient of $z^V$ in $\phi(m_\lambda)$, where $m_\lambda$ is the monomial symmetric polynomial. With $q_1=r_2r_3$, $q_2=r_1r_3$, $q_3=r_1r_2$ and
$b,d\ge1$, the one- and two-part cases become (Lemmas~\ref{A:lem:Dheaps} and~\ref{A:lem:twoparts}):
\[
m_{(n)}=\sum_kr_k^n,\qquad m_{(b,b)}=\sum_kq_k^b,\qquad m_{(b+d,b)}=E-K,
\]
where $E$ and $K$ are the symmetric polynomials
\[
E=\sum_kq_k^b\,\sum_kr_k^d,\qquad K=\sum_kq_k^br_k^d .
\]

\paragraph{Heaps.} Power sums appear in logarithms: $-\log\prod_k(1-r_kt)=\sum_{d\ge1}\bigl(\sum_kr_k^d\bigr)t^d/d$. The
coefficients of such logarithms can be counted. Suppose some \emph{pieces} are given, and it is specified which of them commute. A
\emph{heap} is a set of pieces with disjoint supports, together with an acyclic orientation of the graph that joins
non-commuting pieces. An arrow from $g$ to $h$ is pictured as $g$ lying above $h$. The heap is \emph{connected} if the orientation has exactly one sink, that is,
one lowest piece. This is the usage for heaps, and it is a condition on the orientation: it is stronger than connectedness of the graph that joins the non-commuting pieces of the heap. Each piece has a \emph{support}, a set of vertices, and a \emph{weight}, a positive integer; the \emph{degree} of a heap is the sum of the weights of its pieces. Proposition~\ref{A:prop:heaps} expresses $b$ times the coefficient of $t^b$ in minus the logarithm of the alternating sum over sets of pairwise commuting pieces as a sum over the connected heaps of degree $b$, each counted with the
weight of its lowest piece. This belongs to the theory of heaps of pieces \cite{Viennot86} and of acyclic orientations with one
sink (\cite{GZ83}, as quoted in \cite{GS00}); a complete proof is included. Two kinds of heaps are used.
\begin{itemize}
\item In \emph{vertex heaps} the pieces are the vertices, and two vertices commute if they are not adjacent in $G$.
Then $\phi(\sum_kr_k^d)$ counts connected vertex heaps with $d$ vertices (Lemma~\ref{A:lem:Dheaps}). This gives $c_{(n)}(G)\ge0$.
\item In \emph{pair heaps} the pieces are the pairs, and two disjoint pairs commute if their union contains a triple. Up to a correction described next,
$\phi(\sum_kq_k^b)$ counts connected pair heaps with $b$ pairs (Proposition~\ref{A:prop:Mheaps}). This gives $c_{(b,b)}(G)\ge0$.
\end{itemize}

\paragraph{Commuting pairs.} For the second item one has to compare $\phi\prod_k(1-q_kt)=1-s_2t+s_1s_3t^2-s_3^2t^3$ with the alternating sum
$\sum_k(-1)^ki_kt^k$, where $i_k$ is the generating function of sets of $k$ disjoint, pairwise commuting pairs. Three facts are needed.
First, $i_2=s_1s_3$ (Lemma~\ref{A:lem:i2}); this uses claw-freeness. Second, $i_3\le s_3^2$ coefficientwise
(Lemma~\ref{A:lem:i3}). Third, $i_4=0$ (Lemma~\ref{A:lem:i4}). If two disjoint pairs commute, then a vertex of one of them forms a triple
with the other, and we say that there is an arrow from the first pair to the second (Lemma~\ref{A:lem:arrows}); arrows in both directions may be present. For each two of several pairwise commuting pairs choose one of the available arrows. The chosen arrows form a tournament. Since $\alpha\le3$, no
pair has more than two outgoing arrows. Up to naming there are only two such tournaments on four vertices
(Lemma~\ref{A:lem:tournaments}), and both lead to a contradiction, in the end to a sun. A similar analysis of three pairs (Lemma~\ref{A:lem:split}), followed by a finite table
(Lemma~\ref{A:lem:table}), gives $i_3\le s_3^2$. The difference $s_3^2-i_3$ need not vanish. As its coefficients are
non-negative, it can be absorbed by adding \emph{big pieces} of weight three, each on six vertices, which commute with nothing
(Definition~\ref{A:def:Mheap}). For the net the difference has a negative coefficient, and this step fails (Section~\ref{A:sec:hyp}).

\paragraph{The weighted insertion.} There remains $c_{(b+d,b)}(G)$ with $b,d\ge1$ and $2b+d=|V|$. Write $\coef{z^V}{f}$ for the coefficient of $z^V$ in $f$, and put
\[
E_G=\coef{z^V}{\phi(E)},\qquad K_G=\coef{z^V}{\phi(K)},\qquad\text{so that}\qquad c_{(b+d,b)}(G)=E_G-K_G .
\]
Both numbers are weighted counts (Lemma~\ref{A:lem:EK}).
\begin{itemize}
\item $E_G$ is a sum over \emph{targets}: pairs $(M,D)$ of a connected pair heap $M$ of degree $b$ and a connected vertex heap $D$
of degree $d$, which together use each vertex of $G$ once. A target is counted with the weight $w(\operatorname{sink}(M))$ of the lowest piece of $M$, which is $3$ for a big piece and $1$ for a pair.
\item $K_G$ is $c$ times a sum over \emph{starts}: ordered lists of $m=\min(b,d)$ disjoint triples together with a base on the remaining
vertices, the base being one connected heap of the kind that is still missing, or empty if $b=d$. A start $\sigma$ is counted with its \emph{sink weight} $\omega(\sigma)$, which is the weight of the lowest piece of its base if $b>d$, and $1$ otherwise. The factor is $c=3$ if $b=d$ and $c=1$ otherwise.
\end{itemize}
So $E_G=\sum_{(M,D)}w(\operatorname{sink}(M))$ and $K_G=c\sum_\sigma\omega(\sigma)$. To show
$E_G\ge K_G$, we transform starts into targets. Process the triples one after another. A triple $T$ is split into one vertex
$u$ and the pair $T\setminus\{u\}$; the vertex is put on top of $D$ and the pair on top of $M$. The choice of $u$ is \emph{valid} if both heaps
stay connected. A sequence of valid choices, one for each of the $m$ triples, is a \emph{path} from the start $\sigma$. It ends at a target $(M,D)$, and the lowest piece of $M$ has the weight of the start: $w(\operatorname{sink}(M))=\omega(\sigma)$ (Lemma~\ref{A:lem:paths}).

One start may have several paths, and different paths, also from different starts, may end at the same target. So one does not look for an injective map from
starts to targets but distributes weight. Call an intermediate or final position $(M,D)$ a \emph{state}. A \emph{peelable pair} of a state is a highest pair of $M$ and a
highest vertex of $D$ that together form a triple. The last move of a path is always one of these pairs, and there are at most three of them (Lemma~\ref{A:lem:peel}). A step
receives the weight $1/k$, where $k$ is the number of peelable pairs of the state it produces, and a path $\pi$ from $\sigma$ receives the product $\operatorname{wt}(\sigma,\pi)$ of the weights of its
steps. Two inequalities hold.
\begin{itemize}
\item \emph{Outgoing weight.} The paths leaving a given start have total weight at least $c$ (Lemma~\ref{A:lem:out}). This follows
from a statement about one step (Lemma~\ref{A:lem:localsum}): the weights of the valid choices sum to $3$ if both heaps are empty, and to at least $1$ if exactly one heap is empty or if the state has a peelable pair. One of these cases always holds on a path, because the pair and the vertex put on top in one step form a peelable pair of the next state. If the
current state has peelable pairs, then for each of them some valid choice destroys it, which keeps $k$ small. In the case of three
peelable pairs all three choices are valid with $k\le3$; here the fact that four pairwise commuting pairs do not exist is used again.
\item \emph{Incoming weight.} The paths arriving at a given target have total weight at most $1$ (Lemma~\ref{A:lem:in}). Run the process
backwards from the target, removing at each round one of the $k$ peelable pairs, chosen uniformly at random. The weight of a path is
the probability that the random process retraces it. Different paths correspond to disjoint events, so the sum is at most~$1$.
\end{itemize}
Now count every path with the sink weight of its start, which is also the weight of the lowest piece of $M$ at its end. The two inequalities give
\[
K_G=c\sum_\sigma\omega(\sigma)\ \le\ \sum_\sigma\omega(\sigma)\sum_{\pi\text{ from }\sigma}\operatorname{wt}(\sigma,\pi)\ \le\ \sum_{(M,D)}w(\operatorname{sink}(M))=E_G
\]
(Theorem~\ref{A:thm:EK}). This is a fractional version of
an injection: each start $\sigma$ sends out at least its share $c\,\omega(\sigma)$, and no target $(M,D)$ receives more than its own weight $w(\operatorname{sink}(M))$.

\begin{example}\label{O:ex:P5}
Let $G$ be the path with vertices $1,2,3,4,5$ in this order, and let $\lambda=(3,2)$, so $b=2$ and $d=1$. The only triple is $135$, and the remaining vertices form
the pair $24$. So there is one start; its base is the pair $24$, of weight $1$, and $c=1$, so $K_G=1$. The three ways to split $135$ put the pair $35$, $15$ or $13$ on top of $24$, and leave
the vertex $1$, $3$ or $5$. None of these pairs commutes with $24$, because no three vertices of $\{2,3,4,5\}$, of $\{1,2,4,5\}$ or of
$\{1,2,3,4\}$ are pairwise non-adjacent. So all three choices are valid, each has weight $1$, and the outgoing weight is $3$.

For $E_G$, choose the vertex $v$ of $D$ and divide the other four vertices into two pairs that do not commute; each such division gives two
connected heaps, since either pair may be the lower one. All lowest pieces are pairs, of weight $1$, since a big piece has six vertices. For $v=1$ the only division is $24,35$; for $v=5$ it is $13,24$; for
$v=3$ there are two, $14,25$ and $15,24$. For $v=2$ the only division is $14,35$, and these pairs commute because $135$ is a triple;
$v=4$ is symmetric. So $E_G=2\,(1+1+2)=8$ and $c_{(3,2)}(G)=E_G-K_G=8-1=7$. The full expansion is $X_G=e_{(2,2,1)}+7e_{(3,2)}+3e_{(4,1)}+5e_{(5)}$.
\end{example}

\subsection{Part B: independence number at least four}\label{O:sec:B}

\paragraph{Blow-ups.} A \emph{blow-up} of $G$ replaces each vertex $v$ by a clique of some size $\mu(v)\ge0$. Theorem~B is proved in the
stronger form that all blow-ups of $G$ are $e$-positive (Theorem~\ref{B:thm:B}). The stronger form is needed for the induction: the reduction
step expresses the function of a blow-up of $G$ through functions of blow-ups of a smaller graph. The total number of
vertices does not decrease, but the number of vertices of the base graph does (Remark~\ref{B:rem:twobases}).

\paragraph{Homogeneous pairs and the averaging identity.} A \emph{homogeneous pair of cliques} is a pair of disjoint cliques $A,B$ such that every vertex
outside $A\cup B$ is adjacent to all or none of $A$, and to all or none of $B$ (from here on $B$ is a clique, no longer the complement
graph). The edges between $A$ and $B$ are arbitrary. The pair is \emph{crossing} if there are $a_1,a_2\in A$ and $b_1,b_2\in B$ with $a_1\sim b_1$, $a_2\sim b_2$,
$a_1\nadj b_2$, $a_2\nadj b_1$; these four vertices then induce a $4$-cycle.

Let $p=|A|\le q=|B|$. For $0\le k\le p$ let $G_k$ be the graph obtained from $G$ by changing only the edges between $A$ and $B$, so that $k$ vertices of $A$
have no neighbour in $B$ and the other $p-k$ are adjacent to all of $B$. In $G_k$ the neighbourhoods in $B$ of the
vertices of $A$ are nested. Theorem~\ref{B:thm:avg} states that
\[
X_G=\sum_{k=0}^pw_k\,X_{G_k},
\]
where $w_k$ is the probability that a uniformly random injection $\varphi\colon A\to B$ has exactly $k$ elements $a\in A$ with $a\nadj\varphi(a)$. So $X_G$ is a convex
combination of the $X_{G_k}$, and $G$ is $e$-positive if every $G_k$ with $w_k>0$ is. The proof counts colourings through the
sets of colours used on $A$ and on $B$; it holds for all graphs. The identity is not new in substance. It is due to Guay-Paquet
\cite{GP13} for incomparability graphs of $(3+1)$-free posets, and the extension to homogeneous pairs of cliques is contained in work of Crew, Haithcock, Reynes and
Spirkl \cite{CHRS22}. A direct proof is included. The strategy of finding a homogeneous pair of cliques from an induced $4$-cycle and then averaging
is also that of \cite{CHRS22}: they carry out the first step for $(3+1)$-free posets and suggest an extension to claw-free graphs with
further forbidden subgraphs.

\begin{example}\label{O:ex:F8}
Let $G$ have the vertices $u',u,a_1,a_2,b_1,b_2,v,v'$ and the edges $u'u$, $ua_1$, $ua_2$, $a_1a_2$, $a_1b_1$, $a_2b_2$, $b_1b_2$, $b_1v$, $b_2v$, $vv'$. It is connected, claw-free and net-free
with $\alpha(G)=4$, and $(\{a_1,a_2\},\{b_1,b_2\})$ is a crossing homogeneous pair. There are two injections, with $0$ and with $2$
non-adjacent pairs. So $X_G=\frac12X_{G_0}+\frac12X_{G_2}$, where in $G_0$ all edges between the two cliques are present and in $G_2$ none is. For instance
$c_{(4,4)}(G)=\frac12(32+64)=48$. The graph $G_2$ is disconnected, and $\alpha(G_0)=3$. Both are blow-ups of the
seven-vertex graph $G-b_2$, which is connected with independence number $4$; this is why the hypotheses are imposed on the base graph only.
\end{example}

\paragraph{Two types of induced $4$-cycles.} Let $G$ be connected, claw-free and net-free with $\alpha(G)\ge4$, and let $C$ be an induced $4$-cycle.
Lemma~\ref{B:lem:C4} describes how the other vertices attach to $C$: a vertex with a neighbour in $C$ is adjacent to at least three
vertices of $C$, or to exactly the two ends of one side of $C$. There are two types. In type~I, some vertex has no neighbour in $C$, and
the vertices attached to a single side occur only at one pair of opposite sides. In type~II, $C$ is \emph{dominating}, that is, every other vertex has a neighbour in $C$; all four sides
have attached vertices, and $\alpha(G)=4$.

\paragraph{Forced closure.} Suppose some induced $4$-cycle is not dominating. Its vertices form two opposite edges,
$A_0$ and $B_0$, and some vertex is adjacent to both ends of $A_0$ and to a vertex $z$ that has no neighbour in the cycle. If $(A_0,B_0)$ is not
a homogeneous pair, some outside vertex is adjacent to part of one of the cliques. Applying the description of $4$-cycles to a suitable
cycle inside the current pair shows that this vertex can be added to one of the two cliques, and that the situation
persists. The process stops after finitely many steps, at a crossing homogeneous pair of cliques (Lemma~\ref{B:lem:closure}).

\paragraph{The remaining case.} Suppose every induced $4$-cycle is dominating. Then $G$ is a PCA graph
(Proposition~\ref{B:prop:arc}). The proof constructs the arcs. Fix a stable set $S$ of maximum size $m\ge4$. The \emph{trace} of
a vertex $v$ is the set of elements of $S$ that are equal or adjacent to $v$; it has one or two elements, and vertices with the same trace
form a clique, called a class (Lemma~\ref{B:lem:classes}). Join two elements of $S$ if some vertex has both in its trace, or if
there is an edge between the classes with traces $\{s\}$ and $\{t\}$. The resulting graph on $S$ is a path or a cycle (Lemma~\ref{B:lem:linking}).
This places the classes in a cyclic order in which adjacent vertices lie in classes at distance at most two \eqref{B:eq:dist}. Within a class any
two vertices are comparable: one of them reaches at least as far forwards, and at most as far backwards, as the other
(Lemma~\ref{B:lem:compare}). So all vertices can be listed in one cyclic order, and in this order adjacency has an interval property: if
a vertex is joined forwards to another, then both are joined to everything between them (Lemma~\ref{B:lem:interval}). Assign to each vertex the arc
from its own position to its last forward neighbour, or to its own position if it has no forward neighbour (this right end is the number $R(i)$ in the proof of Proposition~\ref{B:prop:arc}). After a small extension that makes the right ends strictly increasing, no arc contains another, and two
arcs meet exactly if the vertices are adjacent.

\paragraph{The structure theorem.} Together these steps give Theorem~\ref{B:thm:structure}. For a connected claw-free, net-free graph $G$ with $\alpha(G)\ge4$, the following are
equivalent: (a)~$G$ is a PCA graph; (b)~$G$ has no crossing homogeneous pair of cliques; (c)~every induced $4$-cycle of $G$
is dominating. The proof of Theorem~B uses only (b)$\Rightarrow$(a). This implication is close to a theorem of Chudnovsky and Seymour, as quoted by King and
Reed \cite{KR11}: a connected quasi-line graph with no nonlinear homogeneous pair of cliques is a circular interval graph or a composition of linear interval strips. Here ``nonlinear''
means crossing in our terms, and circular interval graphs are the PCA graphs \cite{OPS11}. Graphs of the present
class are quasi-line \cite{NS15}. Theorem~\ref{B:thm:structure} is a sharpening within this class, with a self-contained proof.

\paragraph{Reduction and induction.} Suppose $(A,B)$ is a crossing homogeneous pair with crossing vertices $a_1,a_2,b_1,b_2$. Keep all vertices outside
$A\cup B$, and keep of $A\cup B$ only $a_1,a_2,b_1$, or only $b_1,b_2,a_1$. By Lemma~\ref{B:lem:reduction} each of these two induced subgraphs has fewer vertices
than $G$; it is again claw-free and net-free if $G$ is, connected if $G$ is, and has the same independence number. Moreover, for every blow-up of $G$ the averaging identity, applied to the
blown-up pair, gives a convex combination of blow-ups of one of the two subgraphs: in the first subgraph, copies of $a_1$ represent the vertices of $A$ adjacent to the whole of $B$, copies of
$a_2$ those adjacent to none of it, and copies of $b_1$ all of $B$; in the second the roles of $A$ and $B$ are exchanged. Which subgraph is used depends on which of the two blown-up cliques is smaller.

Theorem~\ref{B:thm:B} now follows by induction on the number of vertices of $G$. If $G$ is PCA, then so are its blow-ups
(Lemma~\ref{B:lem:pca-blow}), and \EXT{V} applies. If not, then $G$ has a crossing homogeneous pair by Theorem~\ref{B:thm:structure}. By the
reduction, $X$ of each blow-up of $G$ is a convex combination of $X$ of blow-ups of a smaller graph of the same class, and these are $e$-positive by induction.

\subsection{Main steps and their dependencies}\label{O:sec:table}

The table lists the main steps. The last column names the earlier rows, or the external input, used in the proof.

\begin{center}
\small
\begin{tabular}{@{}l>{\raggedright\arraybackslash}p{0.41\textwidth}>{\raggedright\arraybackslash}p{0.25\textwidth}>{\raggedright\arraybackslash}p{0.17\textwidth}@{}}
\toprule
 & step & statement & uses\\
\midrule
A1 & coefficients through formal roots & Lemmas~\ref{A:lem:roots}, \ref{A:lem:coeff}, \ref{A:lem:threeparts}, \ref{A:lem:twoparts} & \EXT{Sym}\\
A2 & logarithms count connected heaps & Proposition~\ref{A:prop:heaps} & ---\\
A3 & one part: vertex heaps & Lemma~\ref{A:lem:Dheaps} & A1, A2\\
A4 & commuting pairs & Lemmas~\ref{A:lem:i2}, \ref{A:lem:i3}, \ref{A:lem:i4} & ---\\
A5 & two equal parts: pair heaps & Proposition~\ref{A:prop:Mheaps} & A1--A4\\
A6 & outgoing weight at least $c$ & Lemmas~\ref{A:lem:localsum}, \ref{A:lem:out} & A4\\
A7 & incoming weight at most $1$ & Lemma~\ref{A:lem:in} & A4\\
A8 & two different parts & Theorem~\ref{A:thm:EK} & A1, A3, A5--A7\\
A9 & Theorem~A & Theorem~\ref{A:thm:main} & A1, A3, A5, A8\\
\midrule
B1 & averaging identity & Theorem~\ref{B:thm:avg} & \EXT{Sym}\\
B2 & two types of induced $4$-cycles & Lemma~\ref{B:lem:C4} & ---\\
B3 & forced closure & Lemma~\ref{B:lem:closure} & B2\\
B4 & arc model & Proposition~\ref{B:prop:arc} & B2\\
B5 & structure theorem & Theorem~\ref{B:thm:structure} & B2, B3, B4\\
B6 & blow-ups of PCA graphs are PCA & Lemma~\ref{B:lem:pca-blow} & ---\\
B7 & reduction & Lemma~\ref{B:lem:reduction} & B1\\
B8 & Theorem~B & Theorem~\ref{B:thm:B} & B5, B6, B7, \EXT{V}, \EXT{Sym}\\
\midrule
C1 & products over components & Lemma~\ref{B:lem:mult} & \EXT{Sym}\\
C2 & main theorem & Theorem~\ref{B:thm:main} & A9, B8, C1\\
\bottomrule
\end{tabular}
\end{center}

In A7 the dependence on A4 is only through the definition of pair heaps, which requires $i_3\le s_3^2$.

\subsection{Where each hypothesis is used}\label{O:sec:hyp}

Sections~\ref{A:sec:hyp} and~\ref{B:sec:hyp} show by examples that the hypotheses cannot be omitted. In Part~A, the bound $\alpha\le3$ is used almost everywhere, beginning with the three
formal roots. Claw-freeness gives that every vertex outside a triple is $B$-adjacent to some vertex of it, and it is used for
$i_2=s_1s_3$, $i_3\le s_3^2$ and $i_4=0$. Net-freeness excludes suns and is used for $i_3\le s_3^2$ and $i_4=0$. Connectedness is not used. For the claw one has
$c_{(2,2)}=-2$, and for the net $c_{(3,3)}=-6$; Section~\ref{A:sec:hyp} names the first step that fails for each.
In Part~B, all four hypotheses (claw-free, net-free, $\alpha\ge4$, connected) enter through the description of induced $4$-cycles, the forced closure (where claw-freeness is also used directly) and the arc model, hence through the structure
theorem, and the reduction passes them on to the smaller graphs. The averaging identity and the lemma on blow-ups of PCA graphs need none of them. If claw-freeness or net-freeness is omitted, the conclusion of
Theorem~B fails: $c_{(2,2,1)}(K_{1,4})=-3$ (Example~\ref{B:ex:claw}), and a net with one leaf extended by a further vertex has $c_{(4,3)}=-2$
(Example~\ref{B:ex:net}). If $\alpha\ge4$ or connectedness is omitted, the implication (b)$\Rightarrow$(a) of the structure theorem fails
(Example~\ref{B:ex:alpha}), but the examples given there are $e$-positive.

\section{Statements and conventions}\label{F:sec:statements}

All graphs are finite and simple. The definitions of all terms are collected in Section~\ref{F:sec:defs}.

\begin{theorem}[Main theorem, conditional]\label{F:thm:main}
Assume \EXT{V}: every proper circular arc graph is $e$-positive.
Then every graph with no induced claw and no induced net is $e$-positive.
\end{theorem}

\begin{theorem}[Theorem A]\label{F:thm:A}
Every graph with no induced claw, no induced net and independence number at most $3$ is $e$-positive.
\end{theorem}

\begin{theorem}[Theorem B]\label{F:thm:B}
Assume \EXT{V}. Then every connected graph with no induced claw, no induced net and independence number at least $4$ is
$e$-positive.
\end{theorem}

Theorem~\ref{F:thm:A} is unconditional. In the text it is called Theorem~A and Theorem~\ref{F:thm:B} is called
Theorem~B. Theorem~A is proved in Part~A, Theorem~B and Theorem~\ref{F:thm:main} in Part~B. The conclusion of
Theorem~\ref{F:thm:main} is the conjecture of Foley, Ho\`ang and Merkel \cite[Conjecture~22]{FHM19} discussed in
Section~\ref{P:sec:intro}.

\subsection*{External results used}

The proofs use two results that are not proved in this paper. They are referred to as \EXT{V} and \EXT{Sym}.
\begin{description}[leftmargin=1.6em]
\item[\EXT{V}] Every proper circular arc graph is $e$-positive. This is due to Vailaya
\cite[Lemma~6 and Theorem~21]{Vailaya26}: Theorem~21 of the preprint is stated for a
proper circular arc graph presented as the trace of a marked natural unit interval graph, and Lemma~6 of the preprint
states that every proper circular arc graph has such a presentation. Here ``proper circular arc graph'' and ``$e$-positive''
are taken in the sense of Definitions~\ref{F:def:pca} and~\ref{F:def:epos} below, which are the definitions of the formal
statement accompanying that preprint (Remark~\ref{F:rem:formal}). \EXT{V} is used in Part~B only.
\item[\EXT{Sym}] The fundamental theorem of symmetric functions: the products
$e_\lambda=e_{\lambda_1}e_{\lambda_2}\cdots$, $\lambda$ a partition of $n$, form a basis of the $\Q$-vector space of
homogeneous symmetric functions of degree $n$ in infinitely many variables with rational coefficients, and the
elementary symmetric polynomials $e_1,\dots,e_k$ in $k$ variables are algebraically independent over $\Q$ and generate
the ring of symmetric polynomials in $k$ variables; see \cite[Chapter~I, Section~2]{Macdonald95}. It is used to define the coefficients $c_\lambda(G)$
(Definition~\ref{F:def:epos}), in Lemma~\ref{F:lem:bridge}, and at the places where it is cited.
\end{description}

No other external theorem is used in a proof. The examples of Section~\ref{B:sec:hyp}, which are not part of any
proof, also use the expansion of $X_G$ in power sums (\cite[Theorem~2.5]{Stanley95}) and Newton's identities. In particular, no characterisation of proper circular arc graphs by forbidden
induced subgraphs is used: Part~B constructs arc representations directly.

\section{Definitions}\label{F:sec:defs}

\begin{definition}[Graphs]\label{F:def:graph}
A \emph{graph} $G=(V,E)$ consists of a finite set $V=V(G)$ of vertices (possibly empty) and a set $E=E(G)$ of
two-element subsets of $V$, the edges. We write $n=|V|$, and $u\sim v$ if $\{u,v\}\in E$ (so $u\sim v$ implies
$u\neq v$); $u\nsim v$ means that $u\neq v$ and $\{u,v\}\notin E$. For $v\in V$, $N(v)=\{u: u\sim v\}$ and
$N[v]=N(v)\cup\{v\}$. For $S\subseteq V$, the \emph{induced subgraph} $G[S]$ has vertex set $S$ and edge set
$\{e\in E: e\subseteq S\}$, and $G-S=G[V\setminus S]$. A graph $H$ is an \emph{induced subgraph of} $G$ if $H$ is
isomorphic to $G[S]$ for some $S\subseteq V$. A set $S\subseteq V$ is \emph{stable} if no two of its vertices are
adjacent, and a \emph{clique} if every two distinct vertices of it are adjacent. The \emph{independence number}
$\alpha(G)$ is the largest size of a stable set. $G$ is \emph{connected} if $V\neq\emptyset$ and for all $u,v\in V$
there is a path from $u$ to $v$; the \emph{components} of $G$ are its maximal connected induced subgraphs.
\end{definition}

\begin{definition}[Claw and net]\label{F:def:clawnet}
The \emph{claw} is the graph on $\{c,x,y,z\}$ with edges $cx,cy,cz$. The \emph{net} is the graph on
$\{a,b,c,a',b',c'\}$ with edges $ab,bc,ca,aa',bb',cc'$. A graph $G$ is \emph{claw-free} (\emph{net-free}) if no
induced subgraph of $G$ is isomorphic to the claw (to the net).
\end{definition}

\begin{definition}[Chromatic symmetric function]\label{F:def:X}
A \emph{proper colouring} of $G$ is a map $\kappa\colon V\to\{1,2,3,\dots\}$ with $\kappa(u)\neq\kappa(v)$ whenever
$u\sim v$. The \emph{chromatic symmetric function} of $G$ is the formal power series
\[
  X_G=\sum_{\kappa}\ \prod_{v\in V}x_{\kappa(v)}
\]
in the variables $x_1,x_2,\dots$, the sum being over all proper colourings of $G$. It is homogeneous of degree $n$ and
invariant under all permutations of the variables, because the set of proper colourings is invariant under permuting
colours. For the graph with no vertices, $X_G=1$.
\end{definition}

\begin{definition}[$e$-positivity]\label{F:def:epos}
For $k\ge 1$ let $e_k=\sum_{i_1<\dots<i_k}x_{i_1}\cdots x_{i_k}$, and $e_0=1$. A \emph{partition} $\lambda$ of $n$ is a
weakly decreasing sequence $\lambda_1\ge\dots\ge\lambda_\ell\ge 1$ of integers with sum $n$ ($\ell=\ell(\lambda)$ is
its length; the empty sequence is the partition of $0$); $e_\lambda=e_{\lambda_1}\cdots e_{\lambda_\ell}$. By
\EXT{Sym} there are unique rational numbers $c_\lambda(G)$, $\lambda$ a partition of $n$, with
\[
  X_G=\sum_{\lambda}c_\lambda(G)\,e_\lambda .
\]
The graph $G$ is \emph{$e$-positive} if $c_\lambda(G)\ge 0$ for every partition $\lambda$ of $n$.
\end{definition}

\begin{definition}[Proper circular arc graphs]\label{F:def:pca}
For real numbers $s$ and $\ell$ with $0\le\ell<1$ let $\mathrm{Arc}(s,\ell)$ be the image of the closed interval
$[s,s+\ell]$ in the circle $\R/\Z$. A graph $G=(V,E)$ is a \emph{proper circular arc graph} if there are functions
$s,\ell\colon V\to\R$ with $0\le\ell(v)<1$ for all $v$ such that, writing $A_v=\mathrm{Arc}(s(v),\ell(v))$,
\begin{enumerate}[label=(\roman*)]
\item for all $u\ne v$ in $V$, $A_u\not\subseteq A_v$;
\item for all $u,v\in V$: $u\sim v$ if and only if $u\ne v$ and $A_u\cap A_v\neq\emptyset$.
\end{enumerate}
The graph with no vertices is a proper circular arc graph.
\end{definition}

\begin{remark}[The formal statement of \EXT{V}]\label{F:rem:formal}
Vailaya's preprint \cite{Vailaya26} is accompanied by a formalization in Lean~4
(\texttt{github.com/goombamaui/ProperCircularArcGraphs}, commit \texttt{9c0f9ab}; the statement referred to here is
the theorem \texttt{pca\_epositive} in the file \texttt{comparator/Challenge.lean}; in the file \texttt{comparator/Solution.lean} it is derived from the library theorem \path{ProperCircularArc.pca_graph_epositive_infinite}). Its statement that every proper circular arc graph is $e$-positive uses the
definition of proper circular arc graphs in Definition~\ref{F:def:pca} for an arbitrary graph on a finite vertex type,
and expresses $e$-positivity as follows: there is a polynomial $P$ with non-negative rational coefficients in
variables $y_0,y_1,\dots$ such that for every $N\ge 0$ the polynomial
$X_G(x_1,\dots,x_N)=\sum_{\kappa\colon V\to\{1,\dots,N\}\ \mathrm{proper}}\prod_v x_{\kappa(v)}$ equals
$P$ evaluated at $y_j=e_{j+1}(x_1,\dots,x_N)$. Section~\ref{F:sec:bridge} shows that this implies $e$-positivity in the
sense of Definition~\ref{F:def:epos}.
\end{remark}

\subsection{From the formal statement to Definition~\ref{F:def:epos}}\label{F:sec:bridge}

\begin{lemma}\label{F:lem:bridge}
Let $G$ be a graph with $n$ vertices. Suppose there is a polynomial $P\in\Q[y_0,y_1,\dots]$ with non-negative
coefficients such that for every $N\ge 0$,
\[
X_G(x_1,\dots,x_N)=P\bigl(e_1(x_1,\dots,x_N),\,e_2(x_1,\dots,x_N),\,\dots\bigr),
\]
where $y_j$ is replaced by $e_{j+1}(x_1,\dots,x_N)$ for every $j\ge0$. Then $G$ is $e$-positive in the sense of Definition~\ref{F:def:epos}.
\end{lemma}

\begin{proof}
\Step{1} Give $y_j$ the degree $j+1$, and let $P_n$ be the sum of the terms of $P$ of degree $n$; its coefficients are
non-negative. Let $m$ be larger than $n$ and larger than every $j+1$ with $y_j$ occurring in $P$, and take $N=m$.
For every monomial $y^{a}=\prod_j y_j^{a_j}$ the polynomial $\prod_j e_{j+1}(x_1,\dots,x_N)^{a_j}$ is homogeneous of
degree $\sum_j a_j(j+1)$ in $x$. Since $X_G(x_1,\dots,x_N)$ is homogeneous of degree $n$, comparing homogeneous
components of degree $n$ gives $X_G(x_1,\dots,x_N)=P_n(e_1,\dots,e_N)$.

\Step{2} A monomial $y^a$ of degree $n$ corresponds to the partition $\lambda(a)$ of $n$ having $a_j$ parts equal to
$j+1$, and its image is $e_{\lambda(a)}(x_1,\dots,x_N)$; different monomials give different partitions. So
$X_G(x_1,\dots,x_N)=\sum_{\lambda}d_\lambda\,e_\lambda(x_1,\dots,x_N)$, where the sum is over partitions of $n$,
$d_{\lambda(a)}$ is the coefficient of $y^a$ in $P_n$, and $d_\lambda\ge 0$.

\Step{3} Setting $x_i=0$ for $i>N$ in Definition~\ref{F:def:epos} gives
\[
X_G(x_1,\dots,x_N)=\sum_\lambda c_\lambda(G)\,e_\lambda(x_1,\dots,x_N).
\]
All partitions $\lambda$ of $n$ have parts
at most $n\le N$. By \EXT{Sym}, $e_1,\dots,e_N$ in $N$ variables are algebraically independent, so the polynomials
$e_\lambda(x_1,\dots,x_N)$, $\lambda$ a partition of $n$, are linearly independent. Hence $c_\lambda(G)=d_\lambda\ge 0$
for all $\lambda$.
\end{proof}

\part*{Part A. Independence number at most three}

\providecommand{\CLAW}{\textbf{[CLAW]}}
\providecommand{\NET}{\textbf{[NET]}}
\providecommand{\ALPHA}{\textbf{[ALPHA]}}
\providecommand{\Avia}[2]{(via #1: #2)}
\providecommand{\supp}{\operatorname{supp}}
\providecommand{\RQ}{R_{\Q}}
\providecommand{\ao}{\operatorname{ao}}
\providecommand{\tc}{\operatorname{t}}
\providecommand{\Bd}{\mathrel{\overset{B}{\sim}}}

\section{Graphs of independence number at most three: statement and algebraic set-up}
\label{A:sec:setup}

This part proves the following theorem.

\begin{theorem}[Theorem~A; Theorem~\ref{F:thm:A}]\label{A:thm:main}
Let $G$ be a finite simple graph with no induced claw, no induced net, and $\alpha(G)\le 3$.
Then every coefficient $c_\lambda(G)$ in $X_G=\sum_\lambda c_\lambda(G)e_\lambda$ is non-negative.
\end{theorem}

No connectivity assumption is made. The graph with no vertices is allowed; its chromatic symmetric function is
$1=e_\varnothing$.

The lemmas, propositions and theorems of Sections~\ref{A:sec:setup}, \ref{A:sec:heaps} and~\ref{A:sec:pairs}, as well as Lemma~\ref{A:lem:choose} and
Theorem~\ref{A:thm:EK}, name in their statements those of the three hypotheses under which they are proved. The other definitions and statements that depend on
the hypotheses rely on standing assumptions:
\begin{itemize}
\item in the subsection ``Pair heaps'' of Section~\ref{A:sec:pairs}, and in Section~\ref{A:sec:insertion} from the subsection ``States, choices and peelable
pairs'' to the end of the section, $G$ is claw-free and net-free with $\alpha(G)\le3$;
\item in the subsection ``Starts, paths and targets'' of Section~\ref{A:sec:insertion}, in addition, $b,d\ge1$, $n=2b+d$ and $m=\min(b,d)$.
\end{itemize}

The coefficients $c_\lambda(G)$ are those of Definition~\ref{F:def:epos}, which rests on \EXT{Sym}. Apart from this definition, \EXT{Sym} is
used in Part~A only in Step~4 of the proof of Lemma~\ref{A:lem:coeff}.

\subsection{The complement graph}

Let $B$ be the complement of $G$: it has vertex set $V$, and two distinct vertices are \emph{$B$-adjacent}, written
$u\Bd v$, if and only if they are not adjacent in $G$. An edge of $B$ is called a \emph{$B$-edge}. When vertices are
denoted by letters, a word such as $xy$ or $xyz$ denotes the set $\{x,y\}$ or $\{x,y,z\}$.

\begin{definition}\label{A:def:pairtriple}
A \emph{pair} is a set of two $B$-adjacent vertices. A \emph{triple} is a set of three pairwise $B$-adjacent vertices.
A \emph{$K_4$} is a set of four pairwise $B$-adjacent vertices. A \emph{sun} is a sequence of six distinct
vertices $(x_1,x_2,x_3;y_1,y_2,y_3)$ such that $x_1x_2x_3$ is a triple, no two of $y_1,y_2,y_3$ are $B$-adjacent, and for
all $i,j\in\{1,2,3\}$ the vertex $y_i$ is $B$-adjacent to $x_j$ if $j\neq i$ and not $B$-adjacent to $x_i$.
\end{definition}

Pairs, triples and $K_4$'s are exactly the stable sets of $G$ of sizes two, three and four. Hence $\alpha(G)\le 3$ if and
only if there is no $K_4$. For a triple $T$ and a vertex $v\notin T$ put
\[
N_T(v)=\{u\in T: u\Bd v\}.
\]

\begin{lemma}\label{A:lem:translate}
\begin{enumerate}[label=(\alph*)]
\item If $\alpha(G)\le 3$, then $|N_T(v)|\le 2$ for every triple $T$ and every $v\in V\setminus T$.
\item If $G$ is claw-free, then $|N_T(v)|\ge 1$ for every triple $T$ and every $v\in V\setminus T$.
\item If $G$ is net-free, then there is no sun.
\end{enumerate}
\end{lemma}
\begin{proof}
\Step{1} (a) If $|N_T(v)|=3$, then $T\cup\{v\}$ is a $K_4$, which is excluded \ALPHA.

\Step{2} (b) If $N_T(v)=\varnothing$, then $v$ is adjacent in $G$ to all three vertices of $T$, and $T$ is stable in $G$. So
$G[T\cup\{v\}]$ is a claw, which is excluded \CLAW.

\Step{3} (c) Let $(x_1,x_2,x_3;y_1,y_2,y_3)$ be a sun. In $G$ the vertices $y_1,y_2,y_3$ are pairwise adjacent, the vertices
$x_1,x_2,x_3$ are pairwise non-adjacent, and $x_i$ is adjacent to $y_i$ and to neither $y_j$ with $j\ne i$. So $G$ induces on these
six vertices a triangle $y_1y_2y_3$ with one pendant vertex $x_i$ attached to each $y_i$, that is, a net. This is
excluded \NET.
\end{proof}

\subsection{The square-zero ring}

Let
\[
R=\Z[z_v:v\in V]/(z_v^2:v\in V),\qquad \RQ=\Q[z_v:v\in V]/(z_v^2:v\in V).
\]
For $S\subseteq V$ put $z^S=\prod_{v\in S}z_v$, with $z^\varnothing=1$. The monomials $z^S$, $S\subseteq V$, form a $\Z$-basis
of $R$ and a $\Q$-basis of $\RQ$, so $R\subseteq\RQ$. We write $\coef{z^S}{f}$ for the coefficient of $z^S$ in $f\in\RQ$. For all
$f,g\in\RQ$,
\begin{equation}\label{A:eq:product}
\coef{z^S}{(fg)}=\sum_{S'\sqcup S''=S}\coef{z^{S'}}{f}\cdot\coef{z^{S''}}{g},\qquad\text{since } z^{S'}z^{S''}=
\begin{cases}z^{S'\cup S''}&\text{if }S'\cap S''=\varnothing,\\0&\text{otherwise.}\end{cases}
\end{equation}
The sum runs over \emph{ordered} pairs $(S',S'')$ of disjoint sets with union $S$. For $f,g\in\RQ$, the notation $f\ge g$ means
$\coef{z^S}{f}\ge\coef{z^S}{g}$ for all $S\subseteq V$.

For $i\ge0$ let $s_i=\sum z^S\in R$, summed over the stable sets $S$ of $G$ with $|S|=i$. Thus $s_0=1$, $s_1=\sum_v z_v$, $s_2$ is the sum of
$z^e$ over pairs $e$, and $s_3$ is the sum of $z^T$ over triples $T$. If $\alpha(G)\le3$ then $s_i=0$ for $i\ge4$ \ALPHA.

The computations take place in $\RQ$ because logarithms are used. Integrality of intermediate quantities plays no role:
only signs of coefficients matter at the end.

\subsection{Symmetric polynomials in three formal roots}

Let $\Lambda_3\subseteq\Q[r_1,r_2,r_3]$ be the ring of symmetric polynomials in three variables, and let
$\epsilon_1=r_1+r_2+r_3$, $\epsilon_2=r_1r_2+r_1r_3+r_2r_3$, $\epsilon_3=r_1r_2r_3$.

\begin{lemma}\label{A:lem:roots}
The elements $\epsilon_1,\epsilon_2,\epsilon_3$ are algebraically independent over $\Q$ and generate the $\Q$-algebra $\Lambda_3$.
Consequently there is a unique $\Q$-algebra homomorphism
\[
\phi=\phi_G:\Lambda_3\to\RQ,\qquad \phi(\epsilon_i)=s_i\quad(i=1,2,3).
\]
If $f\in\Lambda_3$ is homogeneous of degree $d$ in $r_1,r_2,r_3$, then $\coef{z^S}{\phi(f)}=0$ whenever $|S|\ne d$.
\end{lemma}
\begin{proof}
\Step{1} Order the monomials $r_1^{i}r_2^{j}r_3^{k}$ lexicographically by $(i,j,k)$. This order is compatible with multiplication, so the
leading monomial of a product is the product of the leading monomials. The leading monomial of
$\epsilon_1^a\epsilon_2^b\epsilon_3^c$ is $r_1^{a+b+c}r_2^{b+c}r_3^{c}$, with coefficient $1$. Different $(a,b,c)$ give different leading monomials.
Hence the products $\epsilon_1^a\epsilon_2^b\epsilon_3^c$ are linearly independent, which is algebraic independence.

\Step{2} Let $0\ne f\in\Lambda_3$ be homogeneous of degree $d$, with leading term $\gamma r_1^ir_2^jr_3^k$. Permuting the variables does not change
$f$, so every rearrangement of $(i,j,k)$ occurs as an exponent in $f$, and maximality gives $i\ge j\ge k$. Then
$f-\gamma\epsilon_1^{i-j}\epsilon_2^{j-k}\epsilon_3^{k}$ is symmetric, homogeneous of degree $d$, and is zero or has a smaller leading monomial. There
are finitely many monomials of degree $d$, so after finitely many such subtractions the result is zero, and $f$ is a polynomial in
$\epsilon_1,\epsilon_2,\epsilon_3$. Every element of $\Lambda_3$ is a sum of homogeneous elements of $\Lambda_3$, so the generation claim follows.

\Step{3} By Steps 1 and 2, $\Lambda_3$ is a polynomial ring in $\epsilon_1,\epsilon_2,\epsilon_3$. So the images of the generators may be prescribed
arbitrarily in the commutative $\Q$-algebra $\RQ$, and they determine the homomorphism.

\Step{4} By Step 2, a homogeneous $f$ of degree $d$ is a linear combination of products
$\epsilon_1^a\epsilon_2^b\epsilon_3^c$ with $a+2b+3c=d$. The image of such a product is $s_1^as_2^bs_3^c$, which is a combination of monomials $z^S$ with
$|S|=a+2b+3c=d$.
\end{proof}

The homomorphism $\phi$ is applied coefficientwise to polynomials and power series with coefficients in $\Lambda_3$; this is again a ring
homomorphism. If $F\in 1+t\Lambda_3[[t]]$, then $\phi(\log F)=\log\phi(F)$, because $\log F=-\sum_{k\ge1}(1-F)^k/k$, where only finitely many summands
contribute to each power of $t$.

The following elements of $\Lambda_3$ are used.
\begin{itemize}
\item For a partition $\lambda$ with at most three parts, written $(\lambda_1,\lambda_2,\lambda_3)$ after appending zeros if necessary,
$m_\lambda$ is the sum of the \emph{distinct} monomials $r_1^{k_1}r_2^{k_2}r_3^{k_3}$ for which $(k_1,k_2,k_3)$ is a rearrangement of
$(\lambda_1,\lambda_2,\lambda_3)$. In particular $m_\varnothing=1$.
\item For $d\ge1$, $p_d(r)=r_1^d+r_2^d+r_3^d$.
\item Put $q_1=r_2r_3$, $q_2=r_1r_3$, $q_3=r_1r_2$. A permutation of $r_1,r_2,r_3$ permutes $q_1,q_2,q_3$, so every symmetric
polynomial in $q_1,q_2,q_3$ lies in $\Lambda_3$. For $b\ge1$, $p_b(q)=q_1^b+q_2^b+q_3^b$. Moreover
\begin{equation}\label{A:eq:qrelations}
q_kr_k=\epsilon_3\ (k=1,2,3),\quad
q_1+q_2+q_3=\epsilon_2,\quad
q_1q_2+q_1q_3+q_2q_3=\epsilon_1\epsilon_3,\quad
q_1q_2q_3=\epsilon_3^2 .
\end{equation}
The third identity holds because $q_1q_2=r_3\epsilon_3$, $q_1q_3=r_2\epsilon_3$ and $q_2q_3=r_1\epsilon_3$.
\end{itemize}

\subsection{Coefficients as coefficients in the square-zero ring}

\begin{lemma}\label{A:lem:coeff}
Let $\alpha(G)\le3$ and let $\lambda$ be a partition of $n=|V|$. If $\lambda$ has more than three parts, then $c_\lambda(G)=0$. If $\lambda$ has at most
three parts, then $c_\lambda(G)=\coef{z^V}{\phi(m_\lambda)}$.
\end{lemma}
\begin{proof}
\Step{1} Let $N\ge1$, and set $x_i=0$ for $i>N$ in all symmetric functions. A proper colouring with colours in $\{1,\dots,N\}$ is the same thing as an ordered
$N$-tuple $(S_1,\dots,S_N)$ of pairwise disjoint stable sets, possibly empty, with union $V$, where $S_i$ is the set of vertices of colour $i$. Its
contribution to $X_G$ is $\prod_ix_i^{|S_i|}$. Each $S_i$ has at most three elements \ALPHA. By \eqref{A:eq:product} applied to a product of $N$ factors,
\[
X_G(x_1,\dots,x_N)=\coef{z^V}{\prod_{i=1}^N\bigl(1+s_1x_i+s_2x_i^2+s_3x_i^3\bigr)}.
\]

\Step{2} In $\Lambda_3[x_1,\dots,x_N]$,
\[
\prod_{i=1}^N\bigl(1+\epsilon_1x_i+\epsilon_2x_i^2+\epsilon_3x_i^3\bigr)=\prod_{i=1}^N\prod_{j=1}^3(1+r_jx_i)
=\prod_{j=1}^3\ \sum_{k\ge0}r_j^k\,e_k(x_1,\dots,x_N).
\]
Expanding the last product gives the sum of the products
$r_1^{k_1}r_2^{k_2}r_3^{k_3}\,e_{k_1}e_{k_2}e_{k_3}$ over all triples $(k_1,k_2,k_3)$ of non-negative integers. Grouping the triples
$(k_1,k_2,k_3)$ according to their decreasing rearrangement gives
\[
\sum_\lambda m_\lambda\,e_\lambda(x_1,\dots,x_N),
\]
summed over the partitions $\lambda$ with at most three parts;
here $e_0=1$, so parts equal to zero may be omitted. (The sum is finite, since $e_k(x_1,\dots,x_N)=0$ for $k>N$.)

\Step{3} Apply $\phi$ to the identity of Step 2 and take $\coef{z^V}{}$. By Step 1,
\[
X_G(x_1,\dots,x_N)=\sum_{\lambda}\coef{z^V}{\phi(m_\lambda)}\;e_\lambda(x_1,\dots,x_N).
\]
Since $m_\lambda$ is homogeneous of degree $|\lambda|$, Lemma~\ref{A:lem:roots} shows that only partitions $\lambda$ of $n$ contribute.

\Step{4} The identity of Step 3 holds for every $N$, and a symmetric function is determined by its specialisations to $x_1,\dots,x_N$ for all $N$.
Hence $X_G=\sum_\lambda\coef{z^V}{\phi(m_\lambda)}\,e_\lambda$, summed over the partitions of $n$ with at most three parts. Because the
$e_\lambda$ with $\lambda$ a partition of $n$ are linearly independent \EXT{Sym}, comparing coefficients gives both claims. For $n=0$ the formula reads
$c_\varnothing(G)=\coef{z^\varnothing}{1}=1$.
\end{proof}

\begin{lemma}\label{A:lem:threeparts}
Let $\alpha(G)\le 3$, let $\lambda=(a,b,c)$ be a partition of $n$ with $a\ge b\ge c\ge1$, and let $\mu$ be the partition obtained from
$(a-1,b-1,c-1)$ by deleting zeros. Then
\[
c_\lambda(G)=\sum_{T}c_\mu(G-T),
\]
where the sum runs over all triples $T$. If $\mu=\varnothing$, then each $G-T$ has no vertices and $c_\varnothing(G-T)=1$.
\end{lemma}
\begin{proof}
\Step{1} Every monomial of $m_\lambda$ has all exponents at least $1$. Subtracting $1$ from each exponent is a bijection from the rearrangements of
$(a,b,c)$ onto the rearrangements of $(a-1,b-1,c-1)$. Hence $m_\lambda=\epsilon_3m_\mu$ and $\phi(m_\lambda)=s_3\,\phi(m_\mu)$.

\Step{2} By \eqref{A:eq:product}, $\coef{z^V}{\bigl(s_3\phi_G(m_\mu)\bigr)}=\sum_T\coef{z^{V\setminus T}}{\phi_G(m_\mu)}$.

\Step{3} Let $S\subseteq V$. Let $\pi_S:\RQ(G)\to\RQ(G[S])$ be the $\Q$-algebra homomorphism with $\pi_S(z_v)=z_v$ for $v\in S$ and $\pi_S(z_v)=0$ for $v\notin S$.
It is well defined because it sends each $z_v^2$ to $0$. It satisfies $\coef{z^S}{f}=\coef{z^S}{\pi_S(f)}$. The stable
sets of $G[S]$ are exactly the stable sets of $G$ contained in $S$, so $\pi_S(s_i(G))=s_i(G[S])$. Therefore the homomorphisms $\pi_S\circ\phi_G$ and
$\phi_{G[S]}$ agree on $\epsilon_1,\epsilon_2,\epsilon_3$, and so they are equal. This gives
\begin{equation}\label{A:eq:restrict}
\coef{z^S}{\phi_G(f)}=\coef{z^S}{\phi_{G[S]}(f)}\qquad(f\in\Lambda_3,\ S\subseteq V).
\end{equation}

\Step{4} Take $S=V\setminus T$ in \eqref{A:eq:restrict}. Since $\alpha(G-T)\le\alpha(G)\le3$ \ALPHA, Lemma~\ref{A:lem:coeff} applies to $G-T$ and gives
$\coef{z^{V\setminus T}}{\phi_G(m_\mu)}=c_\mu(G-T)$. Together with Steps 1 and 2 this proves the formula. If $\mu=\varnothing$, then $n=3$, and
$G-T$ has no vertices.
\end{proof}

\begin{lemma}\label{A:lem:twoparts}
Let $\alpha(G)\le 3$ and let $b,d\ge1$.
\begin{enumerate}[label=(\alph*)]
\item If $n=2b$, then $c_{(b,b)}(G)=\coef{z^V}{\phi(p_b(q))}$.
\item If $n=2b+d$, then $c_{(b+d,b)}(G)=\coef{z^V}{\phi(E)}-\coef{z^V}{\phi(K)}$, where
\[
E=p_b(q)\,p_d(r),\qquad K=q_1^br_1^d+q_2^br_2^d+q_3^br_3^d .
\]
\item The polynomial $K$ satisfies
\begin{equation}\label{A:eq:K}
K=\begin{cases}\epsilon_3^{\,d}\;p_{b-d}(q)&\text{if }b>d,\\ \epsilon_3^{\,b}\;p_{d-b}(r)&\text{if }b<d,\\ 3\,\epsilon_3^{\,b}&\text{if }b=d.\end{cases}
\end{equation}
\end{enumerate}
\end{lemma}
\begin{proof}
\Step{1} The distinct rearrangements of $(b,b,0)$ are three in number, and
$m_{(b,b)}=r_2^br_3^b+r_1^br_3^b+r_1^br_2^b=q_1^b+q_2^b+q_3^b$. Lemma~\ref{A:lem:coeff} gives (a).

\Step{2} The numbers $b+d,b,0$ are distinct, so $m_{(b+d,b)}$ is the sum of the six monomials $r_i^{b+d}r_j^b$ with $i\neq j$. For each $k$, let
$\{i,j,k\}=\{1,2,3\}$; the two monomials not involving $r_k$ have sum $(r_ir_j)^b(r_i^d+r_j^d)=q_k^b\,(p_d(r)-r_k^d)$. Summing over $k$ gives
$m_{(b+d,b)}=p_b(q)p_d(r)-\sum_kq_k^br_k^d=E-K$. Lemma~\ref{A:lem:coeff} gives (b).

\Step{3} By \eqref{A:eq:qrelations}, $q_kr_k=\epsilon_3$. If $b>d$, then $q_k^br_k^d=\epsilon_3^dq_k^{b-d}$. If $b<d$, then
$q_k^br_k^d=\epsilon_3^br_k^{d-b}$. If $b=d$, then $q_k^br_k^d=\epsilon_3^b$. Summing over $k=1,2,3$ gives (c).
\end{proof}

\section{Heaps}\label{A:sec:heaps}

\subsection{Acyclic orientations and the logarithm}

Let $C$ be a finite set and let $\mathcal N$ be a simple graph with vertex set $C$. Two distinct elements of $C$ that are not adjacent in $\mathcal N$ are said to
\emph{commute}. A subset of $C$ is \emph{$\mathcal N$-stable} if its elements pairwise commute. For $A\subseteq C$, an \emph{acyclic orientation} of the induced subgraph
$\mathcal N[A]$ is a choice of direction for each edge that creates no directed cycle. In a directed graph, a \emph{sink} is a vertex with no outgoing edge and a
\emph{source} is a vertex with no incoming edge; an isolated vertex is both.

Every acyclic orientation of a finite non-empty graph has a sink: a walk that follows outgoing edges never repeats a vertex, so it stops, and it stops at a sink. Two distinct sinks
are not adjacent, since an edge between them would be outgoing for one of them; two distinct sources are not adjacent, since an edge between them would be incoming for one of them. Hence
\begin{equation}\label{A:eq:sinksstable}
\text{the set of sinks and the set of sources of an acyclic orientation are $\mathcal N$-stable.}
\end{equation}

Let $\ao(A)$ be the number of acyclic orientations of $\mathcal N[A]$, with $\ao(\varnothing)=1$. For $A\neq\varnothing$ and $g\in A$, let $\tc(A,g)$ be the number of acyclic
orientations of $\mathcal N[A]$ whose set of sinks is exactly $\{g\}$.

Let $x_g$ $(g\in C)$ be commuting indeterminates, put $x^A=\prod_{g\in A}x_g$ for $A\subseteq C$, and work in the power series ring $\Q[[x_g:g\in C]]$. Let
\[
J=\sum_{S\subseteq C,\ S\ \mathcal N\text{-stable}}(-1)^{|S|}x^S .
\]
Its constant term is $1$, so $1/J$ and $\log J=-\sum_{k\ge1}(1-J)^k/k$ are defined.

\begin{lemma}\label{A:lem:ext}
Let $S\subseteq A\subseteq C$ with $S$ $\mathcal N$-stable. The number of acyclic orientations of $\mathcal N[A]$ in which every element of $S$ is a sink equals
$\ao(A\setminus S)$.
\end{lemma}
\begin{proof}
\Step{1} Restriction to $A\setminus S$ sends an acyclic orientation of $\mathcal N[A]$ to an acyclic orientation of $\mathcal N[A\setminus S]$.

\Step{2} Conversely, let $o$ be an acyclic orientation of $\mathcal N[A\setminus S]$. There are no edges inside $S$. In an orientation of $\mathcal N[A]$ that extends $o$ and in which every element
of $S$ is a sink, every edge between $A\setminus S$ and $S$ must be directed towards $S$; so there is at most one such extension. Directing these edges in this way does give an acyclic
orientation: a directed cycle could not pass through an element of $S$, because such an element has no outgoing edge, and it could not lie in $A\setminus S$, because $o$ is acyclic.

\Step{3} So restriction is a bijection from the orientations counted in the lemma onto the acyclic orientations of $\mathcal N[A\setminus S]$.
\end{proof}

\begin{lemma}\label{A:lem:inverse}
For every $A\subseteq C$, the coefficient of $x^A$ in $1/J$ is $\ao(A)$.
\end{lemma}
\begin{proof}
\Step{1} Let $a(A)$ be the coefficient of $x^A$ in $1/J$. The constant term gives $a(\varnothing)=1$. Let $A\ne\varnothing$. If a product of two monomials equals $x^A$, then the two monomials are $x^S$ and
$x^{A\setminus S}$ for some $S\subseteq A$. Comparing coefficients of $x^A$ in $J\cdot(1/J)=1$ gives
\begin{equation}\label{A:eq:recursion}
\sum_{S\subseteq A,\ S\ \mathcal N\text{-stable}}(-1)^{|S|}a(A\setminus S)=0 .
\end{equation}
The term $S=\varnothing$ is $a(A)$, so \eqref{A:eq:recursion} determines all values $a(A)$ by induction on $|A|$ from $a(\varnothing)=1$.

\Step{2} It suffices to show that $\ao$ satisfies \eqref{A:eq:recursion}, since $\ao(\varnothing)=1$. Let $A\ne\varnothing$. For an acyclic orientation $o$ of $\mathcal N[A]$ let $\sigma(o)$ be its set of sinks. By
Lemma~\ref{A:lem:ext},
\[
\sum_{S\ \text{stable}}(-1)^{|S|}\ao(A\setminus S)=\sum_{S\ \text{stable}}(-1)^{|S|}\,\#\{o:S\subseteq\sigma(o)\}=\sum_{o}\ \sum_{S\subseteq\sigma(o)}(-1)^{|S|}.
\]
In the last expression $S$ runs over all subsets of $\sigma(o)$, because they are all stable by \eqref{A:eq:sinksstable}. Since $\sigma(o)\neq\varnothing$, each inner sum is $0$.
\end{proof}

\begin{lemma}\label{A:lem:log}
Let $\varnothing\ne A\subseteq C$ and $g\in A$. The coefficient of $x^A$ in $-\log J$ equals $\tc(A,g)$. In particular $\tc(A,g)$ does not depend on $g$; the common value is denoted $\tc(A)$.
\end{lemma}
\begin{proof}
\Step{1} The operator $x_g\,\partial/\partial x_g$ multiplies $x^A$ by $1$, because the exponent of $x_g$ in $x^A$ is $1$, and it multiplies every monomial by a scalar. So the coefficient of $x^A$ in $-\log J$ equals its coefficient in
$-x_g\,\partial(\log J)/\partial x_g=-x_g(\partial J/\partial x_g)\cdot(1/J)$.

\Step{2} Let $D$ be the set of elements of $C\setminus\{g\}$ that commute with $g$, and let $J_D=\sum(-1)^{|S|}x^S$ over the $\mathcal N$-stable sets $S\subseteq D$. The stable sets containing $g$ are exactly the
sets $S\cup\{g\}$ with $S\subseteq D$ stable. Hence $\partial J/\partial x_g=-J_D$, and the series in Step 1 equals $x_g\,J_D\cdot(1/J)$.

\Step{3} The coefficient of $x^A$ in $x_gJ_D\cdot(1/J)$ is the coefficient of $x^{A\setminus\{g\}}$ in $J_D\cdot(1/J)$. By Lemma~\ref{A:lem:inverse} it equals
\[
\sum_{S\subseteq (A\setminus\{g\})\cap D,\ S\text{ stable}}(-1)^{|S|}\,\ao\bigl(A\setminus(S\cup\{g\})\bigr).
\]
For each such $S$ the set $S\cup\{g\}$ is stable, so by Lemma~\ref{A:lem:ext} the factor $\ao(A\setminus(S\cup\{g\}))$ is the number of acyclic orientations $o$ of $\mathcal N[A]$ with $S\cup\{g\}\subseteq\sigma(o)$.

\Step{4} Let $o$ be an acyclic orientation of $\mathcal N[A]$ with $g\in\sigma(o)$. Every subset $S$ of $\sigma(o)\setminus\{g\}$ is stable and is contained in $D$, by \eqref{A:eq:sinksstable}. Exchanging the order of summation, the sum in Step 3 equals
\[
\sum_{o:\ g\in\sigma(o)}\ \ \sum_{S\subseteq\sigma(o)\setminus\{g\}}(-1)^{|S|} .
\]
The inner sum is $1$ if $\sigma(o)=\{g\}$ and $0$ otherwise. So the total is $\tc(A,g)$.

\Step{5} The coefficient of $x^A$ in $-\log J$ does not involve $g$, so $\tc(A,g)$ is the same for all $g\in A$.
\end{proof}

\subsection{Pieces with supports and weights}

\begin{definition}\label{A:def:heap}
A \emph{piece system} on $V$ consists of a finite set $C$ of \emph{pieces}, a graph $\mathcal N$ on $C$, and for each $g\in C$ a non-empty set $\supp(g)\subseteq V$, the \emph{support}, and an integer $w(g)\ge1$, the
\emph{weight}. Different pieces may have the same support.

A \emph{heap} is a pair $H=(A,o)$, where $A\subseteq C$ is a set of pieces with pairwise disjoint supports and $o$ is an acyclic orientation of $\mathcal N[A]$. The heap with $A=\varnothing$ is the \emph{empty heap}, written $\varnothing$. The \emph{support} of $H$ is
$\supp(H)=\bigcup_{g\in A}\supp(g)$, and the \emph{degree} of $H$ is $\sum_{g\in A}w(g)$. The sinks and sources of $H$ are those of $o$. A heap is \emph{connected} if it has exactly one sink; this sink is then denoted $\operatorname{sink}(H)$. The empty heap is not connected.
\end{definition}

An edge of a heap from $g$ to $h$ is pictured as $g$ lying above $h$; sinks are at the bottom and sources on top. Note that ``connected'' is a condition on the orientation $o$, namely that it has exactly one sink. It implies that the graph $\mathcal N[A]$ is connected, because from every piece a directed path leads to a sink, but the converse fails: another orientation of the same graph may have several sinks.

\begin{proposition}\label{A:prop:heaps}
For a piece system on $V$ let
\[
\mathcal J(t)=\sum_{S\subseteq C,\ S\ \mathcal N\text{-stable}}(-1)^{|S|}\prod_{g\in S}t^{w(g)}z^{\supp(g)}\ \in\ \RQ[t].
\]
Then for all $b\ge1$ and $S\subseteq V$,
\[
b\cdot\coef{t^bz^S}{\bigl(-\log\mathcal J(t)\bigr)}=\sum_{H}w(\operatorname{sink}(H)),
\]
where $H$ runs over the connected heaps with degree $b$ and support $S$.
\end{proposition}
\begin{proof}
\Step{1} Since $C$ is finite and all $w(g)\ge1$, there is a $\Q$-algebra homomorphism $\psi:\Q[[x_g:g\in C]]\to\RQ[[t]]$ with $\psi(x_g)=t^{w(g)}z^{\supp(g)}$: only finitely many monomials contribute to each power of $t$. It satisfies
$\psi(J)=\mathcal J(t)$. The constant term of $J$ is $1$, and $\psi$ sends the monomials of total degree at least $k$ into $t^k\RQ[[t]]$, so $\psi$ may be applied termwise to $\log J=-\sum_k(1-J)^k/k$. This gives $\psi(\log J)=\log\mathcal J(t)$.

\Step{2} Let $x=\prod_gx_g^{m_g}$ be a monomial. If some $m_g\ge2$, then $\psi(x)=0$, because $(z^{\supp(g)})^2=0$, the support being non-empty. If $m_g,m_h\geq1$ for two distinct pieces $g,h$ whose supports intersect, then
$\psi(x)=0$, because $z^{\supp(g)}z^{\supp(h)}=0$. This includes the case of two distinct pieces with the same support. So $\psi(x)\neq0$ only if $x=x^A$ for a set $A$ of pieces with pairwise disjoint supports, and then $\psi(x^A)=t^{w(A)}z^{\supp(A)}$, where
$w(A)=\sum_{g\in A}w(g)$ and $\supp(A)=\bigcup_{g\in A}\supp(g)$.

\Step{3} By Steps 1 and 2 and Lemma~\ref{A:lem:log},
\[
-\log\mathcal J(t)=\sum_{A}\tc(A)\,t^{w(A)}z^{\supp(A)},
\]
summed over all non-empty sets $A$ of pieces with pairwise disjoint supports. Different sets $A$ are counted separately, even if they have the same support.

\Step{4} Let $w(A)=b$. By Lemma~\ref{A:lem:log}, $\tc(A)=\tc(A,g)$ for each $g\in A$, so
\[
b\,\tc(A)=\sum_{g\in A}w(g)\,\tc(A,g).
\]
The right-hand side is the sum of $w(\operatorname{sink}(H))$ over the connected heaps $H=(A,o)$, sorted by their unique sink $g$. Summing over all $A$ with $w(A)=b$ and $\supp(A)=S$ gives the proposition.
\end{proof}

\begin{remark}
Lemma~\ref{A:lem:log} belongs to the classical theory of heaps of pieces (Cartier--Foata, Viennot) and of acyclic orientations with a unique sink (Greene--Zaslavsky). The proof above is complete, and no result from that literature is used.
\end{remark}

\subsection{Vertex heaps}

\begin{definition}
A \emph{$D$-heap} is a heap of the following piece system: $C=V$, $\mathcal N=G$, $\supp(v)=\{v\}$ and $w(v)=1$ for all $v\in V$. The degree of a $D$-heap is the number of its vertices.
\end{definition}

\begin{lemma}\label{A:lem:Dheaps}
Let $\alpha(G)\le3$, $d\ge1$ and $S\subseteq V$. Then $\coef{z^S}{\phi(p_d(r))}$ is the number of connected $D$-heaps with degree $d$ and support $S$. In particular, if $n\geq1$, then $c_{(n)}(G)=\coef{z^V}{\phi(p_n(r))}\ge0$.
\end{lemma}
\begin{proof}
\Step{1} For this system the $\mathcal N$-stable sets are the stable sets of $G$, which have at most three elements \ALPHA. So
\[
\mathcal J(t)=1-s_1t+s_2t^2-s_3t^3=\phi\bigl((1-r_1t)(1-r_2t)(1-r_3t)\bigr).
\]

\Step{2} The logarithm of power series in $t$ with constant term $1$ over a commutative $\Q$-algebra is additive: $\log(FG)=\log F+\log G$. Indeed, differentiating $\log F=-\sum_{k\ge1}(1-F)^k/k$ term by term with respect to $t$ gives $\sum_{k\ge1}(1-F)^{k-1}F'=F'/F$, because $\sum_{k\ge0}(1-F)^k=1/F$; so $\log(FG)$ and $\log F+\log G$ have the same derivative $F'/F+G'/G$ and the same constant term $0$, and a power series over a $\Q$-algebra is determined by its derivative and its constant term. Also $-\log(1-rt)=\sum_{d\ge1}r^dt^d/d$ by the definition of the logarithm. Hence in $\Lambda_3[[t]]$, $-\log\prod_i(1-r_it)=\sum_{d\ge1}p_d(r)t^d/d$. Applying $\phi$ gives $d\cdot\coef{t^d}{(-\log\mathcal J(t))}=\phi(p_d(r))$. All weights are $1$, so Proposition~\ref{A:prop:heaps} gives the first claim.

\Step{3} For $n\ge1$ we have $m_{(n)}=r_1^n+r_2^n+r_3^n=p_n(r)$. Lemma~\ref{A:lem:coeff} and the first claim give the second.
\end{proof}

\section{Commuting pairs}\label{A:sec:pairs}

\subsection{Definitions}

\begin{definition}\label{A:def:commute}
Two disjoint pairs $e,f$ \emph{commute} if $e\cup f$ contains a triple. For $k\ge0$ let
\[
i_k=\sum_{\{e_1,\dots,e_k\}}z^{e_1\cup\dots\cup e_k}\in R,
\]
summed over the (unordered) sets of $k$ pairwise disjoint and pairwise commuting pairs. In particular $i_0=1$ and $i_1=s_2$.
\end{definition}

For disjoint pairs $e,f$ write $e\to f$ if some endpoint $x$ of $e$ is $B$-adjacent to both endpoints of $f$; we then say that $x$ is \emph{over} $f$.

\begin{lemma}\label{A:lem:arrows}
\begin{enumerate}[label=(\alph*)]
\item Two disjoint pairs $e,f$ commute if and only if $e\to f$ or $f\to e$.
\item Let $\alpha(G)\le3$. Let $f,g$ be disjoint commuting pairs and $x\in V\setminus(f\cup g)$. Then $x$ is not over both $f$ and $g$, that is, $x$ is not $B$-adjacent to all four vertices of $f\cup g$.
\item Let $\alpha(G)\le3$. Let $e,f,g$ be pairwise disjoint pairs such that $f$ and $g$ commute, $e\to f$ and $e\to g$. Then the two endpoints of $e$ can be named $e_1,e_2$ so that $e_1$ is over $f$ and $e_2$ is over $g$.
\end{enumerate}
\end{lemma}
\begin{proof}
\Step{1} (a) A triple contained in $e\cup f$ consists of three of the four vertices, so it contains both vertices of one of the two pairs and one vertex of the other; the latter vertex is over the former pair. Conversely, if $x\in e$ is over $f$, then $\{x\}\cup f$ is a triple in $e\cup f$. Exchanging the names $e$ and $f$ covers the case $f\to e$.

\Step{2} (b) By definition $f\cup g$ contains a triple $T$. If $x$ were $B$-adjacent to all vertices of $f\cup g$, then $T\cup\{x\}$ would be a $K_4$ \ALPHA.

\Step{3} (c) Let $e_1\in e$ be over $f$ and let $y\in e$ be over $g$. By (b), $e_1$ is not over $g$, so $y\ne e_1$. Put $e_2=y$.
\end{proof}

\subsection{Two commuting pairs}

\begin{lemma}\label{A:lem:i2}
Let $G$ be claw-free with $\alpha(G)\le3$. Then $i_2=s_1s_3$.
\end{lemma}
\begin{proof}
\Step{1} Both sides are combinations of monomials $z^A$ with $|A|=4$. Fix a $4$-set $A\subseteq V$. By \eqref{A:eq:product}, $\coef{z^A}{(s_1s_3)}$ is the number of ordered pairs $(v,T)$ with $T$ a triple and $\{v\}\sqcup T=A$, which is the number of triples contained in $A$.

\Step{2} Two disjoint pairs with union $A$ commute if and only if $A$ contains a triple. So $\coef{z^A}{i_2}$ is $0$ if $A$ contains no triple, and it is the number of perfect matchings of $B[A]$ if $A$ contains a triple.

\Step{3} If $A$ contains no triple, both coefficients are $0$.

\Step{4} Suppose $A$ contains exactly one triple $T$, and let $A=T\cup\{v\}$. By Lemma~\ref{A:lem:translate}(b), $N_T(v)\ne\varnothing$. If $u,u'\in N_T(v)$ were distinct, then $\{u,u',v\}$ would be a second triple in $A$. So $N_T(v)=\{u\}$ for one vertex $u$.
A perfect matching of $B[A]$ must contain the edge $uv$, and the other two vertices of $T$ are $B$-adjacent. So there is exactly one perfect matching. Both coefficients are $1$.

\Step{5} Suppose $A$ contains two distinct triples. They have two common vertices, so $A=\{x,x',y,y'\}$ with triples $xx'y$ and $xx'y'$. The five $2$-subsets of $A$ other than $yy'$ are $B$-edges. The set $yy'$ is not a $B$-edge, since $A$ is not a $K_4$ \ALPHA. The $3$-subsets of $A$ other than these two triples are
$xyy'$ and $x'yy'$, and they are not triples. So $A$ contains exactly two triples. The perfect matchings of the complete graph on $A$ are $\{xx',yy'\}$, $\{xy,x'y'\}$ and $\{xy',x'y\}$; the first is not contained in $B$ and the other two are. Both coefficients are $2$.
\end{proof}

\subsection{Three commuting pairs}

\begin{lemma}\label{A:lem:split}
Let $G$ be net-free with $\alpha(G)\le3$. Let $e,f,g$ be pairwise disjoint and pairwise commuting pairs. Then $e\cup f\cup g$ is the disjoint union of two triples.
\end{lemma}
\begin{proof}
\Step{1} By Lemma~\ref{A:lem:arrows}(a), choose for each two of the three pairs one arrow that holds between them. This gives a tournament on $\{e,f,g\}$ with three arrows, so the out-degrees have sum $3$. Either some pair has out-degree $2$, or all out-degrees are $1$.

\Step{2} Suppose some pair has out-degree $2$. Rename the pairs so that $e\to f$ and $e\to g$; the hypotheses and the conclusion do not depend on the names. By Lemma~\ref{A:lem:arrows}(c) the endpoints of $e$ can be named so that $e_1$ is over $f$ and $e_2$ is over $g$. Then $\{e_1\}\cup f$ and $\{e_2\}\cup g$
are disjoint triples with union $e\cup f\cup g$.

\Step{3} Suppose all out-degrees are $1$. Rename the pairs so that $e\to f$; then the arrow out of $f$ goes to $g$, since $e$ and $f$ are joined by the arrow $e\to f$ only, and the arrow out of $g$ goes to $e$. So $e\to f\to g\to e$. Name the endpoints so that $e_1$ is over $f$, $f_1$ is over $g$, $g_1$ is over $e$, and $e=e_1e_2$, $f=f_1f_2$, $g=g_1g_2$. The following are $B$-edges:
\begin{equation}\label{A:eq:cyc}
e_1e_2,\ f_1f_2,\ g_1g_2,\ e_1f_1,\ e_1f_2,\ f_1g_1,\ f_1g_2,\ g_1e_1,\ g_1e_2 .
\end{equation}
In particular $e_1f_1g_1$ is a triple.

\Step{4} The following are not $B$-edges, because each of them would complete a $K_4$ with the listed edges from \eqref{A:eq:cyc} \ALPHA:
\begin{itemize}
\item $e_2f_1$: the set $e_1e_2f_1g_1$, with edges $e_1e_2,e_1f_1,e_1g_1,e_2g_1,f_1g_1$;
\item $f_2g_1$: the set $e_1f_1f_2g_1$, with edges $e_1f_1,e_1f_2,e_1g_1,f_1f_2,f_1g_1$;
\item $g_2e_1$: the set $e_1f_1g_1g_2$, with edges $e_1f_1,e_1g_1,f_1g_1,f_1g_2,g_1g_2$.
\end{itemize}

\Step{5} At least one of $e_2f_2$, $f_2g_2$, $g_2e_2$ is a $B$-edge. Suppose none is. By \eqref{A:eq:cyc} and Step 4, $e_2$ is $B$-adjacent to $e_1,g_1$ and not to $f_1$; $f_2$ is $B$-adjacent to $e_1,f_1$ and not to $g_1$; $g_2$ is $B$-adjacent to $f_1,g_1$ and not to $e_1$. So
$(f_1,g_1,e_1;\,e_2,f_2,g_2)$ is a sun, contradicting Lemma~\ref{A:lem:translate}(c).

\Step{6} In each of the three cases the six vertices split into two triples, with edges from \eqref{A:eq:cyc} and the additional edge:
\begin{itemize}
\item if $e_2f_2$ is a $B$-edge: $e_1e_2f_2$ (edges $e_1e_2,e_1f_2,e_2f_2$) and $f_1g_1g_2$ (edges $f_1g_1,f_1g_2,g_1g_2$);
\item if $f_2g_2$ is a $B$-edge: $f_1f_2g_2$ (edges $f_1f_2,f_1g_2,f_2g_2$) and $g_1e_1e_2$ (edges $g_1e_1,g_1e_2,e_1e_2$);
\item if $g_2e_2$ is a $B$-edge: $g_1g_2e_2$ (edges $g_1g_2,g_1e_2,g_2e_2$) and $e_1f_1f_2$ (edges $e_1f_1,e_1f_2,f_1f_2$).\qedhere
\end{itemize}
\end{proof}

\begin{lemma}\label{A:lem:types}
Let $G$ be claw-free with $\alpha(G)\le3$. Let $S,S'$ be disjoint triples, and let $H$ be the bipartite graph with parts $S,S'$ whose edges are the $B$-edges between $S$ and $S'$. Then the vertices can be named $S=\{a_1,a_2,a_3\}$, $S'=\{a_1',a_2',a_3'\}$ so that the edge set of $H$ is one of the following.
\begin{center}
\begin{tabular}{ll}
\toprule
type & edges of $H$\\
\midrule
$3K_2$ & $a_1a_1',\ a_2a_2',\ a_3a_3'$\\
$P_4+K_2$ & $a_1a_1',\ a_2a_1',\ a_2a_2',\ a_3a_3'$\\
$P_3+P_3$ & $a_1a_1',\ a_2a_1',\ a_3a_2',\ a_3a_3'$\\
$P_6$ & $a_1a_1',\ a_2a_1',\ a_2a_2',\ a_3a_2',\ a_3a_3'$\\
$C_6$ & $a_1a_1',\ a_2a_1',\ a_2a_2',\ a_3a_2',\ a_3a_3',\ a_1a_3'$\\
\bottomrule
\end{tabular}
\end{center}
\end{lemma}
\begin{proof}
\Step{1} Apply Lemma~\ref{A:lem:translate}(a),(b) to the triple $S$ and each vertex of $S'$, and to the triple $S'$ and each vertex of $S$. Every vertex of $H$ has degree at least $1$ by Lemma~\ref{A:lem:translate}(b) and at most $2$ by Lemma~\ref{A:lem:translate}(a).

\Step{2} The graph $H$ contains no $4$-cycle. A $4$-cycle would consist of distinct $u,v\in S$ and distinct $u',v'\in S'$ with $uu',uv',vu',vv'$ all $B$-edges; with $uv$ and $u'v'$ this would be a $K_4$ \ALPHA.

\Step{3} A graph with all degrees $1$ or $2$ is a disjoint union of paths with at least two vertices and cycles. Cycles in a bipartite graph have even length at least $4$; since $H$ has six vertices and no $4$-cycle, a cycle component has six vertices and is all of $H$. Otherwise all components are paths, and their numbers of vertices are at least $2$ and sum to $6$. The possible multisets are
$\{6\},\{4,2\},\{3,3\},\{2,2,2\}$.

\Step{4} \emph{Cycle.} If $H$ is a $6$-cycle, name its vertices in cyclic order, starting in $S$, as $a_1,a_1',a_2,a_2',a_3,a_3'$. This gives type $C_6$.

\Step{5} \emph{Multiset $\{6\}$.} The vertices of a path alternate between $S$ and $S'$, so one end of the path lies in $S$. Name the vertices from that end $a_1,a_1',a_2,a_2',a_3,a_3'$. This gives type $P_6$.

\Step{6} \emph{Multiset $\{4,2\}$.} The path on four vertices has two vertices in each part and one end in $S$. Name its vertices from that end $a_1,a_1',a_2,a_2'$. Name the other component $a_3,a_3'$. This gives type $P_4+K_2$.

\Step{7} \emph{Multiset $\{3,3\}$.} A path on three vertices has two vertices in one part and its middle vertex in the other. Each part has three vertices in total, so one path has its middle vertex in $S'$ and the other has its middle vertex in $S$. Name the first path $a_1,a_1',a_2$ and the second $a_2',a_3,a_3'$. This gives type $P_3+P_3$.

\Step{8} \emph{Multiset $\{2,2,2\}$.} Each component has one vertex in each part. Name the components $a_ia_i'$, $i=1,2,3$. This gives type $3K_2$.
\end{proof}

\begin{lemma}\label{A:lem:table}
Let $G$ be claw-free with $\alpha(G)\le3$. Let $A$ be a $6$-set that is the disjoint union of two triples $S,S'$, and let $H$ be as in Lemma~\ref{A:lem:types}. Then the coefficients of $z^A$ in $s_3^2$ and in $i_3$ are as follows.
\begin{center}
\begin{tabular}{lccccc}
\toprule
type of $H$ & $3K_2$ & $P_4+K_2$ & $P_3+P_3$ & $P_6$ & $C_6$\\
\midrule
$\coef{z^A}{s_3^2}$ & $2$ & $2$ & $4$ & $4$ & $8$\\
$\coef{z^A}{i_3}$ & $0$ & $1$ & $4$ & $4$ & $8$\\
\bottomrule
\end{tabular}
\end{center}
Here $\coef{z^A}{s_3^2}$ counts ordered pairs of disjoint triples with union $A$, and $\coef{z^A}{i_3}$ counts unordered partitions of $A$ into three pairwise commuting pairs.
\end{lemma}
\begin{proof}
Use the names of Lemma~\ref{A:lem:types}. The $B$-edges inside $A$ are the three edges inside $S$, the three edges inside $S'$, and the edges of $H$.

\Step{1} \emph{What the coefficients count.} By \eqref{A:eq:product}, $\coef{z^A}{s_3^2}$ is the number of ordered pairs $(T,T')$ of triples with $T\sqcup T'=A$. It is twice the number of \emph{splittings}, a splitting being an unordered set $\{T,T'\}$ of two disjoint triples with union $A$. The statement about $i_3$ is Definition~\ref{A:def:commute}.

\Step{2} \emph{Criterion for splittings.} One splitting is $\{S,S'\}$. In any other splitting, one of the two triples contains exactly two vertices of $S$, because the numbers of vertices of $S$ in the two triples sum to $3$ and neither is $3$. So the splitting has the form $\{a_ia_ja_k',\ a_la_p'a_q'\}$ with $\{i,j,l\}=\{k,p,q\}=\{1,2,3\}$, and it consists of triples if and only if
\begin{equation}\label{A:eq:splitcrit}
a_k'\text{ is }H\text{-adjacent to }a_i,a_j,\quad\text{and}\quad a_l\text{ is }H\text{-adjacent to }a_p',a_q' .
\end{equation}
So the other splittings correspond to the pairs $(a_l,a_k')$ such that $a_k'$ is $H$-adjacent to both elements of $S\setminus\{a_l\}$ and $a_l$ is $H$-adjacent to both elements of $S'\setminus\{a_k'\}$. Both vertices then have degree $2$ in $H$ (by Lemma~\ref{A:lem:types}).

\Step{3} \emph{Splittings, type by type.} The types are those of Lemma~\ref{A:lem:types}.
\begin{itemize}
\item $3K_2$: no vertex has degree $2$. The only splitting is $\{a_1a_2a_3,\ a_1'a_2'a_3'\}$. Total $1$.
\item $P_4+K_2$: the only vertex of $S'$ of degree $2$ is $a_1'$, with neighbours $a_1,a_2$. So $a_l=a_3$, but $a_3$ has degree $1$. The only splitting is $\{a_1a_2a_3,\ a_1'a_2'a_3'\}$. Total $1$.
\item $P_3+P_3$: the only vertex of $S'$ of degree $2$ is $a_1'$, with neighbours $a_1,a_2$. So $a_l=a_3$, and $a_3$ is adjacent to $a_2',a_3'$. The splittings are $\{a_1a_2a_3,\ a_1'a_2'a_3'\}$ and $\{a_1a_2a_1',\ a_3a_2'a_3'\}$. Total $2$.
\item $P_6$: the vertices of $S'$ of degree $2$ are $a_1'$ (neighbours $a_1,a_2$) and $a_2'$ (neighbours $a_2,a_3$). For $a_1'$ we get $a_l=a_3$, which is adjacent to $a_2',a_3'$, as required. For $a_2'$ we get $a_l=a_1$, which has degree $1$. The splittings are $\{a_1a_2a_3,\ a_1'a_2'a_3'\}$ and $\{a_1a_2a_1',\ a_3a_2'a_3'\}$. Total $2$.
\item $C_6$: all vertices have degree $2$. For $a_1'$ (neighbours $a_1,a_2$), $a_l=a_3$ is adjacent to $a_2',a_3'$. For $a_2'$ (neighbours $a_2,a_3$), $a_l=a_1$ is adjacent to $a_1',a_3'$. For $a_3'$ (neighbours $a_1,a_3$), $a_l=a_2$ is adjacent to $a_1',a_2'$. The splittings are $\{a_1a_2a_3,\ a_1'a_2'a_3'\}$, $\{a_1a_2a_1',\ a_3a_2'a_3'\}$, $\{a_2a_3a_2',\ a_1a_1'a_3'\}$ and $\{a_1a_3a_3',\ a_2a_1'a_2'\}$. Total $4$.
\end{itemize}
Doubling gives the row for $s_3^2$.

\Step{4} \emph{Partitions into three pairs.} Let $A$ be partitioned into three pairs. At most one of them lies inside $S$. If none does, each element of $S$ is in a pair with an element of $S'$, and all three pairs are edges of $H$; call this \emph{kind I}. If one does, it covers two vertices of $S$, the third vertex of $S$ is matched into $S'$, and the last pair lies in $S'$; call this \emph{kind II}. So a partition of kind II has the form
\[
\{a_ia_j,\ a_p'a_q',\ a_la_k'\},\qquad \{i,j,l\}=\{k,p,q\}=\{1,2,3\},\quad a_la_k'\in H,
\]
and there is exactly one for each edge $a_la_k'$ of $H$.

\Step{5} \emph{Commutation.} (i) Let $a_ia_p'$ and $a_ja_q'$ be two disjoint edges of $H$. Every $3$-subset of their union contains two vertices of one part and one of the other. So a triple in the union contains $a_ia_j$ or $a_p'a_q'$ and a vertex adjacent in $H$ to both; hence it contains one of the edges $a_ia_q'$, $a_ja_p'$. Conversely, if $a_ia_q'\in H$ then
$a_ia_p'a_q'$ is a triple, and if $a_ja_p'\in H$ then $a_ia_ja_p'$ is a triple. So the two pairs commute if and only if $a_ia_q'\in H$ or $a_ja_p'\in H$.

(ii) In a partition of kind II, $a_ia_j$ and $a_la_k'$ commute because their union contains the triple $S$, and $a_p'a_q'$ and $a_la_k'$ commute because their union contains the triple $S'$. The pairs $a_ia_j$ and $a_p'a_q'$ commute if and only if one of the four vertices $a_i,a_j,a_p',a_q'$ is $H$-adjacent to both vertices of the other pair; such a vertex and that pair form a triple, called the \emph{witness}.

\Step{6} \emph{Partitions of kind I into pairwise commuting pairs.} The types are those of Lemma~\ref{A:lem:types}.
\begin{itemize}
\item $3K_2$: the only candidate is $\{a_1a_1',a_2a_2',a_3a_3'\}$. The pairs $a_1a_1'$ and $a_2a_2'$ do not commute, since $a_1a_2'$ and $a_2a_1'$ are not in $H$. Total $0$.
\item $P_4+K_2$: $a_1$ has the single neighbour $a_1'$ and $a_3$ the single neighbour $a_3'$, so the only candidate is $\{a_1a_1',a_2a_2',a_3a_3'\}$. The pairs $a_1a_1'$ and $a_3a_3'$ do not commute, since $a_1a_3'$ and $a_3a_1'$ are not in $H$. Total $0$.
\item $P_3+P_3$: $a_1$ and $a_2$ both have the single neighbour $a_1'$, so there is no candidate. Total $0$.
\item $P_6$: $a_1$ has the single neighbour $a_1'$, so $a_2$ must be matched with $a_2'$, and then $a_3$ with $a_3'$. The pairs $a_1a_1'$ and $a_3a_3'$ do not commute, since $a_1a_3'$ and $a_3a_1'$ are not in $H$. Total $0$.
\item $C_6$: a $6$-cycle has exactly two perfect matchings, namely
\[
\{a_1a_1',\ a_2a_2',\ a_3a_3'\}\quad\text{and}\quad\{a_1a_3',\ a_2a_1',\ a_3a_2'\}.
\]
In both, the pair containing $a_1$ and the pair containing $a_2$ have the triple $a_1a_2a_1'$ in their union; the pair containing $a_2$ and the pair containing $a_3$ have the triple $a_2a_3a_2'$ in their union; the pair containing $a_1$ and the pair containing $a_3$ have the triple $a_1a_3a_3'$ in their union. So both are partitions into pairwise commuting pairs. Total $2$.
\end{itemize}

\Step{7} \emph{Partitions of kind II into pairwise commuting pairs.} The types are those of Lemma~\ref{A:lem:types}. For each edge $a_la_k'$ of $H$ we give the partition and either a witness for the commutation of the two pairs in the third column or the $H$-edges among $a_i,a_j,a_p',a_q'$, which then show that no vertex is adjacent to both vertices of the opposite pair.
\begin{center}
\begin{tabular}{llll}
\toprule
type & edge $a_la_k'$ & other two pairs & witness, or reason for failure\\
\midrule
$3K_2$ & $a_1a_1'$ & $a_2a_3,\ a_2'a_3'$ & fails: $H$-edges $a_2a_2',a_3a_3'$ only\\
 & $a_2a_2'$ & $a_1a_3,\ a_1'a_3'$ & fails: $H$-edges $a_1a_1',a_3a_3'$ only\\
 & $a_3a_3'$ & $a_1a_2,\ a_1'a_2'$ & fails: $H$-edges $a_1a_1',a_2a_2'$ only\\
\midrule
$P_4+K_2$ & $a_1a_1'$ & $a_2a_3,\ a_2'a_3'$ & fails: $H$-edges $a_2a_2',a_3a_3'$ only\\
 & $a_2a_1'$ & $a_1a_3,\ a_2'a_3'$ & fails: $H$-edge $a_3a_3'$ only\\
 & $a_2a_2'$ & $a_1a_3,\ a_1'a_3'$ & fails: $H$-edges $a_1a_1',a_3a_3'$ only\\
 & $a_3a_3'$ & $a_1a_2,\ a_1'a_2'$ & commute, witness $a_1a_2a_1'$\\
\midrule
$P_3+P_3$ & $a_1a_1'$ & $a_2a_3,\ a_2'a_3'$ & commute, witness $a_3a_2'a_3'$\\
 & $a_2a_1'$ & $a_1a_3,\ a_2'a_3'$ & commute, witness $a_3a_2'a_3'$\\
 & $a_3a_2'$ & $a_1a_2,\ a_1'a_3'$ & commute, witness $a_1a_2a_1'$\\
 & $a_3a_3'$ & $a_1a_2,\ a_1'a_2'$ & commute, witness $a_1a_2a_1'$\\
\midrule
$P_6$ & $a_1a_1'$ & $a_2a_3,\ a_2'a_3'$ & commute, witness $a_2a_3a_2'$\\
 & $a_2a_1'$ & $a_1a_3,\ a_2'a_3'$ & commute, witness $a_3a_2'a_3'$\\
 & $a_2a_2'$ & $a_1a_3,\ a_1'a_3'$ & fails: $H$-edges $a_1a_1',a_3a_3'$ only\\
 & $a_3a_2'$ & $a_1a_2,\ a_1'a_3'$ & commute, witness $a_1a_2a_1'$\\
 & $a_3a_3'$ & $a_1a_2,\ a_1'a_2'$ & commute, witness $a_1a_2a_1'$\\
\midrule
$C_6$ & $a_1a_1'$ & $a_2a_3,\ a_2'a_3'$ & commute, witness $a_2a_3a_2'$\\
 & $a_2a_1'$ & $a_1a_3,\ a_2'a_3'$ & commute, witness $a_3a_2'a_3'$\\
 & $a_2a_2'$ & $a_1a_3,\ a_1'a_3'$ & commute, witness $a_1a_3a_3'$\\
 & $a_3a_2'$ & $a_1a_2,\ a_1'a_3'$ & commute, witness $a_1a_2a_1'$\\
 & $a_3a_3'$ & $a_1a_2,\ a_1'a_2'$ & commute, witness $a_1a_2a_1'$\\
 & $a_1a_3'$ & $a_2a_3,\ a_1'a_2'$ & commute, witness $a_2a_3a_2'$\\
\bottomrule
\end{tabular}
\end{center}
The totals of kind II are $0,1,4,4,6$ in the order of the table.

\Step{8} Adding the totals of Steps 6 and 7 gives $0+0$, $0+1$, $0+4$, $0+4$, $2+6$, which is the row for $i_3$.
\end{proof}

\begin{lemma}\label{A:lem:i3}
Let $G$ be claw-free and net-free with $\alpha(G)\le3$. Then $i_3\le s_3^2$.
\end{lemma}
\begin{proof}
\Step{1} Both sides are combinations of monomials $z^A$ with $|A|=6$. If $\coef{z^A}{i_3}=0$, the inequality holds at $A$, because $\coef{z^A}{s_3^2}\ge0$.

\Step{2} If $\coef{z^A}{i_3}>0$, then $A$ is the union of three pairwise disjoint, pairwise commuting pairs. By Lemma~\ref{A:lem:split}, $A$ is the disjoint union of two triples. So, by Lemma~\ref{A:lem:types} and Lemma~\ref{A:lem:table}, $\coef{z^A}{i_3}\le\coef{z^A}{s_3^2}$, since $0\le2$, $1\le2$, $4\le4$, $4\le4$, $8\le8$.
\end{proof}

\subsection{Four commuting pairs}

\begin{lemma}\label{A:lem:tournaments}
A tournament on four vertices in which every out-degree is at most $2$ has, after suitable naming of its vertices as $e,f,g,h$, one of the following two sets of arrows:
\begin{enumerate}[label=(\Alph*)]
\item $e\to f,\ f\to h,\ h\to e,\ e\to g,\ f\to g,\ h\to g$ (out-degrees $2,2,0,2$ at $e,f,g,h$; as a multiset, $\{2,2,2,0\}$);
\item $e\to f,\ e\to g,\ f\to g,\ h\to e,\ h\to f,\ g\to h$ (out-degrees $2,1,1,2$ at $e,f,g,h$; as a multiset, $\{2,2,1,1\}$).
\end{enumerate}
\end{lemma}
\begin{proof}
\Step{1} There are six arrows, so the out-degrees sum to $6$. The four numbers $2-(\text{out-degree})$ are non-negative integers with sum $8-6=2$. So they are $0,0,0,2$ or $0,0,1,1$ in some order, and the multiset of out-degrees is $\{2,2,2,0\}$ or $\{2,2,1,1\}$.

\Step{2} \emph{Multiset of out-degrees $\{2,2,2,0\}$.} Name the vertex of out-degree $0$ by $g$. Each other vertex has an arrow to $g$ and therefore exactly one arrow to another of the remaining three. A tournament on three vertices with all out-degrees $1$ is a directed $3$-cycle: from any vertex $e$ there is an arrow to some $f$; the arrow out of $f$ cannot go to $e$, so it goes to the third vertex $h$; and the arrow
out of $h$ cannot go to $f$, so it goes to $e$. This is (A).

\Step{3} \emph{Multiset of out-degrees $\{2,2,1,1\}$.} One of the two vertices of out-degree $2$ has an arrow to the other. Name them so that $h\to e$, both having out-degree $2$. The vertex $h$ has exactly one further out-neighbour; name it $f$, and name the fourth vertex $g$. Then $h\to f$ and $g\to h$. The vertex $e$ has out-degree $2$ and $h$ is not an out-neighbour of $e$, so $e\to f$ and $e\to g$.
The vertex $g$ has out-degree $1$ and $g\to h$, so $g\not\to f$, that is, $f\to g$. This is (B), and it has out-degrees $2,1,1,2$ at $e,f,g,h$.
\end{proof}

\begin{lemma}\label{A:lem:i4}
Let $G$ be claw-free and net-free with $\alpha(G)\le3$. Then there are no four pairwise disjoint, pairwise commuting pairs. Hence $i_k=0$ for all $k\ge4$.
\end{lemma}
\begin{proof}
Suppose that four pairwise disjoint, pairwise commuting pairs exist.

\Step{1} For each two of the four pairs choose one arrow that holds between them, by Lemma~\ref{A:lem:arrows}(a), and for each chosen arrow choose an endpoint of its tail that is over its head. By Lemma~\ref{A:lem:arrows}(b), one endpoint of a pair is not over two different pairs among the four, since those two commute. A pair has two endpoints, so its out-degree in the tournament of chosen arrows is at most $2$, and if
it is $2$ then the two arrows use its two different endpoints. By Lemma~\ref{A:lem:tournaments} the pairs can be named $e,f,g,h$ so that the chosen arrows are (A) or (B). For each pair $p\in\{e,f,g,h\}$ its endpoints are named $p_1,p_2$ as specified below.

\Step{2} \emph{Case (A): edges.} Name the endpoints so that
\begin{center}
$e_1$ is over $f$, \ $e_2$ is over $g$;\qquad $f_2$ is over $h$, \ $f_1$ is over $g$;\qquad $h_1$ is over $e$, \ $h_2$ is over $g$.
\end{center}
The following are $B$-edges:
\[
\begin{gathered}
e_1e_2,\ f_1f_2,\ g_1g_2,\ h_1h_2,\qquad e_1f_1,\ e_1f_2,\qquad f_2h_1,\ f_2h_2,\qquad h_1e_1,\ h_1e_2,\\
e_2g_1,\ e_2g_2,\ f_1g_1,\ f_1g_2,\ h_2g_1,\ h_2g_2 .
\end{gathered}
\]

\Step{3} \emph{Case (A): non-edges.} Each of the following is not a $B$-edge, because it would complete a $K_4$ with the listed edges from Step 2 \ALPHA:
\begin{itemize}
\item $e_2f_1$: $e_2f_1g_1g_2$, with edges $e_2g_1,e_2g_2,f_1g_1,f_1g_2,g_1g_2$;
\item $f_1h_2$: $f_1h_2g_1g_2$, with edges $f_1g_1,f_1g_2,h_2g_1,h_2g_2,g_1g_2$;
\item $e_2h_2$: $e_2h_2g_1g_2$, with edges $e_2g_1,e_2g_2,h_2g_1,h_2g_2,g_1g_2$;
\item $e_2f_2$: $e_1e_2f_2h_1$, with edges $e_1e_2,e_1f_2,e_1h_1,e_2h_1,f_2h_1$;
\item $f_1h_1$: $e_1f_1f_2h_1$, with edges $e_1f_1,e_1f_2,e_1h_1,f_1f_2,f_2h_1$;
\item $h_2e_1$: $e_1f_2h_1h_2$, with edges $e_1f_2,e_1h_1,f_2h_1,f_2h_2,h_1h_2$.
\end{itemize}

\Step{4} \emph{Case (A): contradiction.} The set $e_1f_2h_1$ is a triple, with edges $e_1f_2,f_2h_1,h_1e_1$. By Step 3, no two of $e_2,f_1,h_2$ are $B$-adjacent. By Steps 2 and 3, $e_2$ is $B$-adjacent to $e_1,h_1$ and not to $f_2$; $f_1$ is $B$-adjacent to $e_1,f_2$ and not to $h_1$; $h_2$ is $B$-adjacent to $f_2,h_1$ and not to $e_1$. So
$(f_2,h_1,e_1;\,e_2,f_1,h_2)$ is a sun, contradicting Lemma~\ref{A:lem:translate}(c).

\Step{5} \emph{Case (B): edges.} Name the endpoints so that
\begin{center}
$e_1$ is over $f$, \ $e_2$ is over $g$;\qquad $f_1$ is over $g$;\qquad $h_1$ is over $e$, \ $h_2$ is over $f$;\qquad $g_1$ is over $h$.
\end{center}
The following are $B$-edges:
\[
\begin{gathered}
e_1e_2,\ f_1f_2,\ g_1g_2,\ h_1h_2,\qquad e_1f_1,\ e_1f_2,\ e_2g_1,\ e_2g_2,\ f_1g_1,\ f_1g_2,\\
h_1e_1,\ h_1e_2,\ h_2f_1,\ h_2f_2,\ g_1h_1,\ g_1h_2 .
\end{gathered}
\]

\Step{6} \emph{Case (B): non-edges.} Each of the following is not a $B$-edge, because it would complete a $K_4$ with the listed edges from Step 5 \ALPHA:
\begin{itemize}
\item $f_1h_1$: $f_1g_1h_1h_2$, with edges $f_1g_1,f_1h_2,g_1h_1,g_1h_2,h_1h_2$;
\item $g_2h_1$: $e_2g_1g_2h_1$, with edges $e_2g_1,e_2g_2,e_2h_1,g_1g_2,g_1h_1$;
\item $e_1g_1$: $e_1e_2g_1h_1$, with edges $e_1e_2,e_1h_1,e_2g_1,e_2h_1,g_1h_1$;
\item $e_2h_2$: $e_2g_1h_1h_2$, with edges $e_2g_1,e_2h_1,g_1h_1,g_1h_2,h_1h_2$;
\item $f_2g_1$: $f_1f_2g_1h_2$, with edges $f_1f_2,f_1g_1,f_1h_2,f_2h_2,g_1h_2$;
\item $g_2h_2$: $f_1g_1g_2h_2$, with edges $f_1g_1,f_1g_2,f_1h_2,g_1g_2,g_1h_2$;
\item $e_1h_2$: $e_1f_1f_2h_2$, with edges $e_1f_1,e_1f_2,f_1f_2,f_1h_2,f_2h_2$.
\end{itemize}

\Step{7} \emph{Case (B): $f_2g_2$ or $f_2h_1$ is a $B$-edge.} The set $f_1g_1h_2$ is a triple, with edges $f_1g_1$, $g_1h_2$, $f_1h_2$. By Steps 5 and 6, $f_2$ is $B$-adjacent to $f_1,h_2$ and not to $g_1$; $g_2$ is $B$-adjacent to $f_1,g_1$ and not to $h_2$; $h_1$ is $B$-adjacent to $g_1,h_2$ and not to $f_1$. If no two of $f_2,g_2,h_1$ were $B$-adjacent, then
$(g_1,h_2,f_1;\,f_2,g_2,h_1)$ would be a sun, contradicting Lemma~\ref{A:lem:translate}(c). So one of $f_2g_2$, $f_2h_1$, $g_2h_1$ is a $B$-edge, and $g_2h_1$ is not, by Step 6.

\Step{8} \emph{Case (B): $f_2g_2$ is a $B$-edge.} If it is not, then $f_2h_1$ is a $B$-edge by Step 7. Then $e_2f_2$ is not a $B$-edge: otherwise $e_1e_2f_2h_1$ would be a $K_4$, with edges $e_1e_2,e_1f_2,e_1h_1,e_2h_1,f_2h_1$ and $e_2f_2$ \ALPHA. The set $e_2g_1g_2$ is a triple, with edges $e_2g_1,e_2g_2,g_1g_2$, and $f_2$ is not in it. By
Lemma~\ref{A:lem:translate}(b), $f_2$ is $B$-adjacent to one of $e_2,g_1,g_2$. It is not $B$-adjacent to $e_2$, as just shown, nor to $g_1$, by Step 6. So $f_2g_2$ is a $B$-edge after all.

\Step{9} \emph{Case (B): $e_1g_2$ is not a $B$-edge.} Otherwise $e_1f_1f_2g_2$ would be a $K_4$, with edges $e_1f_1,e_1f_2,f_1f_2,f_1g_2$ from Step 5, $f_2g_2$ from Step 8, and $e_1g_2$ \ALPHA.

\Step{10} \emph{Case (B): contradiction.} The set $e_2g_1h_1$ is a triple, with edges $e_2g_1,g_1h_1,h_1e_2$. By Steps 5 and 6, $g_2$ is $B$-adjacent to $e_2,g_1$ and not to $h_1$; $e_1$ is $B$-adjacent to $e_2,h_1$ and not to $g_1$; $h_2$ is $B$-adjacent to $g_1,h_1$ and not to $e_2$. No two of $g_2,e_1,h_2$ are $B$-adjacent: $e_1g_2$ by Step 9, and $g_2h_2$, $e_1h_2$ by Step 6. So
$(h_1,g_1,e_2;\,g_2,e_1,h_2)$ is a sun, contradicting Lemma~\ref{A:lem:translate}(c).

\Step{11} Both cases are impossible, so there are no four pairwise disjoint, pairwise commuting pairs. For $k\ge4$, any $k$ pairwise disjoint, pairwise commuting pairs would contain four such pairs, so $i_k=0$.
\end{proof}

\subsection{Pair heaps}

Let $G$ be claw-free and net-free with $\alpha(G)\le3$. Put
\[
\Delta=s_3^2-i_3 .
\]
By Lemma~\ref{A:lem:i3}, all coefficients of $\Delta$ are non-negative integers, and only monomials $z^A$ with $|A|=6$ occur.

\begin{definition}\label{A:def:Mheap}
An \emph{$M$-heap} is a heap of the following piece system.
\begin{itemize}
\item The pieces are the pairs, and in addition, for each $6$-set $A\subseteq V$, exactly $\coef{z^A}{\Delta}$ distinct \emph{big pieces} with support $A$. These may be realised as symbols $(A,j)$ with $1\le j\le\coef{z^A}{\Delta}$.
\item The support of a pair $e$ is $e$, and $w(e)=1$. A big piece has weight $3$.
\item Two distinct pieces commute if and only if they are disjoint pairs that commute in the sense of Definition~\ref{A:def:commute}. In all other cases they are adjacent in $\mathcal N$. So a big piece is adjacent in $\mathcal N$ to every other piece, and two intersecting pairs are adjacent in $\mathcal N$.
\end{itemize}
\end{definition}

The support of an $M$-heap of degree $b$ has $2b$ elements, since a pair has weight $1$ and two vertices, and a big piece has weight $3$ and six vertices.

\begin{proposition}\label{A:prop:Mheaps}
Let $G$ be claw-free and net-free with $\alpha(G)\le3$. For $b\ge1$ and $S\subseteq V$,
\[
\coef{z^S}{\phi(p_b(q))}=\sum_Mw(\operatorname{sink}(M)),
\]
summed over the connected $M$-heaps $M$ with degree $b$ and support $S$. In particular, if $n=2b$, then $c_{(b,b)}(G)\ge0$.
\end{proposition}
\begin{proof}
\Step{1} The $\mathcal N$-stable sets of pieces are the empty set, the sets consisting of one big piece, and the sets of $k\ge1$ pairwise disjoint, pairwise commuting pairs (by Definition~\ref{A:def:Mheap}). Hence, for this system,
\[
\mathcal J(t)=\sum_{k\ge0}(-1)^k\,i_k\,t^k-\Delta\,t^3 .
\]

\Step{2} We have $i_0=1$ and $i_1=s_2$; $i_2=s_1s_3$ by Lemma~\ref{A:lem:i2}; $i_k=0$ for $k\ge4$ by Lemma~\ref{A:lem:i4}; and $i_3+\Delta=s_3^2$. Therefore
\[
\mathcal J(t)=1-s_2t+s_1s_3t^2-s_3^2t^3=\phi\bigl((1-q_1t)(1-q_2t)(1-q_3t)\bigr),
\]
where the last equality is \eqref{A:eq:qrelations}.

\Step{3} In $\Lambda_3[[t]]$, $-\log\prod_k(1-q_kt)=\sum_{b\ge1}p_b(q)t^b/b$, by the additivity of the logarithm (proof of Lemma~\ref{A:lem:Dheaps}, Step~2). Applying $\phi$ gives $b\cdot\coef{t^b}{(-\log\mathcal J(t))}=\phi(p_b(q))$. Proposition~\ref{A:prop:heaps} gives the formula.

\Step{4} If $n=2b$, then $c_{(b,b)}(G)=\coef{z^V}{\phi(p_b(q))}$ by Lemma~\ref{A:lem:twoparts}(a), and this is a sum of positive integers, possibly empty.
\end{proof}

\section{The weighted insertion}\label{A:sec:insertion}

\subsection{Splitting a triple}

\begin{lemma}\label{A:lem:choose}
Let $\alpha(G)\le3$. Let $T$ be a triple and $f=\{y,z\}$ a pair disjoint from $T$.
\begin{enumerate}[label=(\roman*)]
\item There is $u\in T$ such that the pair $T\setminus\{u\}$ does not commute with $f$.
\item If $x\in V\setminus(T\cup f)$ and $\{x,y,z\}$ is a triple, then there is $u\in T$ such that $T\setminus\{u\}$ does not commute with $f$ and $u$ is adjacent to $x$ in $G$.
\end{enumerate}
\end{lemma}
\begin{proof}
\Step{1} By Lemma~\ref{A:lem:translate}(a), $|N_T(v)|\le2$ for all $v\notin T$. Let $P\subseteq T$ with $|P|=2$. A triple contained in $P\cup f$ consists either of $P$ and one of $y,z$, or of $f$ and one element of $P$. The first occurs if and only if $P\subseteq N_T(y)$ or $P\subseteq N_T(z)$, which, as these sets have at most two elements, means $P=N_T(y)$ or $P=N_T(z)$. The
second occurs if and only if $P$ meets $N_T(y)\cap N_T(z)$. So $P$ commutes with $f$ if and only if
\begin{equation}\label{A:eq:Pcommutes}
P=N_T(y),\quad\text{or}\quad P=N_T(z),\quad\text{or}\quad P\cap N_T(y)\cap N_T(z)\ne\varnothing .
\end{equation}

\Step{2} We have $|N_T(y)\cap N_T(z)|\le1$: two distinct common elements together with $y$ and $z$ would form a $K_4$ \ALPHA.

\Step{3} \emph{Case $N_T(y)\cap N_T(z)=\{u\}$.} Let $P=T\setminus\{u\}$. Then $P\ne N_T(y)$ and $P\neq N_T(z)$, because $u$ belongs to both of these sets and not to $P$; and $P\cap N_T(y)\cap N_T(z)=\varnothing$. By \eqref{A:eq:Pcommutes}, $P$ does not commute with $f$. This proves (i). For (ii), $u$ is not $B$-adjacent to $x$, because otherwise
$\{x,y,z,u\}$ would be a $K_4$ \ALPHA. Since $u\ne x$, the vertices $u$ and $x$ are adjacent in $G$.

\Step{4} \emph{Case $N_T(y)\cap N_T(z)=\varnothing$ and neither set has two elements.} By \eqref{A:eq:Pcommutes}, no $2$-subset of $T$ commutes with $f$, so every $u\in T$ satisfies (i). For (ii), $|N_T(x)|\le2$ (by Lemma~\ref{A:lem:translate}(a)), so there is $u\in T\setminus N_T(x)$, and this $u$ is adjacent to $x$ in $G$.

\Step{5} \emph{Case $N_T(y)\cap N_T(z)=\varnothing$ and at least one set has two elements.} Two $2$-subsets of the $3$-set $T$ intersect, so exactly one of the two sets has two elements. Let $v\in\{y,z\}$ be the vertex with $|N_T(v)|=2$. By \eqref{A:eq:Pcommutes}, $N_T(v)$ is the only $2$-subset of $T$ that commutes with $f$. For each $u\in N_T(v)$ we have $T\setminus\{u\}\neq N_T(v)$, so $T\setminus\{u\}$ does not
commute with $f$. This proves (i). For (ii), if both elements of $N_T(v)$ were $B$-adjacent to $x$, then $\{x,v\}\cup N_T(v)$ would be a $K_4$, because $x\Bd v$, the two elements of $N_T(v)$ are $B$-adjacent to each other, and both are $B$-adjacent to $v$ \ALPHA. So some $u\in N_T(v)$ is not $B$-adjacent to $x$, and it is adjacent to $x$ in $G$.
\end{proof}

\subsection{States, choices and peelable pairs}

From here to the end of this section, $G$ is claw-free and net-free with $\alpha(G)\le3$, so that $M$-heaps are defined (by Lemma~\ref{A:lem:i3}).

\begin{definition}\label{A:def:state}
A \emph{state} is an ordered pair $(M,D)$ consisting of an $M$-heap $M$ and a $D$-heap $D$, each possibly empty, with $\supp(M)\cap\supp(D)=\varnothing$. Its support is $\supp(M)\cup\supp(D)$. A state is \emph{good} if each of $M$ and $D$ is empty or connected.
\end{definition}

\begin{definition}\label{A:def:insert}
Let $H=(A,o)$ be a heap and $g$ a piece whose support is disjoint from $\supp(H)$. \emph{Putting $g$ on top of $H$} yields the heap with set of pieces $A\cup\{g\}$ whose orientation agrees with $o$ on $\mathcal N[A]$ and in which every edge between $g$ and an element $h\in A$ is directed from $g$ to $h$. \emph{Removing} a source $g$ from a heap $(A,o)$ yields the heap on $A\setminus\{g\}$ with the restricted orientation.
\end{definition}

The orientation obtained by putting $g$ on top is acyclic, because $g$ has no incoming edge and so lies on no directed cycle. The following facts follow from the definition.
\begin{enumerate}[label=(H\arabic*)]
\item The piece $g$ is a source of the new heap. A piece $h\in A$ is a source of the new heap if and only if it is a source of $H$ and commutes with $g$: the incoming edges of $h$ are the old ones, together with the edge from $g$ if $g$ and $h$ are $\mathcal N$-adjacent.
\item Each $h\in A$ has the same outgoing edges as before. So the sinks of the new heap are the sinks of $H$, together with $g$ if $g$ commutes with every element of $A$ (in particular if $A=\varnothing$).
\item Removing $g$ from the new heap yields $H$.
\end{enumerate}

\begin{definition}\label{A:def:choice}
Let $(M,D)$ be a state and $T$ a triple disjoint from its support. A \emph{choice} for $T$ is an element $u\in T$. The choice $u$ \emph{produces} the state $(M',D')$, where $M'$ is obtained by putting the pair $T\setminus\{u\}$ on top of $M$, and $D'$ by putting $u$ on top of $D$. The choice is \emph{valid} if both of the following hold:
\begin{itemize}
\item $D=\varnothing$, or $u$ is adjacent in $G$ to some vertex of $D$;
\item $M=\varnothing$, or $T\setminus\{u\}$ is $\mathcal N$-adjacent to some piece of $M$, that is, fails to commute with some piece of $M$.
\end{itemize}
\end{definition}

\begin{lemma}\label{A:lem:good}
Let $u$ be a valid choice in a good state $(M,D)$, producing $(M',D')$. Then $(M',D')$ is good and both its heaps are non-empty. If $M\ne\varnothing$, then $\operatorname{sink}(M')=\operatorname{sink}(M)$. If $M=\varnothing$, then $\operatorname{sink}(M')=T\setminus\{u\}$, which has weight $1$.
\end{lemma}
\begin{proof}
\Step{1} The supports of $M'$ and $D'$ are disjoint, because $T\setminus\{u\}$ and $\{u\}$ are disjoint from each other and $T$ is disjoint from the support of $(M,D)$. So $(M',D')$ is a state, and both heaps are non-empty.

\Step{2} If $M\neq\varnothing$, validity says that $T\setminus\{u\}$ does not commute with some piece of $M$, so by (H2) the sinks of $M'$ are those of $M$: there is exactly one, and it is unchanged. If $M=\varnothing$, the only piece of $M'$ is $T\setminus\{u\}$, which is its unique sink.

\Step{3} If $D\ne\varnothing$, validity says that $u$ is $G$-adjacent to some vertex of $D$, so by (H2) the only sink of $D'$ is that of $D$. If $D=\varnothing$, the only piece of $D'$ is $u$. So $D'$ is connected.
\end{proof}

\begin{definition}\label{A:def:peel}
A \emph{peelable pair} of a state $(M,D)$ is an ordered pair $(e,v)$ such that $e$ is a pair (not a big piece) and a source of $M$, $v$ is a source of $D$, and $e\cup\{v\}$ is a triple.
\end{definition}

\begin{lemma}\label{A:lem:peel}
Let $(M,D)$ be a state.
\begin{enumerate}[label=(P\arabic*)]
\item For each $v$ there is at most one $e$ such that $(e,v)$ is a peelable pair.
\item For each $e$ there is at most one $v$ such that $(e,v)$ is a peelable pair.
\item Let $P_i=(e_i,v_i)$, $1\le i\le p$, be the distinct peelable pairs of $(M,D)$. Then $p\le3$, the $e_i$ are pairwise disjoint and pairwise commuting pairs, and the $v_i$ are distinct and pairwise $B$-adjacent.
\item Let $T$ be a triple disjoint from the support of $(M,D)$, and let $u\in T$ produce $(M',D')$. The peelable pairs of $(M',D')$ are $(T\setminus\{u\},u)$ and those $P_i$ for which $e_i$ commutes with $T\setminus\{u\}$ and $v_i\Bd u$.
\end{enumerate}
\end{lemma}
\begin{proof}
\Step{1} (P1) Let $(e,v)$ and $(e',v)$ be peelable with $e\ne e'$. Both $e$ and $e'$ are sources of $M$, so they commute by \eqref{A:eq:sinksstable}, and they are disjoint. The vertex $v$ is not in $e\cup e'$, because the supports of $M$ and $D$ are disjoint. Since $e\cup\{v\}$ and $e'\cup\{v\}$ are triples, $v$ is over both $e$ and $e'$. This contradicts Lemma~\ref{A:lem:arrows}(b).

\Step{2} (P2) Let $(e,v)$ and $(e,v')$ be peelable with $v\ne v'$. Both $v$ and $v'$ are sources of $D$, so they are not adjacent in $G$ by \eqref{A:eq:sinksstable}; hence $v\Bd v'$. Since $e\cup\{v\}$ and $e\cup\{v'\}$ are triples, $e\cup\{v,v'\}$ is a $K_4$ \ALPHA.

\Step{3} (P3) By (P1) and (P2), distinct peelable pairs have distinct first components and distinct second components. The $e_i$ are distinct sources of $M$, so they are disjoint and pairwise commute by \eqref{A:eq:sinksstable}. The $v_i$ are distinct sources of $D$, so they are pairwise non-adjacent in $G$ by \eqref{A:eq:sinksstable}, that is, pairwise $B$-adjacent. So they form a stable set of $G$ and $p\le3$ \ALPHA.

\Step{4} (P4) Let $e=T\setminus\{u\}$. By (H1), $e$ is a source of $M'$ and $u$ is a source of $D'$, and $e\cup\{u\}=T$ is a triple. So $(e,u)$ is peelable in $(M',D')$. By (P1) and (P2), applied to the state $(M',D')$, no other peelable pair of $(M',D')$ has first component $e$ or second component $u$.

\Step{5} Every other peelable pair $(e',v')$ of $(M',D')$ therefore has $e'\in M$ and $v'\in D$. By (H1), $e'$ is a source of $M$ and $v'$ is a source of $D$, so $(e',v')$ is a peelable pair of $(M,D)$, that is, one of the $P_i$. Conversely, by (H1), $P_i$ is peelable in $(M',D')$ if and only if $e_i$ commutes with $e$ and $v_i$ commutes with $u$ in the piece system of $D$-heaps, that is, $v_i$ is not
adjacent to $u$ in $G$. As $v_i\neq u$, this means $v_i\Bd u$.
\end{proof}

\begin{definition}\label{A:def:cover}
In the situation of (P4), $P_i$ \emph{survives} the choice $u$ if it is a peelable pair of $(M',D')$; otherwise $u$ \emph{covers} $P_i$. So $u$ covers $P_i$ if and only if $T\setminus\{u\}$ does not commute with $e_i$, or $u$ is adjacent to $v_i$ in $G$. Let
\[
k(u)=1+\#\{i:P_i\text{ survives }u\}.
\]
By (P4), $k(u)$ is the number of peelable pairs of the state $(M',D')$ produced by $u$. The \emph{weight} of the choice $u$ is $1/k(u)$.
\end{definition}

\begin{lemma}\label{A:lem:localsum}
Let $(M,D)$ be a good state and $T$ a triple disjoint from its support.
\begin{enumerate}[label=(\alph*)]
\item If $M=D=\varnothing$, then all three $u\in T$ are valid and $k(u)=1$ for each, so $\sum_u1/k(u)=3$.
\item If exactly one of $M,D$ is empty, or if $M\ne\varnothing\ne D$ and $(M,D)$ has at least one peelable pair, then $\sum_u1/k(u)\ge1$, the sum running over the valid $u\in T$.
\end{enumerate}
\end{lemma}
\begin{proof}
\Step{1} (a) Both validity conditions hold because both heaps are empty. There are no peelable pairs, so $k(u)=1$.

\Step{2} (b) \emph{Case $D=\varnothing\ne M$.} There are no peelable pairs, so $k(u)=1$ for every $u$, and it suffices to find one valid $u$. The condition on $D$ is satisfied. Let $g$ be a piece of $M$. If $g$ is a big piece, then $g$ is $\mathcal N$-adjacent to $T\setminus\{u\}$ for each $u\in T$, so every $u$ is valid. If $g$ is a pair, it is disjoint from $T$, and Lemma~\ref{A:lem:choose}(i) with $f=g$ gives $u\in T$ such that
$T\setminus\{u\}$ does not commute with $g$. This $u$ is valid.

\Step{3} (b) \emph{Case $M=\varnothing\ne D$.} There are no peelable pairs, so $k(u)=1$ for every $u$. The condition on $M$ is satisfied. Let $x$ be a vertex of $D$. Since $x\notin T$, $|N_T(x)|\le2$ by Lemma~\ref{A:lem:translate}(a). So some $u\in T$ is not $B$-adjacent to $x$; it is adjacent to $x$ in $G$, hence valid.

\Step{4} (b) \emph{Case $M\neq\varnothing\neq D$: preparation.} Let $P_i=(e_i,v_i)$, $1\le i\le p$, be the peelable pairs. By assumption $p\ge1$ and by (P3) $p\le3$. For each $i$, apply Lemma~\ref{A:lem:choose}(ii) with $f=e_i$ and $x=v_i$; this is allowed because $e_i\cup\{v_i\}$ is a triple disjoint from $T$. It gives $u_i\in T$ such that $T\setminus\{u_i\}$ does not commute with $e_i$, a piece of $M$, and $u_i$ is adjacent in
$G$ to $v_i$, a vertex of $D$. So $u_i$ is valid and covers $P_i$.

\Step{5} \emph{$p=1$.} The choice $u_1$ covers the only peelable pair, so $k(u_1)=1$ and the sum is at least $1$.

\Step{6} \emph{$p=2$.} If $u_1=u_2$, this choice covers both $P_1$ and $P_2$, so its weight is $1$. If $u_1\ne u_2$, then each $u_i$ covers $P_i$, so at most one peelable pair survives it and $k(u_i)\le2$. The sum is at least $\frac12+\frac12=1$.

\Step{7} \emph{$p=3$.} Let $u\in T$ be arbitrary. By (P3), $v_1,v_2,v_3$ form a triple, and $u\notin\{v_1,v_2,v_3\}$. If $u$ were $B$-adjacent to all three, there would be a $K_4$ \ALPHA. So $u$ is adjacent in $G$ to some $v_i$; this $v_i$ is a vertex of $D$, and $u$ covers $P_i$. By (P3), $e_1,e_2,e_3$ are pairwise disjoint and pairwise commuting, and $T\setminus\{u\}$ is a pair disjoint from them. If
$T\setminus\{u\}$ commuted with all of them, there would be four pairwise disjoint, pairwise commuting pairs, contradicting Lemma~\ref{A:lem:i4}. So $T\setminus\{u\}$ fails to commute with some $e_j$, a piece of $M$. Hence $u$ is valid. Since $u$ covers at least one of $P_1,P_2,P_3$, at most two survive and $k(u)\le3$. This holds for all three $u\in T$, so the sum is at least $3\cdot\frac13=1$.
\end{proof}

\subsection{Starts, paths and targets}

Let $b,d\ge1$, assume $n=|V|=2b+d$, and put $m=\min(b,d)\ge1$.

\begin{definition}\label{A:def:start}
A \emph{target} is a state $(M,D)$ with support $V$ in which $M$ is a connected $M$-heap of degree $b$ and $D$ is a connected $D$-heap of degree $d$.

A \emph{start} is a sequence $\sigma=(T_1,\dots,T_m;\,s_0)$, where $T_1,\dots,T_m$ are pairwise disjoint triples and $s_0=(M_0,D_0)$, the \emph{base}, is a state with support $V\setminus(T_1\cup\dots\cup T_m)$ of the following form:
\begin{itemize}
\item if $b>d$: $M_0$ is a connected $M$-heap of degree $b-d$ and $D_0=\varnothing$;
\item if $b<d$: $M_0=\varnothing$ and $D_0$ is a connected $D$-heap of degree $d-b$;
\item if $b=d$: $M_0=D_0=\varnothing$.
\end{itemize}
Put $\omega(\sigma)=w(\operatorname{sink}(M_0))$ if $b>d$, and $\omega(\sigma)=1$ if $b\le d$. Put $c=3$ if $b=d$, and $c=1$ if $b\ne d$.
\end{definition}

The number of vertices outside $T_1\cup\dots\cup T_m$ is $n-3m$. This is $2(b-d)$ if $b>d$, $d-b$ if $b<d$, and $0$ if $b=d$, in agreement with the sizes of the supports of the bases.

\begin{lemma}\label{A:lem:EK}
With $E$ and $K$ as in Lemma~\ref{A:lem:twoparts},
\[
\coef{z^V}{\phi(E)}=\sum_{(M,D)\ \text{target}}w(\operatorname{sink}(M)),\qquad
\coef{z^V}{\phi(K)}=c\sum_{\sigma\ \text{start}}\omega(\sigma).
\]
\end{lemma}
\begin{proof}
\Step{1} By \eqref{A:eq:product}, $\coef{z^V}{\phi(E)}=\sum_{S\sqcup S'=V}\coef{z^S}{\phi(p_b(q))}\cdot\coef{z^{S'}}{\phi(p_d(r))}$. By Proposition~\ref{A:prop:Mheaps} the first factor is the sum of $w(\operatorname{sink}(M))$ over the connected $M$-heaps of degree $b$ and support $S$. By Lemma~\ref{A:lem:Dheaps} the second is the number of connected $D$-heaps of degree $d$ and support $S'$. This gives the first formula.

\Step{2} \emph{Case $b>d$.} By \eqref{A:eq:K}, $\phi(K)=s_3^d\,\phi(p_{b-d}(q))$. By \eqref{A:eq:product}, its coefficient at $z^V$ is the sum, over the ordered lists $(T_1,\dots,T_d)$ of pairwise disjoint triples, of $\coef{z^{V\setminus\bigcup T_i}}{\phi(p_{b-d}(q))}$. By Proposition~\ref{A:prop:Mheaps} this is the sum of $\omega(\sigma)$ over the starts, and $c=1$.

\Step{3} \emph{Case $b<d$.} By \eqref{A:eq:K}, $\phi(K)=s_3^b\,\phi(p_{d-b}(r))$. By \eqref{A:eq:product}, its coefficient at $z^V$ is the sum, over the ordered lists $(T_1,\dots,T_b)$ of pairwise disjoint triples, of $\coef{z^{V\setminus\bigcup T_i}}{\phi(p_{d-b}(r))}$. By Lemma~\ref{A:lem:Dheaps} this is the number of starts, and $\omega=1$, $c=1$.

\Step{4} \emph{Case $b=d$.} By \eqref{A:eq:K}, $\phi(K)=3s_3^b$, and $n=3b$. By \eqref{A:eq:product}, its coefficient at $z^V$ is three times the number of ordered lists $(T_1,\dots,T_b)$ of pairwise disjoint triples with union $V$. This is three times the number of starts, and $\omega=1$, $c=3$.
\end{proof}

\begin{definition}\label{A:def:path}
A \emph{path} from a start $\sigma=(T_1,\dots,T_m;s_0)$ is a sequence $\pi=(u_1,\dots,u_m)$ such that, for $i=1,\dots,m$ in this order, $u_i\in T_i$ is a valid choice for $T_i$ in the state $s_{i-1}$, where $s_i$ denotes the state produced by this choice. The path \emph{ends} at $s_m$. Its weight is
$\operatorname{wt}(\sigma,\pi)=\prod_{i=1}^m1/k_i$, where $k_i=k(u_i)$ is computed for the triple $T_i$ in the state $s_{i-1}$; by Definition~\ref{A:def:cover}, $k_i$ is the number of peelable pairs of $s_i$.
\end{definition}

The definition makes sense because the support of $s_{i-1}$ is $\supp(s_0)\cup T_1\cup\dots\cup T_{i-1}$, which is disjoint from $T_i$.

\begin{lemma}\label{A:lem:paths}
Let $\sigma=(T_1,\dots,T_m;s_0)$ be a start.
\begin{enumerate}[label=(\alph*)]
\item Let $0\le i\le m$, and let $(u_1,\dots,u_i)$ be a sequence of successive valid choices from $s_0$ for $T_1,\dots,T_i$: for $j=1,\dots,i$ in this order, $u_j\in T_j$ is a valid choice for $T_j$ in the state $s_{j-1}$, and $s_j$ is the state it produces. Then every $s_j$, $0\le j\le i$, is good. For $1\le j\le i$ both heaps of $s_j$ are non-empty, and $s_j$ has at least one peelable pair.
\item Let $\pi$ be a path from $\sigma$, with states $s_0,\dots,s_m$. Then the state $s_m=(M,D)$ is a target, and $w(\operatorname{sink}(M))=\omega(\sigma)$.
\end{enumerate}
\end{lemma}
\begin{proof}
\Step{1} (a) The base $s_0$ is good by definition. By Lemma~\ref{A:lem:good} and induction on $j$, every $s_j$ is good, and for $j\ge1$ both heaps are non-empty. For $j\ge1$, $(T_j\setminus\{u_j\},u_j)$ is a peelable pair of $s_j$ by (P4); this part of (P4) follows from (H1) and uses no hypothesis. The argument does not use that the sequence can be continued to a path.

\Step{2} (b) A path is a sequence as in (a) with $i=m$, so Step 1 applies to it. The support of $s_m$ is $V$. Each step adds $1$ to the degree of the $M$-heap and $1$ to the degree of the $D$-heap. If $b>d$, the final degrees are $(b-d)+d=b$ and $0+d=d$. If $b<d$, they are $0+b=b$ and $(d-b)+b=d$. If $b=d$, they are $b$ and $b=d$. Both heaps are connected by Step 1 since $m\ge1$. So $s_m$ is a target.

\Step{3} If $b>d$, then $M_0\ne\varnothing$, and by Lemma~\ref{A:lem:good} the sink of the $M$-heap never changes. So $w(\operatorname{sink}(M))=w(\operatorname{sink}(M_0))=\omega(\sigma)$. If $b\le d$, then $M_0=\varnothing$. By Lemma~\ref{A:lem:good}, after the first step the sink is the pair $T_1\setminus\{u_1\}$, of weight $1$, and it does not change afterwards. So $w(\operatorname{sink}(M))=1=\omega(\sigma)$.
\end{proof}

\begin{lemma}\label{A:lem:out}
For every start $\sigma$, $\sum_\pi\operatorname{wt}(\sigma,\pi)\ge c$, summed over all paths $\pi$ from $\sigma$.
\end{lemma}
\begin{proof}
\Step{1} For $0\le i\le m$ and a sequence $(u_1,\dots,u_i)$ of successive valid choices from $s_0$ for $T_1,\dots,T_i$, leading to the state $s_i$, let $W(u_1,\dots,u_i)$ be the sum of $\prod_{j=i+1}^m1/k_j$ over all $(u_{i+1},\dots,u_m)$ that complete it to a path. For $i=m$ this is the empty product, $W=1$. For $i<m$,
\[
W(u_1,\dots,u_i)=\sum_{u}\frac1{k(u)}\,W(u_1,\dots,u_i,u),
\]
summed over the valid choices $u$ for $T_{i+1}$ in $s_i$.

\Step{2} \emph{For $1\le i\le m$, $W(u_1,\dots,u_i)\ge1$.} This holds for $i=m$. Let $1\le i<m$ and suppose it holds for $i+1$. By Lemma~\ref{A:lem:paths}(a), $s_i$ is good, both its heaps are non-empty, and it has a peelable pair. Lemma~\ref{A:lem:localsum}(b) gives $\sum_u1/k(u)\ge1$, so the recursion gives
$W(u_1,\dots,u_i)\ge1$.

\Step{3} \emph{The first step.} The quantity to be bounded is the value of $W$ at the empty sequence, which is $\sum_u\frac1{k(u)}W(u)\ge\sum_u\frac1{k(u)}$ by Step 2, summed over the valid choices for $T_1$ in $s_0$. The base $s_0$ is a good state, because each of its heaps is empty or connected (Definition~\ref{A:def:start}), so Lemma~\ref{A:lem:localsum} applies to it. If $b=d$, both heaps of $s_0$ are empty and the sum $\sum_u\frac1{k(u)}$ over the valid choices for $T_1$ is $3=c$ by Lemma~\ref{A:lem:localsum}(a). If $b\neq d$, exactly one heap of $s_0$ is empty, and this sum $\sum_u\frac1{k(u)}$ is at least $1=c$ by Lemma~\ref{A:lem:localsum}(b).
\end{proof}

\begin{lemma}\label{A:lem:in}
For every target $\tau$, $\sum_{(\sigma,\pi)}\operatorname{wt}(\sigma,\pi)\le1$, summed over all starts $\sigma$ and all paths $\pi$ from $\sigma$ that end at $\tau$.
\end{lemma}
\begin{proof}
\Step{1} \emph{A random process.} Define a random process with initial state $\tau$ and at most $m$ rounds. In each round, let $s$ be the current state and $j$ the number of its peelable pairs. If $j=0$, the process stops. If $j\ge1$, one of the $j$ peelable pairs $(e,v)$ of $s$ is selected, each with probability $1/j$, independently of the past given $s$. Then the source $e$ is removed from the $M$-heap and the source $v$ from the $D$-heap,
and the result is the new current state. It is again a state in the sense of Definition~\ref{A:def:state}, since restricting an orientation keeps it acyclic and supports only shrink. Whether the new state is good plays no role in this proof: peelable pairs are defined for all states, so the next round is defined. After $m$ rounds the process stops. Big pieces are never removed, since the first component of a peelable pair is a pair. Pieces of a possible base are treated like all other pieces.

\Step{2} For a sequence $\rho=\bigl((e^1,v^1),\dots,(e^m,v^m)\bigr)$ let $\mathcal E_\rho$ be the event that the process completes $m$ rounds and removes $(e^i,v^i)$ in round $i$ for $i=1,\dots,m$. For different $\rho$ these events are disjoint, so $\sum_\rho\Pr(\mathcal E_\rho)\le1$.

\Step{3} \emph{From paths to removal sequences.} Let $\pi=(u_1,\dots,u_m)$ be a path from $\sigma=(T_1,\dots,T_m;s_0)$ ending at $\tau=s_m$, with intermediate states $s_i$. Put $e_i=T_i\setminus\{u_i\}$ and
\[
\rho(\sigma,\pi)=\bigl((e_m,u_m),(e_{m-1},u_{m-1}),\dots,(e_1,u_1)\bigr).
\]
By (P4), $(e_i,u_i)$ is a peelable pair of $s_i$ (this part of (P4) follows from (H1) and uses no hypothesis), and by (H3), removing it from $s_i$ yields $s_{i-1}$. So if the process has removed $(e_m,u_m),\dots,(e_{i+1},u_{i+1})$, its current state is $s_i$; the conditional probability that it removes $(e_i,u_i)$ next is $1/k_i$, because $k_i$ is the number of peelable pairs of $s_i$ (by Definition~\ref{A:def:path}). Therefore
\[
\Pr(\mathcal E_{\rho(\sigma,\pi)})=\prod_{i=1}^m\frac1{k_i}=\operatorname{wt}(\sigma,\pi).
\]

\Step{4} \emph{Injectivity.} For fixed $\tau$, the sequence $\rho(\sigma,\pi)$ determines $(\sigma,\pi)$. The entries $(e_i,u_i)$ give $u_i$ and $T_i=e_i\cup\{u_i\}$ for all $i$, and $s_0$ is the state obtained from $\tau$ by removing the pieces $e_m,u_m,\dots,e_1,u_1$. So distinct pairs $(\sigma,\pi)$ ending at $\tau$ give distinct sequences.

\Step{5} By Steps 2, 3 and 4, $\sum_{(\sigma,\pi)}\operatorname{wt}(\sigma,\pi)=\sum_{(\sigma,\pi)}\Pr(\mathcal E_{\rho(\sigma,\pi)})\le1$. Removal sequences that do not come from a path contribute only to the slack in this inequality.
\end{proof}

\begin{theorem}\label{A:thm:EK}
Let $G$ be claw-free and net-free with $\alpha(G)\le3$, and let $b,d\ge1$ with $n=2b+d$. Then $\coef{z^V}{\phi(E)}\ge\coef{z^V}{\phi(K)}$. Equivalently, $c_{(b+d,b)}(G)\ge0$.
\end{theorem}
\begin{proof}
\Step{1} Consider the finite sum
\[
\Phi=\sum_{\sigma}\ \sum_{\pi\text{ from }\sigma}\omega(\sigma)\operatorname{wt}(\sigma,\pi)
\]
over all starts $\sigma$ and all paths $\pi$ from $\sigma$. All its terms are positive.

\Step{2} By Lemma~\ref{A:lem:out} and Lemma~\ref{A:lem:EK}, $\Phi\ge\sum_\sigma\omega(\sigma)\,c=\coef{z^V}{\phi(K)}$.

\Step{3} By Lemma~\ref{A:lem:paths}(b), every path ends at a target $(M,D)$ with $w(\operatorname{sink}(M))=\omega(\sigma)$. Grouping the terms of $\Phi$ by target, and then using Lemma~\ref{A:lem:in} and Lemma~\ref{A:lem:EK},
\[
\Phi=\sum_{\tau=(M,D)}w(\operatorname{sink}(M))\sum_{(\sigma,\pi)\text{ ending at }\tau}\operatorname{wt}(\sigma,\pi)\ \le\ \sum_{\tau=(M,D)}w(\operatorname{sink}(M))=\coef{z^V}{\phi(E)} .
\]

\Step{4} Steps 2 and 3 give the inequality. The equivalence with $c_{(b+d,b)}(G)\ge0$ is Lemma~\ref{A:lem:twoparts}(b).
\end{proof}

\section{Proof of Theorem A}\label{A:sec:proof}

\begin{proof}[Proof of Theorem~\ref{A:thm:main}]
The proof is by induction on $n=|V|$.

\Step{1} If $n=0$, then $X_G=1=e_\varnothing$, and the only coefficient is $1$. Let $n\ge1$, and assume the theorem for all graphs with fewer vertices. Let $\lambda$ be a partition of $n$.

\Step{2} If $\lambda$ has more than three parts, then $c_\lambda(G)=0$ by Lemma~\ref{A:lem:coeff}.

\Step{3} If $\lambda=(n)$, then $c_\lambda(G)\ge0$ by Lemma~\ref{A:lem:Dheaps}.

\Step{4} If $\lambda=(b,b)$ with $b\ge1$, then $c_\lambda(G)\ge0$ by Proposition~\ref{A:prop:Mheaps}.

\Step{5} If $\lambda$ has exactly two parts and $\lambda_1>\lambda_2$, write $\lambda=(b+d,b)$ with $b,d\ge1$. Then $n=2b+d$, and $c_\lambda(G)\ge0$ by Theorem~\ref{A:thm:EK}.

\Step{6} If $\lambda$ has exactly three parts, then Lemma~\ref{A:lem:threeparts} gives $c_\lambda(G)=\sum_Tc_\mu(G-T)$, summed over the triples $T$, with $\mu$ a partition of $n-3$. Each $G-T$ is an induced subgraph of $G$. An induced subgraph of $G-T$ is an induced subgraph of $G$, so $G-T$ has no induced claw and no induced net, and $\alpha(G-T)\le3$ \CLAW\ \NET\ \ALPHA. By the induction hypothesis all terms are non-negative.
\end{proof}

\section{The role of the hypotheses in Part~A}\label{A:sec:hyp}

\subsection{The claw}

Let $G$ be the claw with centre $0$ and leaves $1,2,3$. Then $\alpha(G)=3$, $G$ is net-free, and $B$ consists of the triangle $123$ and the isolated vertex $0$. The only triple is $123$, and no pair contains $0$.

\begin{enumerate}[label=(\arabic*)]
\item The step that fails is Step 4 in the proof of Lemma~\ref{A:lem:i2}: the triple $T=123$ and the vertex $v=0$ have $N_T(v)=\varnothing$. The identity $i_2=s_1s_3$ fails at $A=V$: there is no partition of $V$ into two pairs, so $\coef{z^V}{i_2}=0$, while $\coef{z^V}{(s_1s_3)}=1$, from $z_0\cdot z_1z_2z_3$.
\item Lemma~\ref{A:lem:twoparts}(a) needs only $\alpha(G)\le3$. By \eqref{A:eq:qrelations}, $p_2(q)=(q_1+q_2+q_3)^2-2(q_1q_2+q_1q_3+q_2q_3)=\epsilon_2^2-2\epsilon_1\epsilon_3$. Hence
\[
c_{(2,2)}(G)=\coef{z^V}{(s_2^2-2s_1s_3)}=0-2\cdot1=-2 ,
\]
where $\coef{z^V}{s_2^2}=0$ because no pair contains $0$.
\end{enumerate}

\subsection{The net}

Let $G$ be the net with triangle $y_1y_2y_3$ and pendant vertices $x_i$ adjacent to $y_i$. In $B$, the set $x_1x_2x_3$ is a triple, no two of the $y_i$ are $B$-adjacent, and $y_i\Bd x_j$ if and only if $i\ne j$. No set of four vertices is a $K_4$: it would contain at most one $y_i$, hence all of $x_1,x_2,x_3$, but $y_i$ is not $B$-adjacent to $x_i$. So $\alpha(G)=3$.
Also $G$ is claw-free: the $G$-neighbourhood of $x_i$ has one element, and the $G$-neighbourhood of $y_i$ consists of $x_i$ and the two other $y_j$, which are adjacent to each other, so neither contains three pairwise non-adjacent vertices.

The triples are $x_1x_2x_3$, $y_1x_2x_3$, $y_2x_1x_3$ and $y_3x_1x_2$, since a triple contains at most one $y_i$.

\begin{enumerate}[label=(\arabic*)]
\item \emph{The coefficient of $s_3^2$.} The complement of $x_1x_2x_3$ is $y_1y_2y_3$. For $\{i,j,k\}=\{1,2,3\}$, the complement of $y_ix_jx_k$ is $x_iy_jy_k$. Each of these complements contains at least two of the $y_i$, so none is a triple, and $\coef{z^V}{s_3^2}=0$.
\item \emph{The coefficient of $i_3$.} In a partition of $V$ into three pairs, each $y_i$ is in a pair with some $x_j$, $j\ne i$. So the partitions correspond to the permutations of $\{1,2,3\}$ without fixed points, of which there are two: $\{y_1x_2,y_2x_3,y_3x_1\}$ and $\{y_1x_3,y_2x_1,y_3x_2\}$.
In the first, the unions of two pairs contain the triples $y_1x_2x_3\subseteq y_1x_2\cup y_2x_3$, $y_2x_1x_3\subseteq y_2x_3\cup y_3x_1$ and $y_3x_1x_2\subseteq y_3x_1\cup y_1x_2$. In the second, they contain $y_2x_1x_3\subseteq y_1x_3\cup y_2x_1$, $y_3x_1x_2\subseteq y_2x_1\cup y_3x_2$ and $y_1x_2x_3\subseteq y_3x_2\cup y_1x_3$.
So all pairs commute, $\coef{z^V}{i_3}=2$, and
\[
\coef{z^V}{\Delta}=0-2=-2 .
\]
\item The step that fails is Step 5 in the proof of Lemma~\ref{A:lem:split}: $V$ is the union of three pairwise commuting pairs but not of two triples, and $(x_1,x_2,x_3;y_1,y_2,y_3)$ is a sun. So Lemma~\ref{A:lem:i3} fails, and $M$-heaps are not defined.
\item \emph{The resulting coefficient.} Lemma~\ref{A:lem:twoparts}(a) needs only $\alpha(G)\le3$. From the identity $p_3=\varepsilon_1^3-3\varepsilon_1\varepsilon_2+3\varepsilon_3$ between the power sum and the elementary symmetric polynomials $\varepsilon_1,\varepsilon_2,\varepsilon_3$ of three quantities, applied to $q_1,q_2,q_3$ with \eqref{A:eq:qrelations},
\[
c_{(3,3)}(G)=\coef{z^V}{\bigl(s_2^3-3s_1s_2s_3+3s_3^2\bigr)} .
\]
Here $\coef{z^V}{s_2^3}=3!\cdot2=12$, since it counts ordered partitions of $V$ into three pairs. The coefficient $\coef{z^V}{(s_1s_2s_3)}$ counts the ordered partitions of $V$ into a vertex, a pair and a triple. For the triple $x_1x_2x_3$ the remaining vertices $y_1,y_2,y_3$ contain no pair. For the triple $y_ix_jx_k$ the remaining vertices are $x_i,y_j,y_k$, and they contain exactly the two pairs $x_iy_j$ and $x_iy_k$. So the count is
$3\cdot2=6$. Therefore $c_{(3,3)}(G)=12-3\cdot6+3\cdot0=-6$.
\end{enumerate}

\subsection{Independence number four}

Let $G$ be the graph with vertex set $V=\{1,2,3,4\}$ and no edges. It has no induced claw and no induced net, and $\alpha(G)=4$. Every map from $V$ to the set of colours is a proper colouring, so $X_G=e_1^4$. Hence
$c_{(1,1,1,1)}(G)=1$, and all other coefficients are $0$.

In the proof of Theorem~A the first step that fails is Step 2, where Lemma~\ref{A:lem:coeff} is quoted. For this $G$ the first claim of that lemma, $c_\lambda(G)=0$ for every $\lambda$ with more than three parts, is false for $\lambda=(1,1,1,1)$. In the proof of the lemma, Step 1 fails
at the sentence that each $S_i$ has at most three elements, since $V$ itself is a stable set with four elements. For $N=1$ the left-hand side of the formula in that step is $x_1^4$, and the right-hand side is $\coef{z^V}{(1+s_1x_1+s_2x_1^2+s_3x_1^3)}=0$, because the monomial $z^V$ does not occur in $s_1$, $s_2$ or $s_3$.

Theorem~A is not contradicted: its hypothesis $\alpha(G)\le3$ does not hold for this $G$, and its conclusion does, because no coefficient of $X_G=e_1^4$ is negative. So the example shows that the hypothesis is needed for Lemma~\ref{A:lem:coeff}; it does not show that it is needed for the conclusion of Theorem~A.

\part*{Part B. Independence number at least four, and the main theorem}

\providecommand{\hCLAW}{\textbf{[CLAW]}}
\providecommand{\hNET}{\textbf{[NET]}}
\providecommand{\hALPHA}{\textbf{[ALPHA$\ge$4]}}
\providecommand{\hCONN}{\textbf{[CONN]}}
\providecommand{\hDOM}{\textbf{[DOM]}}
\providecommand{\hMAX}{\textbf{[MAX]}}
\providecommand{\hvia}[2]{(via #1: #2)}
\providecommand{\Arc}{\operatorname{Arc}}
\providecommand{\clawof}[2]{\mathrm{claw}(#1;\,#2)}
\providecommand{\netof}[2]{\mathrm{net}(#1;\,#2)}
\providecommand{\Nout}{N^{+}}
\providecommand{\Nin}{N^{-}}
\providecommand{\trS}{\operatorname{tr}}
\providecommand{\blow}[2]{#1^{(#2)}}

\emergencystretch=3em
\section{Blow-ups, homogeneous pairs, and the statement of Theorem B}
\label{B:sec:prelim}

Throughout, graphs are finite and simple, and $u\sim v$ and $u\nadj v$ denote adjacency and non-adjacency of
distinct vertices. The empty set counts as a clique and as a stable set. For disjoint vertex sets $P,Q$ we say that
$P$ is \emph{complete} to $Q$ if every vertex of $P$ is adjacent to every vertex of $Q$, and \emph{anticomplete} to
$Q$ if there is no edge between $P$ and $Q$; for a single vertex $u$ we write ``$u$ is complete to $Q$'' instead of
``$\{u\}$ is complete to $Q$''. A vertex $u\notin Q$ is \emph{mixed} on $Q$ if it has both a neighbour and a
non-neighbour in $Q$.

We write $\clawof{c}{x,y,z}$ for the graph in which $c$ is adjacent to $x,y,z$ and $x,y,z$ are pairwise
non-adjacent, and $\netof{p,q,r}{x,y,z}$ for the graph in which $p,q,r$ are pairwise adjacent, $x\sim p$, $y\sim q$,
$z\sim r$, and there are no other edges. Whenever we say that a graph \emph{contains}
$\clawof{c}{x,y,z}$ or $\netof{p,q,r}{x,y,z}$ we mean that the named vertices are distinct and induce exactly this
graph.

\begin{definition}[blow-up]\label{B:def:blowup}
Let $G=(V,E)$ be a graph. A \emph{multiplicity vector} on $V$ is a function $\mu:V\to\Z_{\ge0}$. The
\emph{(clique) blow-up} $\blow G\mu$ is the graph with vertex set $\{(v,i): v\in V,\ 1\le i\le \mu(v)\}$ in which
two distinct vertices $(v,i)$ and $(w,j)$ are adjacent if and only if $v=w$ or $v\sim w$. The graph $G$ is called the
\emph{base graph} of the blow-up. Multiplicity $0$ amounts to deleting the vertex, and $\blow G\mu\cong G$ if
$\mu\equiv1$.
\end{definition}

\begin{definition}[homogeneous pair of cliques, crossing]\label{B:def:hom}
Let $G=(V,E)$ be a graph and let $A,B\subseteq V$ be disjoint cliques. The pair $(A,B)$ is a \emph{homogeneous pair
of cliques} if no vertex of $V\setminus(A\cup B)$ is mixed on $A$ and no vertex of $V\setminus(A\cup B)$ is mixed on
$B$. A \emph{crossing} of $(A,B)$ is a quadruple $(a_1,a_2,b_1,b_2)$ with $a_1,a_2\in A$, $b_1,b_2\in B$ and
\[
 a_1\sim b_1,\qquad a_2\sim b_2,\qquad a_1\nadj b_2,\qquad a_2\nadj b_1 .
\]
Then necessarily $a_1\ne a_2$ and $b_1\ne b_2$. The pair is \emph{crossing} if it has a crossing.
\end{definition}

The edges between $A$ and $B$ are arbitrary in this definition. If $(a_1,a_2,b_1,b_2)$ is a crossing of $(A,B)$, then
$(b_1,b_2,a_1,a_2)$ is a crossing of $(B,A)$, because the four conditions are the same.

\begin{definition}[induced $C_4$, dominating]\label{B:def:C4}
An \emph{induced $C_4$} of $G$ is a sequence $C=c_1c_2c_3c_4$ of four distinct vertices with
$c_1\sim c_2\sim c_3\sim c_4\sim c_1$, $c_1\nadj c_3$, $c_2\nadj c_4$. Indices of the $c_i$ are read modulo $4$. We
also write $C$ for the set $\{c_1,c_2,c_3,c_4\}$. It is \emph{dominating} if every vertex of $V\setminus C$ has a
neighbour in $C$. An \emph{induced $C_5$} is a sequence $h_1\dots h_5$ of distinct vertices in which $h_i\sim h_j$ if
and only if $i-j\equiv\pm1 \pmod 5$.
\end{definition}

If $(a_1,a_2,b_1,b_2)$ is a crossing of a pair of disjoint cliques, then $a_1a_2b_2b_1$ is an induced $C_4$, because
$a_1\sim a_2\sim b_2\sim b_1\sim a_1$, $a_1\nadj b_2$ and $a_2\nadj b_1$.

\begin{theorem}[Theorem B]\label{B:thm:B}
Assume that every proper circular arc graph is $e$-positive \EXT{V}. Let $G$ be a connected graph with no induced
claw, no induced net, and $\alpha(G)\ge4$. Then for every multiplicity vector $\mu:V(G)\to\Z_{\ge0}$ the blow-up
$\blow G\mu$ is $e$-positive. In particular $G$ itself is $e$-positive.
\end{theorem}

The connectedness and the bound on $\alpha$ are required of the base graph $G$ only; $\blow G\mu$ may be
disconnected, may be empty, and may have a smaller independence number. The statement covers all blow-ups of $G$; it contains
Theorem~\ref{F:thm:B} as the case $\mu\equiv1$. The proof is given in
Section~\ref{B:sec:reduction}. It uses the averaging identity of Section~\ref{B:sec:averaging} and the structure
theorem, Theorem~\ref{B:thm:structure}, whose proof occupies Sections~\ref{B:sec:C4} and~\ref{B:sec:arcs}.

We now record the two closure properties of the class of proper circular arc (PCA) graphs that are needed. For
$x,y\in\R/\Z$ let $\operatorname{dist}(x,y)$ be the minimum of $|\tilde x-\tilde y|$ over all real representatives
$\tilde x,\tilde y$ of $x,y$. Recall that $\Arc(s,l)$, for $0\le l<1$, is the image in $\R/\Z$ of $[s,s+l]$.

\begin{lemma}\label{B:lem:pca-sub}
Every induced subgraph of a PCA graph is a PCA graph.
\end{lemma}
\begin{proof}
Restrict $s$ and $l$ to the smaller vertex set. Conditions (i) and (ii) in the definition of a PCA graph are
conditions on pairs of vertices, so they remain true.
\end{proof}

\begin{lemma}\label{B:lem:pca-blow}
If $G$ is a PCA graph and $\mu$ is a multiplicity vector on $V(G)$, then $\blow G\mu$ is a PCA graph.
\end{lemma}
\begin{proof}
\Step{1} \emph{Reduction to adding one twin.} For a graph $H$ and $v\in V(H)$ let $H^{+v}$ be the graph obtained by
adding one new vertex $v'$ with $v'\sim v$ and, for $u\ne v$, $v'\sim u$ if and only if $v\sim u$. Let $G_0$ be the
subgraph of $G$ induced by $\{v:\mu(v)\ge1\}$. It is PCA by Lemma~\ref{B:lem:pca-sub}, and it is isomorphic to the
blow-up of $G$ with multiplicities $\min(\mu(v),1)$. If $\nu(v)\ge1$, then raising $\nu(v)$ by one changes
$\blow G\nu$ into a graph isomorphic to $(\blow G\nu)^{+(v,1)}$, because the new vertex $(v,\nu(v)+1)$ is adjacent
to $(v,1)$ and has the same other neighbours as $(v,1)$. Hence $\blow G\mu$ is obtained from $G_0$ by finitely many
operations $H\mapsto H^{+v}$, and it suffices to prove: if $H$ is PCA and $v\in V(H)$, then $H^{+v}$ is PCA.

\Step{2} \emph{Thickening.} Let $s,l$ represent $H$ as in the definition of a PCA graph, and write $I_u=\Arc(s(u),l(u))$. For $\delta>0$ with
$l(u)+2\delta<1$ for all $u$ put $I_u^\delta=\Arc(s(u)-\delta,\,l(u)+2\delta)$; this is the set of all points at
distance at most $\delta$ from $I_u$. We claim that for all sufficiently small $\delta>0$ the arcs $I^\delta_u$ again
represent $H$, that is, satisfy (i) and (ii).
If $u\ne w$, then $I_u\not\subseteq I_w$, so there is a point $x\in I_u\setminus I_w$; as $I_w$ is closed, $x$ has
positive distance from $I_w$, and if $\delta$ is smaller than this distance then $x\in I_u\subseteq I_u^\delta$ and
$x\notin I_w^\delta$, so $I_u^\delta\not\subseteq I_w^\delta$. If $I_u\cap I_w=\emptyset$, then the two compact sets
have positive distance, and $I^\delta_u\cap I^\delta_w=\emptyset$ if $2\delta$ is smaller than it. If
$I_u\cap I_w\neq\emptyset$, then $I^\delta_u\cap I^\delta_w\ne\emptyset$. There are finitely many pairs $(u,w)$, so
one $\delta>0$ serves for all of them. Fix it.

\Step{3} \emph{The arc of the twin.} Let $L=l(v)+2\delta$, so $0<L<1$. For $\varepsilon>0$ let
$I'=\Arc(s(v)-\delta+\varepsilon,\,L)$ be the arc $I_v^\delta$ shifted by $\varepsilon$. We assign $I'$ to $v'$ and
$I_u^\delta$ to $u\in V(H)$, and check that (i) and (ii) hold for $H^{+v}$ if $\varepsilon$ is small enough. Again
finitely many conditions on $\varepsilon$ occur.
\begin{itemize}
\item \emph{Condition (i) for $v,v'$.} Let $0<\varepsilon<\min(L,1-L)$, and put $t=s(v)-\delta$. The point $t$ of $I_v^\delta$ is
not in $I'$: otherwise $t+k\in[t+\varepsilon,t+\varepsilon+L]$ for some integer $k$, but $k\le0$ is impossible because
$\varepsilon>0$ and $k\ge1$ is impossible because $\varepsilon+L<1$. The point $t+\varepsilon+L$ of $I'$ is not in
$I_v^\delta$: otherwise $t+\varepsilon+L+k\in[t,t+L]$ for some integer $k$, but $k\ge0$ is impossible because
$\varepsilon>0$ and $k\le-1$ is impossible because $\varepsilon+L<1$. So neither arc contains the other.
\item \emph{Condition (ii) for $v,v'$.} The point $t+\varepsilon$ lies in both arcs because $\varepsilon<L$, and
$v\sim v'$.
\item \emph{Condition (i) for $u\ne v$ and $v'$.} There is a point $x\in I^\delta_u\setminus I^\delta_v$; it has
positive distance from $I^\delta_v$, and if $\varepsilon$ is smaller than this distance then $x\notin I'$. So
$I_u^\delta\not\subseteq I'$. There is a point $y\in I^\delta_v\setminus I^\delta_u$, at positive distance from
$I^\delta_u$; if $\varepsilon$ is smaller than this distance then $y+\varepsilon\in I'\setminus I_u^\delta$. So
$I'\not\subseteq I_u^\delta$.
\item \emph{Condition (ii) for $u\ne v$ and $v'$.} If $u\sim v$, there is $x\in I_u\cap I_v$, and for $\varepsilon\le\delta$ the point $x+\varepsilon$ is
at distance at most $\delta$ from $x\in I_u$, so it lies in $I_u^\delta$, and it lies in $I'$ because $x\in
I_v\subseteq I_v^\delta$. So $I'$ meets $I_u^\delta$, as required since $u\sim v'$. If $u\nadj v$, then
$I_u^\delta$ and $I_v^\delta$ are disjoint compact sets, and $I'\cap I_u^\delta=\emptyset$ as soon as $\varepsilon$ is
smaller than their distance, as required since $u\nadj v'$.
\end{itemize}
For pairs of vertices of $H$ conditions (i) and (ii) hold by Step~2. So $H^{+v}$ is PCA.
\end{proof}

\section{The averaging identity for a homogeneous pair of cliques}
\label{B:sec:averaging}

No hypothesis on claws, nets, $\alpha$ or connectedness is used in this section.

\medskip\noindent\textbf{Setting.}
Let $G=(V,E)$ be a graph and $(A,B)$ a homogeneous pair of cliques of $G$ with $p=|A|\le q=|B|$. The value $p=0$ is
allowed. The bipartite graph between $A$ and $B$ is arbitrary. Let
\[
D=\{(a,b)\in A\times B:\ a\nadj b\}
\]
be the set of non-adjacent pairs. For an arbitrary set $D'\subseteq A\times B$ let $G\langle D'\rangle$ be the graph
on $V$ in which $a\in A$ and $b\in B$ are adjacent if and only if $(a,b)\notin D'$, and in which every other pair of
vertices is adjacent if and only if it is adjacent in $G$. So $G\langle D\rangle=G$. Fix an enumeration $a^1,\dots,a^p$
of $A$ and for $0\le k\le p$ put
\[
 D_k=\{a^1,\dots,a^k\}\times B,\qquad G_k=G\langle D_k\rangle .
\]
So in $G_k$ the $k$ vertices $a^1,\dots,a^k$ are anticomplete to $B$ and the other $p-k$ vertices of $A$ are complete
to $B$. For an injection $\varphi:A\to B$ let
\[
h(\varphi)=\#\{a\in A:\ (a,\varphi(a))\in D\}.
\]
The number of injections $A\to B$ is $q!/(q-p)!\geq 1$. For $0\le k\le p$ let
\[
 w_k=\frac{(q-p)!}{q!}\;\#\{\varphi:A\to B\text{ injective},\ h(\varphi)=k\}.
\]
Thus $w_0,\dots,w_p$ are non-negative rational numbers with sum $1$: they are the probabilities of the events $h=k$
if $\varphi$ is chosen uniformly at random among all injections $A\to B$.

\begin{theorem}[averaging identity]\label{B:thm:avg}
In this setting $X_G=\sum_{k=0}^{p} w_k\,X_{G_k}$. Omitting the terms with $w_k=0$, this expresses $X_G$ as a convex
combination, with positive rational weights of sum $1$, of functions $X_{G_k}$. In particular
$c_\lambda(G)=\sum_k w_k\,c_\lambda(G_k)$ for every partition $\lambda$ of $|V|$.
\end{theorem}
\begin{proof}
For $D'\subseteq A\times B$ and $j\ge0$, a \emph{$j$-matching} in $D'$ is a set of $j$ elements of $D'$ no two of which
have the same first entry or the same second entry. Let $m_j(D')$ be the number of $j$-matchings in $D'$. In
particular $m_0(D')=1$ and $m_j(D')=0$ for $j>p$.

\Step{1} \emph{There are formal power series $\Phi_0,\dots,\Phi_p$, not depending on $D'$, with
$X_{G\langle D'\rangle}=\sum_{j=0}^p m_j(D')\,\Phi_j$ for every $D'\subseteq A\times B$.}

Put $U=V\setminus(A\cup B)$. Call a triple $(\rho,S,T)$ \emph{admissible} if $\rho$ is a proper colouring of $G[U]$ with
colours in $\Z_{>0}$; $S,T\subseteq\Z_{>0}$ with $|S|=p$, $|T|=q$; $\rho(u)\notin S$ for every $u\in U$ that is
complete to $A$; and $\rho(u)\notin T$ for every $u\in U$ that is complete to $B$. Admissibility does not depend on
$D'$.

Let $\kappa$ be a proper colouring of $G\langle D'\rangle$. Put $\rho=\kappa|_U$, $S=\kappa(A)$, $T=\kappa(B)$. Since $A$ and
$B$ are cliques, $\kappa$ is injective on $A$ and on $B$, so $|S|=p$ and $|T|=q$; and a vertex of $U$ that is complete
to $A$ (to $B$) has a colour outside $S$ (outside $T$). So $(\rho,S,T)$ is admissible. Conversely fix an admissible
$(\rho,S,T)$ and count the proper colourings $\kappa$ of $G\langle D'\rangle$ with $\kappa|_U=\rho$, $\kappa(A)=S$,
$\kappa(B)=T$. Such a $\kappa$ is given by a pair of bijections $\kappa_A:A\to S$, $\kappa_B:B\to T$. Given any pair of bijections, the resulting colouring is
proper on edges inside $U$, inside $A$ and inside $B$. It is proper on edges between $U$ and $A$: by homogeneity every
$u\in U$ is complete or anticomplete to $A$, and in the first case $\rho(u)\notin S$. It is proper on edges between
$U$ and $B$: every $u\in U$ is complete or anticomplete to $B$, and in the first case $\rho(u)\notin T$. So
it is proper for $G\langle D'\rangle$ if and only if the set
\[
M(\kappa_A,\kappa_B)=\{(a,b)\in A\times B:\ \kappa_A(a)=\kappa_B(b)\}
\]
is contained in $D'$. Let $j=|S\cap T|$. Each colour in $S\cap T$ is used by exactly one vertex of $A$ and exactly one
vertex of $B$, and distinct colours are used by distinct vertices. Hence $M(\kappa_A,\kappa_B)$ is a $j$-matching.
For a given $j$-matching $M$, the pairs with $M(\kappa_A,\kappa_B)=M$ are obtained by choosing a bijection from $M$ to
$S\cap T$ (the common colour of each pair in $M$), a bijection from the $p-j$ vertices of $A$ not in $M$ to
$S\setminus T$, and a bijection from the $q-j$ vertices of $B$ not in $M$ to $T\setminus S$; every such choice gives
$M(\kappa_A,\kappa_B)=M$ because $S\setminus T$ and $T\setminus S$ are disjoint from each other and from $S\cap T$.
So there are $j!\,(p-j)!\,(q-j)!$ pairs for each $M$, and in total $j!\,(p-j)!\,(q-j)!\,m_j(D')$ proper colourings
belong to $(\rho,S,T)$. For all of them the monomial $\prod_{v}x_{\kappa(v)}$ equals
$\prod_{u\in U}x_{\rho(u)}\prod_{s\in S}x_s\prod_{t\in T}x_t$. Summing over all admissible triples gives the claim with
\[
\Phi_j=j!\,(p-j)!\,(q-j)!\sum_{\substack{(\rho,S,T)\text{ admissible}\\ |S\cap T|=j}}\ \prod_{u\in U}x_{\rho(u)}
\prod_{s\in S}x_s\prod_{t\in T}x_t .
\]
This is a well defined formal power series, since every monomial arises from finitely many triples.

\Step{2} \emph{$m_j(D_k)=\binom kj\,\frac{q!}{(q-j)!}$ for $0\le j,k\le p$.} A $j$-matching in
$D_k=\{a^1,\dots,a^k\}\times B$ is obtained by choosing the $j$ vertices of $\{a^1,\dots,a^k\}$ which occur in it and an
injection from this set to $B$. For $j>k$ both sides are $0$.

\Step{3} \emph{$\sum_{k=0}^p w_k\,m_j(D_k)=m_j(D)$ for $0\le j\le p$.} By definition of $w_k$ and by Step~2,
\[
\sum_{k}w_k\,m_j(D_k)=\frac{q!}{(q-j)!}\sum_k w_k\binom kj=\frac{q!}{(q-j)!}\cdot\frac{(q-p)!}{q!}
\sum_{\varphi}\binom{h(\varphi)}j ,
\]
the last sum being over all injections $\varphi:A\to B$. The number $\binom{h(\varphi)}{j}$ is the number of
$j$-subsets $K$ of $\{a\in A:(a,\varphi(a))\in D\}$, and $K\mapsto\{(a,\varphi(a)):a\in K\}$ is a bijection from these
subsets to the $j$-matchings $M$ in $D$ which are contained in the graph $\{(a,\varphi(a)):a\in A\}$ of $\varphi$. So
$\sum_\varphi\binom{h(\varphi)}j$ is the number of pairs $(M,\varphi)$ where $M$ is a $j$-matching in $D$ and $\varphi$
is an injection with $\varphi(a)=b$ for all $(a,b)\in M$. For fixed $M$ these $\varphi$ correspond to the injections from
the remaining $p-j$ vertices of $A$ to the remaining $q-j$ vertices of $B$, and there are $(q-j)!/(q-p)!$ of
them. Hence
\[
\sum_kw_k\,m_j(D_k)=\frac{q!}{(q-j)!}\cdot\frac{(q-p)!}{q!}\cdot m_j(D)\,\frac{(q-j)!}{(q-p)!}=m_j(D).
\]

\Step{4} \emph{Conclusion.} By Step~1 for $D'=D_k$, Step~3, and Step~1 for $D'=D$,
\[
\sum_kw_kX_{G_k}=\sum_j\Big(\sum_kw_k\,m_j(D_k)\Big)\Phi_j=\sum_jm_j(D)\,\Phi_j=X_{G\langle D\rangle}=X_G .
\]
The statement about $c_\lambda$ follows since $c_\lambda$ is the coefficient of $X$ with respect to the basis
$(e_\lambda)$ and so is linear in $X$ \EXT{Sym}.
\end{proof}

\begin{remark}\label{B:rem:swap}
If $|A|>|B|$, then Theorem~\ref{B:thm:avg} applies to the pair $(B,A)$, which is a homogeneous pair of cliques if and
only if $(A,B)$ is. In this case $\varphi$ is a random injection $B\to A$, and it is the vertices of $B$ that become
complete or anticomplete to $A$. In all cases the vertices of the \emph{smaller} side are split into two groups.
\end{remark}

\section{Induced 4-cycles and forced closure}
\label{B:sec:C4}

\begin{lemma}[the $C_4$ lemma]\label{B:lem:C4}
Let $G$ be a connected graph with no induced claw, no induced net and $\alpha(G)\ge4$. Let $C=c_1c_2c_3c_4$ be an induced
$C_4$ of $G$. For $u\in V\setminus C$ let $N_C(u)=N(u)\cap C$. Put
\begin{gather*}
E_i=\{u\in V\setminus C: N_C(u)=\{c_i,c_{i+1}\}\}\quad(i\in\Z/4),\qquad E_*=E_1\cup E_2\cup E_3\cup E_4,\\
D_*=\{u\in V\setminus C:|N_C(u)|\ge3\},\qquad Z=\{u\in V\setminus C:N_C(u)=\emptyset\}.
\end{gather*}
Then $V=C\cup D_*\cup E_*\cup Z$, there is no edge between $Z$ and $D_*$, each $E_i$ is a clique, and exactly one of the following holds.
\begin{enumerate}[label=\textup{(\Roman*)}]
\item Exactly one of the sets $E_1\cup E_3$, $E_2\cup E_4$ is non-empty, and some vertex of $Z$ is adjacent to some
vertex of $E_*$.
\item $E_1,E_2,E_3,E_4$ are all non-empty, $Z=\emptyset$, $\alpha(G)=4$, and every stable set with at least four
elements is of the form $\{e_1,e_2,e_3,e_4\}$ with $e_i\in E_i$.
\end{enumerate}
Consequently \textup{(I)} holds if and only if $C$ is not dominating, and \textup{(II)} holds if and only if $C$ is dominating.
\end{lemma}
\begin{proof}
The sets $C,D_*,E_1,\dots,E_4,Z$ are pairwise disjoint by definition.

\Step{1} \emph{$V=C\cup D_*\cup E_*\cup Z$.} Let $u\in V\setminus C$. If $u$ is in none of the other sets, then
$N_C(u)$ is $\{c_i\}$ or $\{c_i,c_{i+2}\}$ for some $i$. In both cases $u\sim c_i$, $u\nadj c_{i-1}$, $u\nadj c_{i+1}$,
and $c_{i-1}\nadj c_{i+1}$, so $G$ contains $\clawof{c_i}{u,c_{i-1},c_{i+1}}$, a contradiction \hCLAW.

\Step{2} \emph{Each $E_i$ is a clique.} If $e,e'\in E_i$ are distinct and non-adjacent, then $c_i$ is adjacent to $e$,
$e'$, $c_{i-1}$, and $c_{i-1}$ is adjacent to neither $e$ nor $e'$; so $G$ contains $\clawof{c_i}{e,e',c_{i-1}}$, a
contradiction \hCLAW.

\Step{3} \emph{There is no edge between $Z$ and $D_*$.} Let $u\in D_*$. At most one vertex of $C$ is not in $N_C(u)$, so for some
$i$ both $c_i$ and $c_{i+2}$ are in $N_C(u)$. If $z\in Z$ and $z\sim u$, then $G$ contains
$\clawof{u}{z,c_i,c_{i+2}}$, a contradiction \hCLAW.

\Step{4} \emph{Every stable set $P\subseteq C\cup D_*$ has $|P|\le2$.} A stable subset of $C$ is empty, a single vertex, or
$\{c_i,c_{i+2}\}$ for some $i$.
\begin{itemize}
\item If $P\cap C=\{c_i,c_{i+2}\}$: every $u\in D_*$ misses at most one vertex of $C$, hence is adjacent to $c_i$ or
to $c_{i+2}$ and is not in $P$. So $|P|=2$.
\item If $P\cap C=\{c_i\}$: every $u\in P\cap D_*$ misses $c_i$, so $N_C(u)=C\setminus\{c_i\}\ni c_{i+1}$. If there
were two such vertices $u,u'$, then $G$ would contain $\clawof{c_{i+1}}{c_i,u,u'}$ \hCLAW. So $|P|\le2$.
\item If $P\cap C=\emptyset$ and $|P|\ge3$: three members of $P$ have together at least $9$ incidences with the four
vertices of $C$, so some $c_i$ is adjacent to all three, and these three vertices are the leaves of an induced claw with
centre $c_i$, a contradiction \hCLAW.
\end{itemize}

\Step{5} \emph{$E_*\ne\emptyset$.} Suppose $E_*=\emptyset$. By Step~1, $V=C\cup D_*\cup Z$. There is no edge between
$Z$ and $C$ by definition and none between $Z$ and $D_*$ by Step~3. As $G$ is connected and $C\neq\emptyset$, $Z=\emptyset$ \hCONN. So $V=C\cup D_*$ and $\alpha(G)\le2$ by
Step~4, a contradiction \hALPHA{} (only $\alpha(G)\ge3$ is needed here).

\Step{6} \emph{If $P$ is a stable set with $P\cap Z=\emptyset$ and $|P|\ge4$, then $|P|=4$ and $|P\cap E_i|=1$ for
every $i$.} If $c_i\notin P$, then $c_i$ has at most two neighbours in $P$, since three of them would be the leaves of an
induced claw with centre $c_i$ \hCLAW. Every member of $P\setminus C$ is in $D_*\cup E_*$ and so has at least two neighbours in $C$.
\begin{itemize}
\item \emph{Case $P\cap C=\emptyset$.} The number $J$ of pairs $(u,c_i)$ with $u\in P$, $u\sim c_i$ satisfies
$2|P|\le J\le 8$. So $|P|=4$, $J=8$, and every $u\in P$ has exactly two neighbours in $C$. Thus
$P\subseteq E_*$. By Step~2, $|P\cap E_i|\le1$ for each $i$, and since $|P|=4$ equality holds for each $i$.
\item \emph{Case $P\cap C=\{c_i\}$.} Every $u\in P\setminus\{c_i\}$ misses $c_i$ and has at least two neighbours among
$c_{i+1},c_{i+2},c_{i+3}$. The vertex $c_{i+1}$ has at most two neighbours in $P$, one of which is $c_i$; so it has at
most one neighbour in $P\setminus\{c_i\}$. The vertex $c_{i+3}$ has at most two neighbours in $P$, one of which is
$c_i$; so it also has at most one neighbour in $P\setminus\{c_i\}$. The vertex $c_{i+2}$ has at most two. So
$2|P\setminus\{c_i\}|\le1+2+1=4$ and $|P|\le3$, a contradiction.
\item \emph{Case $P\cap C=\{c_i,c_{i+2}\}$.} A vertex $u\in P\setminus C$ would have $N_C(u)\subseteq\{c_{i+1},c_{i+3}\}$
and $|N_C(u)|\ge2$, so $N_C(u)=\{c_{i+1},c_{i+3}\}$. Such a vertex is in none of $C,D_*,E_*,Z$, contrary to Step~1. So
$|P|=2$, a contradiction.
\end{itemize}

\Step{7} \emph{If $E_i$ and $E_{i+1}$ are both non-empty for some $i$, then \textup{(II)} holds.}

\emph{(7a) Let $z\in Z$, $x\in E_j$, $z\sim x$, and let $y\in E_{j+1}\cup E_{j-1}$. Then $z\sim y$.} Suppose
$z\nadj y$. First let $y\in E_{j+1}$. We have $N_C(x)=\{c_j,c_{j+1}\}$ and $N_C(y)=\{c_{j+1},c_{j+2}\}$. If $x\sim y$, then $G$
contains $\clawof{x}{z,y,c_j}$ \hCLAW. If $x\nadj y$, then $G$ contains $\netof{x,c_j,c_{j+1}}{z,c_{j-1},y}$: the
required edges are present, $c_{j-1}$ is adjacent to neither $x$ nor $c_{j+1}$ nor $y$, $y$ is adjacent to neither $x$ nor $c_j$, and $z$ is
adjacent to none of $c_j,c_{j+1},c_{j-1},y$ \hNET. Now let $y\in E_{j-1}$, so $N_C(y)=\{c_{j-1},c_j\}$. If $x\sim y$, then $G$ contains
$\clawof{x}{z,y,c_{j+1}}$ \hCLAW. If $x\nadj y$, then $G$ contains $\netof{x,c_{j+1},c_j}{z,c_{j+2},y}$: the required
edges are present, $c_{j+2}$ is adjacent to neither $x$ nor $c_j$ nor $y$, $y$ is adjacent to neither $x$ nor $c_{j+1}$, and $z$ is adjacent to none of
$c_{j+1},c_j,c_{j+2},y$ \hNET. All cases are contradictory.

\emph{(7b) A vertex $z\in Z$ with a neighbour in $E_*$ is complete to $E_*$.} Let
$J=\{i\in\Z/4:E_i\ne\emptyset\}$. The set $J$ contains two consecutive elements, so the subgraph of the cycle
$\Z/4$ (with $i$ joined to $i\pm1$) induced by $J$ is connected: it is one edge, a path with three vertices, or the
whole cycle. Suppose $z$ is adjacent to $x\in E_j$. If $j'\in J$ is a neighbour of $j$ in the cycle, then $z$ is complete
to $E_{j'}$ by (7a). Applying (7a) along paths in $J$, and using that each $E_{j'}$ with $j'\in J$ is non-empty, we find that $z$ is complete to
$E_{j'}$ for each $j'\in J\setminus\{j\}$. Since $|J|\geq 2$ and $J$ is connected, $j$ has a neighbour $j'$ in $J$, and (7a), applied to $z$ and a vertex
of $E_{j'}$, shows that $z$ is complete to $E_j$ as well.

\emph{(7c) $Z$ is complete to $E_*$.} Let $Z_1$ be the set of vertices of $Z$ with a neighbour in $E_*$, and
$Z_0=Z\setminus Z_1$. By (7b) $Z_1$ is complete to $E_*$. Suppose $Z_0\ne\emptyset$. Vertices of $Z_0$ have no neighbours in
$C$, in $D_*$ (Step~3), or in $E_*$. Since $G$ is connected, some $z'\in Z_0$ is adjacent to some $z\in Z_1$ \hCONN. Choose
$x\in E_i$ and $y\in E_{i+1}$. Then $z\sim x,y$ and $z'\nadj x,y$. If $x\nadj y$, then $G$ contains $\clawof{z}{z',x,y}$ \hCLAW. If $x\sim y$, then
$G$ contains $\netof{z,x,y}{z',c_i,c_{i+2}}$: indeed $x\sim c_i$, $y\sim c_{i+2}$, $c_i$ is adjacent to neither $y$ nor $z$ nor $z'$ nor $c_{i+2}$, and
$c_{i+2}$ is adjacent to neither $x$ nor $z$ nor $z'$ \hNET. Both are contradictory. So $Z_0=\emptyset$.

\emph{(7d) $Z$ is a clique.} If $z,z'\in Z$ are distinct and non-adjacent, take $x\in E_i$; by (7c) $G$ contains
$\clawof{x}{z,z',c_i}$ \hCLAW, a contradiction.

\emph{(7e) Conclusion.} Let $P$ be a stable set with $|P|\ge4$; it exists \hALPHA. Suppose $P\cap Z\ne\emptyset$.
Then $|P\cap Z|=1$ by (7d), $P\cap E_*=\emptyset$ by (7c), and $|P\cap(C\cup D_*)|\le2$ by Step~4, so $|P|\le3$, a
contradiction. So $P\cap Z=\emptyset$ and Step~6 gives $P=\{e_1,e_2,e_3,e_4\}$ with $e_i\in E_i$. As this holds for
every stable set with at least four elements, $\alpha(G)=4$, and all $E_i$ are non-empty. If $z\in Z$, then by (7c) $G$ contains
$\clawof{z}{e_1,e_2,e_3}$, a contradiction \hCLAW. So $Z=\emptyset$, and (II) holds.

\Step{8} \emph{If there is no $i$ with $E_i$ and $E_{i+1}$ both non-empty, then \textup{(I)} holds.} By Step~5 some
$E_j$ is non-empty. Then $E_{j-1}=E_{j+1}=\emptyset$, so exactly one of $E_1\cup E_3$, $E_2\cup E_4$ is non-empty. Let $P$ be a
stable set with $|P|\ge4$ \hALPHA. If $Z$ were empty, Step~6 would give that all $E_i$ are non-empty, which is false. So $Z\neq\emptyset$. As $G$ is
connected and $V\setminus Z\supseteq C\ne\emptyset$, there is an edge between $Z$ and $V\setminus Z$ \hCONN. It has no end in $C$ by definition of $Z$
and none in $D_*$ by Step~3; so it joins $Z$ to $E_*$. This is (I).

\Step{9} \emph{The last statements.} (I) and (II) exclude each other, and by Steps~7 and~8 one of them holds. In case (I) $Z\ne\emptyset$, so
$C$ is not dominating; in case (II) $Z=\emptyset$, so $C$ is dominating.
\end{proof}

We say that an induced $C_4$ is of \emph{type I} or \emph{type II} according to the alternative of
Lemma~\ref{B:lem:C4} that holds for it. So type I means non-dominating.

\begin{lemma}[forced closure]\label{B:lem:closure}
Let $G$ be a connected graph with no induced claw, no induced net and $\alpha(G)\ge4$. If $G$ has an induced $C_4$ which is
not dominating, then $G$ has a crossing homogeneous pair of cliques.
\end{lemma}
\begin{proof}
\Step{1} \emph{Start.} Let $c_1c_2c_3c_4$ be a non-dominating induced $C_4$. By Lemma~\ref{B:lem:C4} it is of type~I, so there are $z$ without neighbours in $\{c_1,\dots,c_4\}$ and $x\sim z$ with $x\in E_j$ for some $j$. Replacing
the sequence $c_1c_2c_3c_4$ by its cyclic shift $c_jc_{j+1}c_{j+2}c_{j+3}$, which is again an induced $C_4$ with the
same vertex set, we may assume $j=1$: $x$ is adjacent to $c_1,c_2$ and not to $c_3,c_4$. Put $A_0=\{c_1,c_2\}$, $B_0=\{c_3,c_4\}$.

\Step{2} \emph{Invariants.} Let $A,B$ be disjoint cliques. Two vertices $a,a'\in A$ are \emph{incomparable} if neither of
$N(a)\cap B$, $N(a')\cap B$ contains the other. Two vertices $b,b'\in B$ are \emph{incomparable} if neither of
$N(b)\cap A$, $N(b')\cap A$ contains the other. We consider pairs $(A,B)$ with $A_0\subseteq A$, $B_0\subseteq B$ and the following properties.
\begin{itemize}
\item[(J1)] $A$ and $B$ are disjoint cliques; $x,z\notin A\cup B$; $x$ is complete to $A$ and anticomplete to $B$; $z$
is anticomplete to $A\cup B$.
\item[(J2)] The graph on $A$ whose edges are the incomparable pairs is connected, and the graph on $B$ whose edges are
the incomparable pairs is connected.
\end{itemize}
The pair $(A_0,B_0)$ has these properties. For (J2) note $N(c_1)\cap B_0=\{c_4\}$, $N(c_2)\cap B_0=\{c_3\}$,
$N(c_3)\cap A_0=\{c_2\}$, $N(c_4)\cap A_0=\{c_1\}$.

\Step{3} \emph{Key fact.} Let $(A,B)$ satisfy (J1), let $a,a'\in A$, $b,b'\in B$ with $a\sim b$, $a'\sim b'$,
$a\nadj b'$, $a'\nadj b$. Then $C'=a\,a'\,b'\,b$ is an induced $C_4$. By (J1) $z$ has no neighbour in $C'$, so $C'$ is not dominating and is of type I
by Lemma~\ref{B:lem:C4}. By (J1) the neighbours of $x$ in $C'$ are exactly $a$ and $a'$. So, by the first
statement in (I), no vertex outside $C'$ has $\{a',b'\}$ or $\{a,b\}$ as its set of neighbours in $C'$. We claim:
\begin{quote}
$(\ast)$ if $u\notin C'$ is mixed on $\{a,a'\}$ or mixed on $\{b,b'\}$, then $u$ is adjacent to exactly three
vertices of $C'$, and $u\nadj z$.
\end{quote}
By Lemma~\ref{B:lem:C4} the set $N_{C'}(u)$ is empty, one of the four sides, or has at least three elements. It is not empty, not $\{a,a'\}$ and
not $\{b,b'\}$ because $u$ is mixed on one of these two sets, and it is not $\{a',b'\}$ or $\{a,b\}$ as just shown. So it has
at least three elements, and not four because $u$ is mixed. Lemma~\ref{B:lem:C4} says that there is no edge between a vertex with at least three neighbours in $C'$ and a vertex
with none, so $u\nadj z$ if $u\neq z$; and $u\ne z$ since $z$ has no neighbour in $C'$.

Moreover, if $b_1,b_2\in B$ are incomparable, there are $a_1\in N(b_1)\cap A\setminus N(b_2)$ and $a_2\in
N(b_2)\cap A\setminus N(b_1)$; then $a_1\sim b_1$, $a_2\sim b_2$, $a_1\nadj b_2$, $a_2\nadj b_1$. If
$a,a'\in A$ are incomparable, there are $b\in N(a)\cap B\setminus N(a')$ and $b'\in N(a')\cap B\setminus N(a)$; then
$a\sim b$, $a'\sim b'$, $a\nadj b'$, $a'\nadj b$. So in both cases the key fact applies.

\Step{4} \emph{Enlargement.} Suppose $(A,B)$ satisfies (J1) and (J2) and is not a homogeneous pair of cliques. Then
there is $u\notin A\cup B$ which is mixed on $A$ or mixed on $B$. By (J1) $u\ne x$ and $u\ne z$. We show that
$(A,B\cup\{u\})$ or $(A\cup\{u\},B)$ satisfies (J1) and (J2).

\emph{(4a) A consequence of $u$ being mixed on $B$.} Suppose $u$ is mixed on $B$. The graph of incomparable pairs on $B$ is connected and
both $B\cap N(u)$ and $B\setminus N(u)$ are non-empty, so there are incomparable $b_1,b_2\in B$ with $u\sim b_1$,
$u\nadj b_2$. Choose $a_1,a_2$ as in Step~3. By $(\ast)$ for $C'=a_1a_2b_2b_1$ we get $u\sim a_1$, $u\sim a_2$ and $u\nadj z$. If
$u\nadj x$, then $G$ contains $\clawof{a_2}{x,u,b_2}$: $a_2\sim x$ by (J1), $a_2\sim u$, $a_2\sim b_2$, $x\nadj b_2$ by (J1), and
$u\nadj b_2$ \hCLAW. So $u\sim x$.

\emph{(4b) Case: $u$ is mixed on $A$.} The graph of incomparable pairs on $A$ is connected and both $A\cap N(u)$ and
$A\setminus N(u)$ are non-empty, so there are incomparable $a,a'\in A$ with $u\sim a$, $u\nadj a'$. Choose $b,b'$ as in Step~3. By $(\ast)$, $u\sim b$, $u\sim b'$ and
$u\nadj z$. If $u\sim x$, then $G$ contains $\clawof{x}{z,u,a'}$: $x\sim z$, $x\sim a'$ by (J1), $z\nadj u$, $z\nadj a'$ by (J1), $u\nadj a'$
\hCLAW. So $u\nadj x$. By (4a), $u$ is not mixed on $B$; since $u\sim b$, $u$ is complete to $B$. Put $B^+=B\cup\{u\}$. Then
(J1) holds for $(A,B^+)$: $B^+$ is a clique disjoint from $A$, $u\ne x,z$, $x\nadj u$, $z\nadj u$. Also (J2) holds: if two vertices of $A$ are
incomparable with respect to $B$, they are incomparable with respect to $B^+$, because the vertices of $B$ witnessing the
incomparability are still there; so the graph on $A$ is still connected. For old vertices of $B$ the sets
$N(\cdot)\cap A$ are unchanged, so the graph on $B$ is unchanged and connected; and $u$ is incomparable to $b'$, because
$a\in N(u)\setminus N(b')$ and $a'\in N(b')\setminus N(u)$. So the graph on $B^+$ is connected.

\emph{(4c) Case: $u$ is not mixed on $A$.} Then $u$ is mixed on $B$. Let $b_1,b_2,a_1,a_2$ be as in (4a); then
$u\sim a_1$, $u\sim a_2$, $u\nadj z$, $u\sim x$. Since $u$ is not mixed on $A$ and $u\sim a_1$, $u$ is complete to $A$. Put $A^+=A\cup\{u\}$. Then (J1)
holds for $(A^+,B)$: $A^+$ is a clique disjoint from $B$, $u\ne x,z$, $x\sim u$, $z\nadj u$. Also (J2) holds: if two vertices of $B$ are incomparable
with respect to $A$, they are incomparable with respect to $A^+$, because the witnessing vertices of $A$ are still there; so
the graph on $B$ is still connected. For old vertices of $A$ the sets $N(\cdot)\cap B$ are unchanged; and $u$ is
incomparable to $a_2$, because $b_1\in N(u)\setminus N(a_2)$ and $b_2\in N(a_2)\setminus N(u)$. So the graph on $A^+$ is connected.

\Step{5} \emph{End.} Each enlargement adds a vertex to $A\cup B$, and $V$ is finite. So after finitely many enlargements,
starting from $(A_0,B_0)$, we reach a pair $(A,B)$ satisfying (J1) which is a homogeneous pair of cliques. Since $c_1,c_2\in A$, $c_4,c_3\in B$, $c_1\sim c_4$, $c_2\sim c_3$, $c_1\nadj c_3$ and
$c_2\nadj c_4$, the quadruple $(c_1,c_2,c_4,c_3)$ is a crossing of $(A,B)$.
\end{proof}

\section{Graphs in which every induced 4-cycle is dominating}
\label{B:sec:arcs}

The goal of this section is the following proposition. Its proof is divided into several lemmas which share the notation introduced on
the way.

\begin{proposition}\label{B:prop:arc}
Let $G$ be a connected graph with no induced claw, no induced net and $\alpha(G)\ge4$. If every induced $C_4$ of $G$ is
dominating, then $G$ is a proper circular arc graph.
\end{proposition}

\noindent\textbf{Standing assumptions of this section.} $G=(V,E)$ is a connected graph with no induced claw and no
induced net, $m:=\alpha(G)\ge4$, every induced $C_4$ of $G$ is dominating, and $S$ is a fixed stable set with $|S|=m$.

\begin{lemma}[two tools]\label{B:lem:tools}
\begin{enumerate}[label=\textup{(T\arabic*)}]
\item If $C$ is an induced $C_4$ of $G$, then $C\cap S=\emptyset$ and every vertex of $S$ has a neighbour in $C$.
\item If $h_1h_2h_3h_4h_5$ is an induced $C_5$ of $G$ with vertex set $H$, then every vertex of $V\setminus H$ has a neighbour in $H$.
\end{enumerate}
\end{lemma}
\begin{proof}
\Step{1} \emph{(T1).} $C$ is dominating \hDOM, so it is of type II by Lemma~\ref{B:lem:C4}. As
$|S|\ge4$ \hALPHA, $S=\{e_1,\dots,e_4\}$ with $e_i\in E_i$. The $e_i$ are outside $C$ and have neighbours in $C$.

\Step{2} \emph{(T2).} Suppose some vertex of $V\setminus H$ has no neighbour in $H$. As $G$ is connected, a shortest path from
such a vertex to $H$ has length at least $2$, and its last vertices before $H$ provide $z'\in V\setminus H$ without neighbours in $H$ and
$y\in V\setminus H$ with $z'\sim y$ such that $Y:=N(y)\cap H\ne\emptyset$ \hCONN. Indices of the $h_i$ are read modulo $5$.

If $h_i\in Y$ and $h_{i-1},h_{i+1}\notin Y$ for some $i$, then $G$ contains $\clawof{h_i}{y,h_{i-1},h_{i+1}}$ \hCLAW, a contradiction. So with each $h_i$ the set $Y$ contains $h_{i-1}$ or $h_{i+1}$. If $Y$ contains two non-adjacent vertices $h,h'$, then $G$ contains
$\clawof{y}{z',h,h'}$ \hCLAW, a contradiction. So $Y$ is a clique of the 5-cycle with at least two elements, and $Y=\{h_i,h_{i+1}\}$
for some $i$. Then $G$ contains $\netof{y,h_i,h_{i+1}}{z',h_{i-1},h_{i+2}}$: $h_{i-1}$ and $h_{i+2}$ are not in $Y$, $h_{i-1}\nadj h_{i+1}$,
$h_{i+2}\nadj h_i$, $h_{i-1}\nadj h_{i+2}$ because $(i+2)-(i-1)=3$, and $z'$ has no neighbour in $H$ \hNET. This is a contradiction.
\end{proof}

\noindent\textbf{Traces and classes.} For $v\in V$ let $\trS(v)=N[v]\cap S$. For $s\in S$ let
$V_s=\{v:\trS(v)=\{s\}\}$, and for distinct $s,t\in S$ let $W_{st}=W_{ts}=\{v:\trS(v)=\{s,t\}\}$. Since $S$ is stable, $\trS(s)=\{s\}$ and so $s\in V_s$; and vertices of $W_{st}$ are not in $S$.

\begin{lemma}\label{B:lem:classes}
\begin{enumerate}[label=\textup{(\alph*)}]
\item $1\le|\trS(v)|\le2$ for every $v\in V$. So $V$ is the disjoint union of the sets $V_s$ and $W_{st}$.
\item Every $V_s$ and every $W_{st}$ is a clique.
\item If $v\sim w$ and $\trS(v)\cap\trS(w)=\emptyset$, then $|\trS(v)|=|\trS(w)|=1$.
\end{enumerate}
\end{lemma}
\begin{proof}
\Step{1} \emph{(a).} If $\trS(v)=\emptyset$, then $S\cup\{v\}$ is a stable set with $m+1$ elements, contrary to $|S|=\alpha(G)$ \hMAX. If $|\trS(v)|\ge3$, then
$v\notin S$ and three elements of $\trS(v)$ are the leaves of an induced claw with centre $v$ \hCLAW.

\Step{2} \emph{(b) for $V_s$.} Let $v,v'\in V_s$ be distinct and non-adjacent. Every element of $V_s$ other than $s$ is adjacent to $s$, so $v,v'\neq s$. Then $(S\setminus\{s\})\cup\{v,v'\}$ is a stable set with $m+1$
elements, a contradiction \hMAX.

\Step{3} \emph{(b) for $W_{st}$.} Let $w,w'\in W_{st}$ be distinct and non-adjacent. Then $s\,w\,t\,w'$ is an induced $C_4$ which contains
$s\in S$, contrary to (T1).

\Step{4} \emph{(c).} Suppose $|\trS(w)|=2$, $\trS(w)=\{s,t\}$. Then $w\notin S$ and $w\sim s,t$. As $s,t\notin\trS(v)$, $v$ is different from
and not adjacent to $s$ and $t$. So $G$ contains $\clawof{w}{s,t,v}$, a contradiction \hCLAW. Hence $|\trS(w)|=1$. The hypothesis of (c) is symmetric in $v$ and $w$, so exchanging the names $v$ and $w$ gives $|\trS(v)|=1$.
\end{proof}

\noindent\textbf{The linking graph.} Let $L$ be the graph with vertex set $S$ in which distinct $s,t$ are joined (\emph{linked}) if $W_{st}\neq\emptyset$
or there is an edge of $G$ between $V_s$ and $V_t$.

\begin{lemma}\label{B:lem:linking}
$L$ is connected, and every vertex of $L$ has degree at most $2$. So $L$ is a path or a cycle on $m\geq4$ vertices.
\end{lemma}
\begin{proof}
\Step{1} \emph{$L$ is connected.} Suppose $S=S'\cup S''$ with $S',S''$ disjoint and non-empty and no $s'\in S'$ linked to an $s''\in S''$.
A vertex $v$ with $\trS(v)=\{s',s''\}$, $s'\in S'$, $s''\in S''$, does not exist, since it would link $s'$ and $s''$. So $V$ is the disjoint union of
$V'=\{v:\trS(v)\subseteq S'\}\supseteq S'$ and $V''=\{v:\trS(v)\subseteq S''\}\supseteq S''$. As $G$ is connected, there are $v'\in V'$, $v''\in V''$ with
$v'\sim v''$ \hCONN. Their traces are disjoint, so by Lemma~\ref{B:lem:classes}(a),(c) $v'\in V_{s'}$, $v''\in V_{s''}$ with $s'\in S'$,
$s''\in S''$, and these are linked, a contradiction.

\Step{2} \emph{If $v\in V_s$ and $t,t'\in S\setminus\{s\}$ are distinct, then $v$ does not have both a neighbour $q\in V_t$ and a neighbour $q'\in V_{t'}$.} Suppose it does.
Then $v\ne s$, because $s\notin\trS(q)$ gives $s\nadj q$. Also $q\ne t$ because $t\notin\trS(v)$, and $q'\neq t'$ because $t'\notin\trS(v)$. If $q\nadj q'$, then
$G$ contains $\clawof{v}{s,q,q'}$ \hCLAW. If $q\sim q'$, then $G$ contains $\netof{v,q,q'}{s,t,t'}$, because each of $v,q,q'$ is
adjacent to exactly one of $s,t,t'$ and $s,t,t'$ are pairwise non-adjacent \hNET. Both are contradictory.

\Step{3} \emph{Setting for the degree bound.} Suppose $s\in S$ is linked to three distinct $t_1,t_2,t_3\in S$. For $j=1,2,3$ choose
$p_j,q_j$ as follows. If $W_{st_j}\ne\emptyset$, let $p_j\in W_{st_j}$ and $q_j=t_j$ (\emph{first kind}). Otherwise let $p_j\in V_s$, $q_j\in V_{t_j}$
with $p_j\sim q_j$ (\emph{second kind}). In both kinds $\trS(q_j)=\{t_j\}$ and $p_j\sim q_j$. Also $p_j\ne s$: this is clear from the trace for the first kind, and for the second kind it follows
from $q_j\nadj s$. So $p_j\sim s$. For the second kind $q_j\ne t_j$, because $t_j\nadj p_j$. Since $\trS(q_j)=\{t_j\}$, $q_j\ne s$ and $q_j\nadj s$, and the vertices $q_1,q_2,q_3$ are
distinct. No $q_j$ equals a $p_k$, because $s\in\trS(p_k)$.

\Step{4} \emph{$p_1,p_2,p_3$ are distinct, and $p_k\nadj q_j$ for $j\ne k$.} Let $j\ne k$. Suppose $p_j=p_k$. The trace of $p_j$ is $\{s\}$ or $\{s,t_j\}$, the trace of $p_k$ is $\{s\}$ or $\{s,t_k\}$, and $t_j\ne t_k$; so the common trace is $\{s\}$,
$p_j$ and $p_k$ are both of the second kind, and $p_j\in V_s$ has the neighbours $q_j\in V_{t_j}$ and $q_k\in V_{t_k}$, contrary to Step~2. Suppose $p_k\sim q_j$. If $p_k$ is of the
first kind, then $\trS(p_k)=\{s,t_k\}$ and $\trS(q_j)=\{t_j\}$ are disjoint, contrary to Lemma~\ref{B:lem:classes}(c). If $p_k$ is of the second kind,
then $p_k\in V_s$ has the neighbours $q_j\in V_{t_j}$ and $q_k\in V_{t_k}$, contrary to Step~2.

\Step{5} \emph{$q_1,q_2,q_3$ are pairwise non-adjacent.} Let $j\neq k$ and suppose $q_j\sim q_k$. The trace of $q_k$ does not contain $t_j$, so
$q_j\ne t_j$, and $q_j$ is of the second kind; so $p_j\in V_s$, $p_j\nadj t_j$, and $q_j\sim t_j$. Then $G$ contains $\clawof{q_j}{t_j,p_j,q_k}$, since
$t_j\nadj q_k$ and $p_j\nadj q_k$ (Step~4) \hCLAW, a contradiction.

\Step{6} \emph{Contradiction.} By Steps 3--5: $s\sim p_1,p_2,p_3$; $s\nadj q_1,q_2,q_3$; $p_j\sim q_j$; $p_k\nadj q_j$ for $k\ne j$; and the $q_j$ are pairwise non-adjacent. Consider the number of
adjacent pairs among $p_1,p_2,p_3$.
\begin{itemize}
\item Three: $G$ contains $\netof{p_1,p_2,p_3}{q_1,q_2,q_3}$ \hNET.
\item Two: say $p_i\sim p_j$, $p_j\sim p_k$, $p_i\nadj p_k$ with $\{i,j,k\}=\{1,2,3\}$. Then $G$ contains $\clawof{p_j}{p_i,p_k,q_j}$ \hCLAW.
\item One: say $p_i\sim p_j$, $p_k\nadj p_i$, $p_k\nadj p_j$. Then $G$ contains $\netof{s,p_i,p_j}{p_k,q_i,q_j}$ \hNET.
\item None: $G$ contains $\clawof{s}{p_1,p_2,p_3}$ \hCLAW.
\end{itemize}
So every vertex of $L$ has degree at most $2$. A connected graph with at least three vertices and all degrees at most $2$ is a path or a cycle; here $L$ has $m\ge4$ vertices \hALPHA{} (only $m\ge3$ is needed).
\end{proof}

\noindent\textbf{Cyclic clique arrangement.} Number $S$ as $s_1,\dots,s_m$ along the path or cycle $L$ (by Lemma~\ref{B:lem:linking}), and read the indices modulo $m$. Then
\begin{equation}\label{B:eq:N}
\text{if $s_i$ and $s_j$ are linked, then } j\equiv i+1\text{ or }j\equiv i-1 \pmod m .
\end{equation}
Any numbering of $S$ by $\Z/m$ which satisfies \eqref{B:eq:N} is called \emph{admissible}. (If $L$ is a path, then $s_m$ and $s_1$ are not linked;
this is permitted.) If $s_1,\dots,s_m$ is admissible, then so is the \emph{reflected} numbering $s'_i=s_{-i}$, because \eqref{B:eq:N} is invariant under $i\mapsto-i$. For an admissible numbering write $V_i=V_{s_i}$ and $W_{i,i+1}=W_{s_is_{i+1}}$, and define for $c\in\Z/2m$
\[
K_{2i-1}=V_i,\qquad K_{2i}=W_{i,i+1}\qquad(i\in\Z/m).
\]
So the cyclic order of the classes is $V_1,W_{1,2},V_2,W_{2,3},\dots,V_m,W_{m,1}$. Since $m\ge4$, the pairs $\{i,i+1\}$ are pairwise distinct \hALPHA{} (only $m\ge3$ is needed). A non-empty $W_{st}$ links $s$ and
$t$. So by \eqref{B:eq:N} and Lemma~\ref{B:lem:classes}, $V$ is the disjoint union of the cliques $K_1,\dots,K_{2m}$, some of which may be empty.
If $v\in K_c$ and $w\in K_d$ are adjacent, then
\begin{equation}\label{B:eq:dist}
d-c\in\{-2,-1,0,1,2\}\pmod{2m}.
\end{equation}
Indeed, if the traces are disjoint, then $v\in V_i$, $w\in V_j$ by Lemma~\ref{B:lem:classes}(c), $s_i$ and $s_j$ are linked, $j=i\pm1$ and $d-c=\pm2$. If the traces
intersect, the possibilities are: both in $V_i$ ($d-c=0$); one in $V_i$ and the other in $W_{i,i+1}$ or $W_{i-1,i}$ ($d-c=\pm1$); one in $W_{i,i+1}$
and the other in $W_{i,i+1}$, $W_{i-1,i}$ or $W_{i+1,i+2}$ ($d-c\in\{0,\pm2\}$).

Since $2m\ge8$ \hALPHA{} (only $m\ge3$ is needed), the residues $-2,-1,0,1,2$ are distinct modulo $2m$. For $v\in K_c$ let
\[
\Nout(v)=N(v)\cap(K_{c+1}\cup K_{c+2}),\qquad \Nin(v)=N(v)\cap(K_{c-1}\cup K_{c-2}).
\]
These sets are disjoint, $N(v)\setminus K_c=\Nout(v)\cup\Nin(v)$, and $w\in\Nout(v)$ if and only if $v\in\Nin(w)$. Explicitly:
\begin{equation}\label{B:eq:outin}
\begin{aligned}
v\in V_i&:& \Nout(v)&\subseteq W_{i,i+1}\cup V_{i+1},& \Nin(v)&\subseteq W_{i-1,i}\cup V_{i-1};\\
v\in W_{i,i+1}&:& \Nout(v)&\subseteq V_{i+1}\cup W_{i+1,i+2},& \Nin(v)&\subseteq V_i\cup W_{i-1,i}.
\end{aligned}
\end{equation}
Passing to the reflected numbering replaces $V_i$ by $V_{-i}$, $W_{i,i+1}$ by $W_{-i-1,-i}$, and hence $K_c$ by $K_{-2-c}$. So it leaves the
set of classes unchanged, reverses their cyclic order and exchanges $\Nout(v)$ and $\Nin(v)$ for every $v$. All statements proved
below for an arbitrary admissible numbering may therefore be applied to the reflected one.

For $u,v$ in the same class define
\[
u\preceq v\quad:\Longleftrightarrow\quad \Nout(u)\subseteq\Nout(v)\ \text{ and }\ \Nin(v)\subseteq\Nin(u).
\]
This relation is reflexive and transitive.

\begin{lemma}\label{B:lem:compare}
If $u,v$ are in the same class, then $u\preceq v$ or $v\preceq u$.
\end{lemma}
\begin{proof}
Let $u\ne v$ be in the class $K_c$. Then $u\sim v$ by Lemma~\ref{B:lem:classes}(b).

\Step{1} \emph{There are no $w^+\in\Nout(v)$, $w^-\in\Nin(v)$ with $u\nadj w^+$ and $u\nadj w^-$.} Suppose there are. If $w^+\nadj w^-$, then
$G$ contains $\clawof{v}{u,w^+,w^-}$ \hCLAW, a contradiction. So $w^+\sim w^-$. Let $w^+\in K_{c+d}$, $w^-\in K_{c-d'}$ with $d,d'\in\{1,2\}$. By \eqref{B:eq:dist}, $d+d'$ is
congruent to one of $-2,\dots,2$ modulo $2m$, and $2\le d+d'\le4\le 2m-4$, so $d+d'=2$ \hALPHA. So $w^+\in K_{c+1}$ and $w^-\in K_{c-1}$.

\emph{Case $K_c=V_i$.} Then $w^+\in W_{i,i+1}$ and $w^-\in W_{i-1,i}$. The graph $G$ contains
\[\netof{v,w^+,w^-}{u,s_{i+1},s_{i-1}}:\]
the edges $v\sim w^+$, $v\sim w^-$, $w^+\sim w^-$,
$u\sim v$, $s_{i+1}\sim w^+$, $s_{i-1}\sim w^-$ are present; $u$ is adjacent to neither $w^+$ nor $w^-$; $u,v\in V_i$ are not adjacent to
$s_{i\pm1}$; $s_{i+1}\nadj w^-$ and $s_{i-1}\nadj w^+$ because $s_{i-1},s_i,s_{i+1}$ are distinct \hALPHA{} (only $m\ge3$ is needed); and $s_{i+1}\nadj s_{i-1}$ \hNET. This is a contradiction.

\emph{Case $K_c=W_{i,i+1}$.} Then $w^+\in V_{i+1}$, $w^-\in V_i$. We have $u\sim s_i$, $u\sim s_{i+1}$, so $w^-\ne s_i$ and $w^+\ne s_{i+1}$. Hence $s_i\sim w^-$, $w^-\sim w^+$, $w^+\sim s_{i+1}$,
$s_{i+1}\sim u$, $u\sim s_i$, while $s_i\nadj w^+$, $s_i\nadj s_{i+1}$, $w^-\nadj s_{i+1}$, $w^-\nadj u$, $w^+\nadj u$. So $s_i\,w^-\,w^+\,s_{i+1}\,u$ is an induced $C_5$. The traces of its vertices are contained in $\{s_i,s_{i+1}\}$, so
$s_{i+2}$ is not one of them \hALPHA{} (only $m\ge3$ is needed) and has no neighbour among them, contrary to (T2).

\Step{2} \emph{$\Nout(u)\subseteq\Nout(v)$ or $\Nout(v)\subseteq\Nout(u)$.} Suppose there are $w\in\Nout(v)\setminus\Nout(u)$ and
$w'\in\Nout(u)\setminus\Nout(v)$. As $w,w'\in K_{c+1}\cup K_{c+2}$, this means $w\nadj u$ and $w'\nadj v$. So $u\sim v$, $v\sim w$, $u\sim w'$, $u\nadj w$, $v\nadj w'$, and $w\ne w'$.

\emph{Case $w\sim w'$.} Then $C=u\,v\,w\,w'$ is an induced $C_4$. By \eqref{B:eq:outin} the traces of its vertices are contained in $\{s_i,s_{i+1}\}$ if
$K_c=V_i$, and in $\{s_i,s_{i+1},s_{i+2}\}$ if $K_c=W_{i,i+1}$. Since $m\ge4$, the elements $s_i,s_{i+1},s_{i+2},s_{i+3}$ are distinct \hALPHA. The trace of $s_{i+3}$ contains $s_{i+3}$, so $s_{i+3}$ is not a vertex of $C$; and a neighbour of $s_{i+3}$ has $s_{i+3}$ in its trace, so $s_{i+3}\in S$ has no neighbour in $C$, contrary to (T1).

\emph{Case $w\nadj w'$.} Since classes are cliques (by Lemma~\ref{B:lem:classes}(b)), $w$ and $w'$ are in different classes. The conditions on $(u,v,w,w')$ are unchanged under the relabelling $(u,v,w,w')\mapsto(v,u,w',w)$, so we may
assume $w\in K_{c+1}$ and $w'\in K_{c+2}$.

If $K_c=V_i$, then $w\in W_{i,i+1}$ and $w'\in V_{i+1}$. We have $w\sim s_{i+1}$ and $w\nadj w'$, so $w'\ne s_{i+1}$ and $w'\sim s_{i+1}$. So
$u\sim v$, $v\sim w$, $w\sim s_{i+1}$, $s_{i+1}\sim w'$, $w'\sim u$, while $u\nadj w$, $u\nadj s_{i+1}$, $v\nadj s_{i+1}$, $v\nadj w'$, $w\nadj w'$. The five vertices $u,v,w,s_{i+1},w'$ are distinct: $u\ne v$ are in $V_i$, $w$ is in $W_{i,i+1}$, and $w'\ne s_{i+1}$ are in $V_{i+1}$, and different classes are disjoint by Lemma~\ref{B:lem:classes}(a). So
$u\,v\,w\,s_{i+1}\,w'$ is an induced $C_5$. The traces of its vertices are contained in $\{s_i,s_{i+1}\}$, so $s_{i+2}$ is not one of them \hALPHA{} (only $m\ge3$ is needed) and has no neighbour among them, contrary to (T2).

If $K_c=W_{i,i+1}$, then $w\in V_{i+1}$ and $w'\in W_{i+1,i+2}$. We have $u\sim s_{i+1}$ and $u\nadj w$, so $w\neq s_{i+1}$ and $w\sim s_{i+1}$. The six vertices $s_{i+1},u,w',w,s_i,s_{i+2}$ are distinct: they lie in the classes $V_{i+1}$, $W_{i,i+1}$, $W_{i+1,i+2}$, $V_{i+1}$, $V_i$, $V_{i+2}$ respectively, different classes are disjoint by Lemma~\ref{B:lem:classes}(a), and $w\ne s_{i+1}$. Then $G$ contains
$\netof{s_{i+1},u,w'}{w,s_i,s_{i+2}}$: the edges $s_{i+1}\sim u$, $s_{i+1}\sim w'$, $u\sim w'$, $w\sim s_{i+1}$, $s_i\sim u$, $s_{i+2}\sim w'$ are present; $w\nadj u$, $w\nadj w'$, $w\nadj s_i$, $w\nadj s_{i+2}$; $s_i\nadj w'$ and $s_{i+2}\nadj u$ since $s_i,s_{i+1},s_{i+2}$ are distinct \hALPHA{} (only $m\ge3$ is needed); and
$s_i,s_{i+1},s_{i+2}$ are pairwise non-adjacent \hNET. This is a contradiction.

\Step{3} \emph{$\Nin(u)\subseteq\Nin(v)$ or $\Nin(v)\subseteq\Nin(u)$.} This is Step~2 for the reflected numbering, in which $u$ and $v$ are still in the same class and in which
$\Nin$ takes the role of $\Nout$.

\Step{4} \emph{Conclusion.} Suppose neither $u\preceq v$ nor $v\preceq u$. From $u\not\preceq v$ we have (1) $\Nout(u)\not\subseteq\Nout(v)$ or (2) $\Nin(v)\not\subseteq\Nin(u)$.
From $v\not\preceq u$ we have ($1'$) $\Nout(v)\not\subseteq\Nout(u)$ or ($2'$) $\Nin(u)\not\subseteq\Nin(v)$. The combination (1),($1'$) contradicts Step~2, and (2),($2'$) contradicts Step~3. If (1) and ($2'$)
hold, there are $w^+\in\Nout(u)\setminus\Nout(v)$ and $w^-\in\Nin(u)\setminus\Nin(v)$. Then $w^+,w^-\nadj v$, contrary to Step~1 with $u$ and $v$ exchanged. If (2)
and ($1'$) hold, there are $w^+\in\Nout(v)\setminus\Nout(u)$ and $w^-\in\Nin(v)\setminus\Nin(u)$. Then $w^+,w^-\nadj u$, contrary to Step~1.
\end{proof}

\noindent\textbf{The cyclic order.} By Lemma~\ref{B:lem:compare} the relation $\preceq$ is a total preorder on each class. So each class can be listed in such a way that $u\preceq v$ whenever $u$ is listed before $v$; fix such a list (the order of vertices with $u\preceq v\preceq u$ is chosen arbitrarily). Concatenate the lists of
$K_1,K_2,\dots,K_{2m}$ to a list $v_1,\dots,v_n$ of $V$, $n=|V|$. Extend it to all $i\in\Z$ by $v_{i+n}=v_i$. For $1\le i\le n$ let $\gamma(i)\in\{1,\dots,2m\}$ be the index with $v_i\in K_{\gamma(i)}$, and extend
this to $\Z$ by $\gamma(i+n)=\gamma(i)+2m$. Then $\gamma:\Z\to\Z$ is non-decreasing, and $v_i\in K_{\gamma(i)}$ for all $i$, where the index of $K$ is read modulo $2m$. If $i<j$ and $\gamma(i)=\gamma(j)$, then $i$ and $j$ lie in the same
block of $n$ consecutive integers $kn+1,\dots,kn+n$, so by Lemma~\ref{B:lem:classes}(b)
\begin{equation}\label{B:eq:order}
i<j,\ \gamma(i)=\gamma(j)\ \Longrightarrow\ v_i\ne v_j,\ v_i\sim v_j,\ v_i\preceq v_j .
\end{equation}

For integers $i<j$ write $i\to j$ if $\gamma(j)-\gamma(i)\le2$ and $v_i\sim v_j$. Note that $i\to j$ implies $j<i+n$, because $j\ge i+n$ would give $\gamma(j)\ge\gamma(i)+2m\geq \gamma(i)+8$ \hALPHA{} (only $m\ge2$ is needed). Also $i\to j$ if and only if $i+n\to j+n$. If $i<j$ and
$\gamma(j)-\gamma(i)\in\{1,2\}$, then $i\to j$ is equivalent to $v_j\in\Nout(v_i)$ and to $v_i\in\Nin(v_j)$.

\begin{lemma}\label{B:lem:edges}
Let $v,w\in V$ be distinct. Then $v\sim w$ if and only if there are integers $i<j$ with $i\to j$ and $\{v_i,v_j\}=\{v,w\}$.
\end{lemma}
\begin{proof}
\Step{1} ``If'' holds by definition of $\to$.

\Step{2} ``Only if'': let $v\sim w$. If $v,w$ are in the same class, then $v=v_i$, $w=v_j$ with $1\le i,j\le n$ and $\gamma(i)=\gamma(j)$, and $i\to j$ or $j\to i$ according to whether $i<j$ or $j<i$. Otherwise, by
\eqref{B:eq:dist}, one of $w\in\Nout(v)$, $v\in\Nout(w)$ holds. Let $\{v,w\}=\{y,y'\}$ with $y'\in\Nout(y)$. Choose $i$ with $v_i=y$. There is an integer $j$ with $v_j=y'$ and
$\gamma(j)-\gamma(i)\in\{1,2\}$, because $\gamma$ takes on the set $\{j:v_j=y'\}$ exactly the values in one residue class modulo $2m$, and by $y'\in\Nout(y)$ this class contains $\gamma(i)+1$ or $\gamma(i)+2$. Since $\gamma$ is non-decreasing, $j>i$. So $i\to j$.
\end{proof}

\begin{lemma}\label{B:lem:interval}
If $i<t<j$ and $i\to j$, then $i\to t$ and $t\to j$.
\end{lemma}
\begin{proof}
We have $\gamma(i)\le\gamma(t)\le\gamma(j)\le\gamma(i)+2$, so it remains to show $v_i\sim v_t$ and $v_t\sim v_j$.

\Step{1} \emph{Case $\gamma(t)=\gamma(i)$.} By \eqref{B:eq:order} $v_i\sim v_t$ and $v_i\preceq v_t$. If $\gamma(j)=\gamma(i)$, then $\gamma(t)=\gamma(j)$ and $v_t\sim v_j$ by \eqref{B:eq:order}. Otherwise $v_j\in\Nout(v_i)\subseteq\Nout(v_t)$, so $v_t\sim v_j$.

\Step{2} \emph{Case $\gamma(i)<\gamma(t)=\gamma(j)$.} By \eqref{B:eq:order} $v_t\sim v_j$ and $v_t\preceq v_j$. So $v_i\in\Nin(v_j)\subseteq\Nin(v_t)$, and $v_i\sim v_t$.

\Step{3} \emph{Case $\gamma(i)<\gamma(t)<\gamma(j)$.} Then $\gamma(t)=\gamma(i)+1$ and $\gamma(j)=\gamma(i)+2$. Write $v=v_i$, $w=v_t$ and $y=v_j$. We know $v\sim y$ and must show $v\sim w$ and $w\sim y$.

\emph{(3a) $v\in V_a$, $w\in W_{a,a+1}$, $y\in V_{a+1}$ for some $a\in\Z/m$.} Here $v\ne s_a$, since $s_a\notin\trS(y)$, and $y\neq s_{a+1}$, since $s_{a+1}\notin\trS(v)$. So $v\sim s_a$, $y\sim s_{a+1}$, $v\nadj s_{a+1}$, $y\nadj s_a$, and $w\sim s_a,s_{a+1}$.

Suppose $v\nadj w$. If $w\sim y$, then $s_a\sim v\sim y\sim w\sim s_a$, $s_a\nadj y$, $v\nadj w$, so $s_a\,v\,y\,w$ is an induced $C_4$ containing $s_a\in S$, contrary to (T1). If $w\nadj y$, then
$s_a\sim v\sim y\sim s_{a+1}\sim w\sim s_a$ and $s_a\nadj y$, $s_a\nadj s_{a+1}$, $v\nadj s_{a+1}$, $v\nadj w$, $y\nadj w$, so $s_a\,v\,y\,s_{a+1}\,w$ is an induced $C_5$. The traces of its vertices are contained in $\{s_a,s_{a+1}\}$, so $s_{a+2}$ is not one of them \hALPHA{} (only $m\ge3$ is needed) and has no neighbour among them,
contrary to (T2). So $v\sim w$.

Suppose $w\nadj y$. Then $s_{a+1}\sim y\sim v\sim w\sim s_{a+1}$, $s_{a+1}\nadj v$, $y\nadj w$, so $s_{a+1}\,y\,v\,w$ is an induced $C_4$ containing $s_{a+1}\in S$, contrary to (T1). So $w\sim y$.

\emph{(3b) $v\in W_{a,a+1}$, $w\in V_{a+1}$, $y\in W_{a+1,a+2}$ for some $a\in\Z/m$.} The elements $s_a,s_{a+1},s_{a+2}$ are distinct \hALPHA{} (only $m\ge3$ is needed).

Suppose $v\nadj w$. If $w\sim y$, then $G$ contains $\clawof{y}{w,v,s_{a+2}}$, because $y\sim w$, $y\sim v$, $y\sim s_{a+2}$, $w\nadj v$, $w\nadj s_{a+2}$, $v\nadj s_{a+2}$ \hCLAW. If $w\nadj y$, then, since $v\sim s_{a+1}$ and $v\nadj w$, $w\neq s_{a+1}$ and $w\sim s_{a+1}$, and $G$ contains
$\netof{s_{a+1},v,y}{w,s_a,s_{a+2}}$: the edges $s_{a+1}\sim v$, $s_{a+1}\sim y$, $v\sim y$, $w\sim s_{a+1}$, $s_a\sim v$, $s_{a+2}\sim y$ are present; $w\nadj v$, $w\nadj y$, $w\nadj s_a$, $w\nadj s_{a+2}$, $s_a\nadj y$, $s_{a+2}\nadj v$; and $s_a,s_{a+1},s_{a+2}$ are pairwise non-adjacent \hNET. Both are contradictory. So $v\sim w$.

Suppose $w\nadj y$. Then $G$ contains $\clawof{v}{w,y,s_a}$, because $v\sim w$, $v\sim y$, $v\sim s_a$, $w\nadj y$, $w\nadj s_a$, $y\nadj s_a$ \hCLAW, a contradiction. So $w\sim y$.

Since the classes with odd index are the $V_a$ and those with even index are the $W_{a,a+1}$, (3a) and (3b) cover all cases.
\end{proof}

\begin{proof}[Proof of Proposition~\ref{B:prop:arc}]
\Step{1} \emph{The reach function.} For $i\in\Z$ let $R(i)=\max(\{i\}\cup\{j>i:\ i\to j\})$. Then
\begin{enumerate}[label=\textup{(R\arabic*)}]
\item $i\le R(i)\le i+n-1$ and $R(i+n)=R(i)+n$;
\item for integers $i<j$: $i\to j$ if and only if $j\le R(i)$;
\item $R(i)\le R(i+1)$.
\end{enumerate}
(R1) holds because $i\to j$ implies $j<i+n$, and $i\to j$ is equivalent to $i+n\to j+n$. In (R2), ``only if'' holds by definition; if $i<j\le R(i)$, then $i\to R(i)$, and Lemma~\ref{B:lem:interval} gives $i\to j$ (if $j=R(i)$ there is nothing to show). For (R3): if $R(i)\le i+1$, then $R(i)\le i+1\le R(i+1)$. If
$R(i)>i+1$, then $i<i+1<R(i)$ and $i\to R(i)$, so $i+1\to R(i)$ by Lemma~\ref{B:lem:interval} and $R(i+1)\ge R(i)$.

\Step{2} \emph{Strictly increasing right ends.} For $i\in\Z$ the set $\{i'\in\Z:R(i')=R(i)\}$ consists of consecutive integers by (R3), and it has at most $n$ elements, because $R(i'+n)=R(i')+n\neq R(i')$. Let $f(i)$ be its smallest element, and put
\[
\varepsilon_i=\frac{i-f(i)}{n+1},\qquad g(i)=R(i)+\varepsilon_i .
\]
Then $0\le i-f(i)\le n-1$, so $0\le\varepsilon_i<1$. We have $f(i+n)=f(i)+n$, so $\varepsilon_{i+n}=\varepsilon_i$ and $g(i+n)=g(i)+n$. Moreover $g(i)<g(i+1)$: if $R(i+1)=R(i)$, then $f(i+1)=f(i)$ and $\varepsilon_{i+1}>\varepsilon_i$; if $R(i+1)\neq R(i)$, then $R(i+1)\ge R(i)+1$ and
$g(i+1)\ge R(i)+1>g(i)$. Finally $i\le R(i)\le g(i)<R(i)+1\le i+n$.

\Step{3} \emph{The arcs.} For $v=v_i$ with $1\le i\le n$ let $s(v)=i/n$ and $l(v)=(g(i)-i)/n$. By Step~2, $0\le l(v)<1$. Let $I_v=\Arc(s(v),l(v))$. For $i\in\Z$ let $J_i=[i,g(i)]\subseteq\R$. Let $\pi:\R\to\R/\Z$ be the map $\pi(x)=x/n \bmod 1$. By $J_{i+n}=J_i+n$ we have
$I_{v_i}=\pi(J_i)$ for all $i\in\Z$, and
\begin{equation}\label{B:eq:lift}
\pi^{-1}(I_{v_i})=\bigcup_{k\in\Z}J_{i+kn},
\end{equation}
where the intervals on the right are closed and pairwise disjoint and any two consecutive ones are separated by a gap of positive length, because $g(i)<i+n$.

\Step{4} \emph{Condition \textup{(i)}: no arc is contained in another.} Let $v,w\in V$ be distinct and suppose $I_w\subseteq I_v$. Let $v=v_i$, $w=v_j$. The interval $J_j$ is connected and contained in $\pi^{-1}(I_v)$, so by \eqref{B:eq:lift} it is contained in $J_{i+kn}$ for
some $k\in\Z$. Replacing $i$ by $i+kn$ we may assume $[j,g(j)]\subseteq[i,g(i)]$. So $i\le j$, and $i\ne j$ since $v\ne w$. So $i<j$ and $g(i)<g(j)$ by Step~2, a contradiction. This argument applies to all ordered pairs of distinct vertices, including pairs with $N[v]=N[w]$.

\Step{5} \emph{Condition \textup{(ii)}: adjacency.} Let $v,w\in V$ be distinct. By \eqref{B:eq:lift}, $I_v$ and $I_w$ meet if and only if there are $i,j\in\Z$ with $v_i=v$, $v_j=w$ and $J_i\cap J_j\ne\emptyset$. Here $i\neq j$. If $i<j$, then $[i,g(i)]$ and $[j,g(j)]$ meet if and only if $j\le g(i)$; since $j$ is an integer and
$R(i)\le g(i)<R(i)+1$, this holds if and only if $j\le R(i)$, that is, if and only if $i\to j$ by (R2). If $j<i$, then exchanging the names of $i$ and $j$ in the previous sentence shows that the intervals meet if and only if $j\to i$. So $I_v$ and $I_w$ meet if and only if there are integers $i<j$ with $i\to j$ and $\{v_i,v_j\}=\{v,w\}$. By
Lemma~\ref{B:lem:edges} this holds if and only if $v\sim w$.

So $s,l$ satisfy (i) and (ii), and $G$ is a proper circular arc graph.
\end{proof}

\section{The structure theorem, the reduction, and the proof of Theorem B}
\label{B:sec:reduction}

\begin{theorem}[structure theorem]\label{B:thm:structure}
Let $G$ be a connected graph with no induced claw, no induced net and $\alpha(G)\ge4$. The following are equivalent:
\begin{enumerate}[label=\textup{(\alph*)}]
\item $G$ is a proper circular arc graph;
\item $G$ has no crossing homogeneous pair of cliques;
\item every induced $C_4$ of $G$ is dominating.
\end{enumerate}
\end{theorem}

Only the implication (b)$\Rightarrow$(a) is used in the proof of Theorem~\ref{B:thm:B}. It is the combination of (b)$\Rightarrow$(c) and (c)$\Rightarrow$(a). The implications (a)$\Rightarrow$(c)$\Rightarrow$(b) are proved for completeness.

\begin{proof}
\Step{1} \emph{\textup{(b)}$\Rightarrow$\textup{(c)}.} If (c) fails, $G$ has a non-dominating induced $C_4$, and Lemma~\ref{B:lem:closure} gives a crossing homogeneous pair of cliques, so (b) fails.

\Step{2} \emph{\textup{(c)}$\Rightarrow$\textup{(a)}.} This is Proposition~\ref{B:prop:arc}.

\Step{3} \emph{\textup{(a)}$\Rightarrow$\textup{(c)}} (no other hypothesis is used). Let $G$ be PCA with arcs $I_v$, let $C=c_1c_2c_3c_4$ be an induced $C_4$, and suppose that some $z\notin C$ has no neighbour in $C$. Then $I_z$ is disjoint from $I_{c_1},\dots,I_{c_4}$. Choose a point $x\in I_z$ and a representative
$\tilde x\in\R$ of $x$. The arcs $I_{c_i}$ do not contain $x$, so each $I_{c_i}$ is the image of a closed interval $[l_i,r_i]\subset(\tilde x,\tilde x+1)$, and since $(\tilde x,\tilde x+1)$ is mapped injectively to $\R/\Z$, $I_{c_i}$ meets $I_{c_j}$ if and only if $[l_i,r_i]$ meets $[l_j,r_j]$. Let $i$ be such that $r_i$ is minimal among $r_1,\dots,r_4$. For $j=i-1$ and
$j=i+1$ the intervals $[l_j,r_j]$ and $[l_i,r_i]$ meet, so $l_j\le r_i\le r_j$, that is, $r_i\in[l_j,r_j]$. So $I_{c_{i-1}}$ and $I_{c_{i+1}}$ meet, contrary to $c_{i-1}\nadj c_{i+1}$.

\Step{4} \emph{\textup{(c)}$\Rightarrow$\textup{(b)}.} Suppose (c) holds and $(A,B)$ is a homogeneous pair of cliques with a crossing $(a_1,a_2,b_1,b_2)$. Then $c_1c_2c_3c_4=a_1a_2b_2b_1$ is an induced $C_4$. It is dominating by (c), so it is of type II by Lemma~\ref{B:lem:C4}, and there is
a vertex $e\in E_2$: $e\notin\{a_1,a_2,b_1,b_2\}$, $e\sim a_2$, $e\sim b_2$, $e\nadj a_1$, $e\nadj b_1$. Since $A$ is a clique and $e\nadj a_1$, $e\notin A$. Since $B$ is a clique and $e\nadj b_1$, $e\notin B$. So $e\in V\setminus(A\cup B)$ is mixed on $A$, contrary to homogeneity.
\end{proof}

\begin{lemma}[reduction of a crossing homogeneous pair]\label{B:lem:reduction}
Let $G=(V,E)$ be a graph and let $(A,B)$ be a homogeneous pair of cliques of $G$ with a crossing $(a_1,a_2,b_1,b_2)$. Put $U=V\setminus(A\cup B)$ and
\[
G'=G\big[U\cup\{a_1,a_2,b_1\}\big],\qquad G''=G\big[U\cup\{b_1,b_2,a_1\}\big].
\]
\begin{enumerate}[label=\textup{(\alph*)}]
\item $|V(G')|<|V(G)|$ and $|V(G'')|<|V(G)|$.
\item $G'$ and $G''$ are induced subgraphs of $G$. So if $G$ has no induced claw and no induced net, then neither do $G'$ and $G''$.
\item $\alpha(G')=\alpha(G'')=\alpha(G)$.
\item If $G$ is connected, then $G'$ and $G''$ are connected.
\item Let $\mu$ be a multiplicity vector on $V$, $p=\sum_{a\in A}\mu(a)$, $q=\sum_{b\in B}\mu(b)$. If $p\le q$, then $X_{\blow G\mu}$ is a convex combination, with positive rational weights, of functions $X_{\blow{(G')}{\nu}}$ with multiplicity vectors $\nu$ on $V(G')$. If $p>q$, then $X_{\blow G\mu}$ is a
convex combination, with positive rational weights, of functions $X_{\blow{(G'')}{\nu}}$ with multiplicity vectors $\nu$ on $V(G'')$.
\end{enumerate}
\end{lemma}
\begin{proof}
\Step{1} \emph{Exchange of $A$ and $B$.} The map of names $(A,B,a_1,a_2,b_1,b_2)\mapsto(B,A,b_1,b_2,a_1,a_2)$ preserves the hypotheses: $(B,A)$ is a homogeneous pair of cliques, and $(b_1,b_2,a_1,a_2)$ is a crossing of it. Under this change of names $G'$ becomes $G''$. So for (a)--(d) it suffices to
prove the statements on $G'$, and for (e) it suffices to prove the first sentence for all $\mu$ with $p\le q$: if $p>q$, then after the exchange the first sentence applies.

\Step{2} \emph{(a).} $a_1\neq a_2$ and $b_1\ne b_2$, so $|A|+|B|\ge4$, whereas $V(G')\setminus U$ has $3$ elements.

\Step{3} \emph{(b).} By definition $G'$ is an induced subgraph of $G$, and an induced subgraph of $G'$ is an induced subgraph of $G$.

\Step{4} \emph{(c).} $\alpha(G')\le\alpha(G)$ because $G'$ is an induced subgraph. Conversely let $P$ be a stable set of $G$ with $|P|=\alpha(G)$ and let $Q=P\cap U$. Since $A$ and $B$ are cliques, $|P\cap A|\le1$ and $|P\cap B|\le1$. We define a stable set $P'$ of $G'$ with $|P'|=|P|$. Note that, by homogeneity, a vertex of $U$ which is
not adjacent to some vertex of $A$ is anticomplete to $A$, and a vertex of $U$ which is not adjacent to some vertex of $B$ is anticomplete to $B$.
\begin{itemize}
\item If $P\cap A=P\cap B=\emptyset$, let $P'=P$.
\item If $P\cap A\ne\emptyset$ and $P\cap B=\emptyset$, let $P'=Q\cup\{a_1\}$; it is stable because $Q$ is anticomplete to $A$.
\item If $P\cap A=\emptyset$ and $P\cap B\ne\emptyset$, let $P'=Q\cup\{b_1\}$; it is stable because $Q$ is anticomplete to $B$.
\item If $P\cap A\ne\emptyset$ and $P\cap B\neq\emptyset$, let $P'=Q\cup\{a_2,b_1\}$; it is stable because $Q$ is anticomplete to $A$ and to $B$ and $a_2\nadj b_1$.
\end{itemize}

\Step{5} \emph{(d).} Let $G$ be connected \hCONN. Define $\theta:V\to V(G')$ by $\theta(u)=u$ for $u\in U$, $\theta(a)=a_1$ for $a\in A$, $\theta(b)=b_1$ for $b\in B$. We check that $v\sim w$ in $G$ implies $\theta(v)=\theta(w)$ or $\theta(v)\sim\theta(w)$. If $v,w\in U$, then $\theta(v)=v\sim w=\theta(w)$. If $v,w\in A$, then $\theta(v)=\theta(w)=a_1$. If $v,w\in B$, then $\theta(v)=\theta(w)=b_1$. If $v\in A$ and $w\in B$, then $\theta(v)=a_1\sim b_1=\theta(w)$.
If $v\in U$ and $w\in A$, then $v$ is complete to $A$ by homogeneity, so $v\sim a_1$. If $v\in U$ and $w\in B$, then $v$ is complete to $B$, so $v\sim b_1$. The remaining cases arise by exchanging the names $v$ and $w$. Now let $x,y\in U\cup\{a_1,b_1\}=\theta(V)$; then $\theta(x)=x$ and $\theta(y)=y$. Since $G$ is connected, there is a walk $x=v_0,v_1,\dots,v_r=y$ in $G$. Any two consecutive terms of the sequence $\theta(v_0),\theta(v_1),\dots,\theta(v_r)$ are equal or adjacent in $G$, by what was just checked. All its terms are vertices of $G'$, and $G'$ is an induced subgraph of $G$, so consecutive terms which are adjacent in $G$ are adjacent in $G'$. The sequence itself need not be a walk, because consecutive terms may be equal (for example, the edge $a_2a_1$ of $G$ is mapped to the pair $(a_1,a_1)$). Deleting every term that is equal to its predecessor leaves a walk in $G'$ from $x$ to $y$. So any two vertices of $U\cup\{a_1,b_1\}$ are joined by a walk in $G'$. The only other vertex of $G'$ is $a_2$, and $a_2\sim a_1$. So $G'$ is connected.

\Step{6} \emph{(e): the blown-up pair.} Let $p\le q$ and $J=\blow G\mu$. Let $\tilde A=\{(a,i)\in V(J):a\in A\}$ and $\tilde B=\{(b,i)\in V(J):b\in B\}$. These are disjoint cliques of $J$ with $|\tilde A|=p$ and $|\tilde B|=q$. A vertex $(u,i)$ of $J$ outside $\tilde A\cup\tilde B$ has $u\in U$. If $u$ is complete to $A$ in $G$, then $(u,i)$ is complete to $\tilde A$, and if $u$ is anticomplete to
$A$, then $(u,i)$ is anticomplete to $\tilde A$; the same two statements hold with $A,\tilde A$ replaced by $B,\tilde B$. So $(\tilde A,\tilde B)$ is a homogeneous pair of cliques of $J$; one or both of its members may be empty. Theorem~\ref{B:thm:avg} gives $X_J=\sum_{k=0}^pw_kX_{J_k}$ with rational $w_k\ge0$ of sum $1$, where $J_k$ is the graph on $V(J)$ in which $k$ vertices of $\tilde A$ are anticomplete to $\tilde B$, the other $p-k$ vertices of
$\tilde A$ are complete to $\tilde B$, and all other adjacencies are as in $J$. This is the place where $p\le q$, that is, the choice of the smaller blown-up side as the side to be split, is used.

\Step{7} \emph{(e): the graphs $J_k$ are blow-ups of $G'$.} Let $\nu_k$ be the multiplicity vector on $V(G')$ with $\nu_k(u)=\mu(u)$ for $u\in U$, $\nu_k(a_1)=p-k$, $\nu_k(a_2)=k$, $\nu_k(b_1)=q$. We claim $J_k\cong\blow{(G')}{\nu_k}$. Map $(u,i)$ to $(u,i)$ for $u\in U$; map the $p-k$ vertices of $\tilde A$ which are complete to $\tilde B$ in $J_k$ bijectively to the copies of $a_1$, the other
$k$ vertices of $\tilde A$ bijectively to the copies of $a_2$, and $\tilde B$ bijectively to the copies of $b_1$. We compare adjacencies.
\begin{itemize}
\item Two vertices outside $\tilde A\cup\tilde B$: they and their adjacency are the same in $J$, $J_k$ and $\blow{(G')}{\nu_k}$.
\item Two vertices of $\tilde A$ are adjacent in $J_k$; their images are copies of $a_1$ or $a_2$ and are adjacent because $a_1\sim a_2$. Two vertices of $\tilde B$ are adjacent in $J_k$; their images are copies of $b_1$ and are adjacent.
\item A vertex of $\tilde A$ and a vertex of $\tilde B$ are adjacent in $J_k$ if and only if the first is mapped to a copy of $a_1$, and $a_1\sim b_1$, $a_2\nadj b_1$.
\item $(u,i)$ with $u\in U$ and a vertex $(a,i')$ of $\tilde A$ are adjacent in $J_k$ if and only if $u\sim a$ in $G$; by homogeneity this holds if and only if $u$ is complete to $A$, if and only if $u\sim a_1$, if and only if $u\sim a_2$.
\item $(u,i)$ with $u\in U$ and a vertex $(b,i')$ of $\tilde B$ are adjacent in $J_k$ if and only if $u\sim b$ in $G$; by homogeneity this holds if and only if $u\sim b_1$.
\end{itemize}
So $X_{\blow G\mu}=\sum_kw_kX_{\blow{(G')}{\nu_k}}$; omit the terms with $w_k=0$.
\end{proof}

\begin{remark}\label{B:rem:twobases}
Which of $G'$ and $G''$ occurs depends on $\mu$. This is why Theorem~\ref{B:thm:B} is proved by induction on the number of vertices of the base graph, for all multiplicity vectors at once. The number of vertices of the blow-up itself does not decrease: $\sum_v\nu_k(v)=\sum_v\mu(v)$.
\end{remark}

\begin{proof}[Proof of Theorem~\ref{B:thm:B}]
Let $\mathcal C$ be the class of connected graphs with no induced claw, no induced net and independence number at least $4$. For $N\ge1$ let $\mathcal P(N)$ be the statement:
\begin{quote}
for every $G\in\mathcal C$ with $|V(G)|=N$ and \emph{every} multiplicity vector $\mu$ on $V(G)$, the graph $\blow G\mu$ is $e$-positive.
\end{quote}
We prove $\mathcal P(N)$ for all $N$ by strong induction on $N$. Let $G\in\mathcal C$ with $|V(G)|=N$, let $\mu$ be a multiplicity vector on $V(G)$, and assume $\mathcal P(N')$ for all $N'<N$. No separate base case is needed, since Case~1 below does not use the induction hypothesis and Case~2 exhibits smaller members of $\mathcal C$; in particular, for a member of $\mathcal C$ with the smallest possible number of vertices only Case~1 occurs.

\Step{1} \emph{Case 1: $G$ is a proper circular arc graph.} By Lemma~\ref{B:lem:pca-blow}, $\blow G\mu$ is a proper circular arc graph (possibly disconnected, possibly with no vertices). By the external theorem \EXT{V} it is $e$-positive.

\Step{2} \emph{Case 2: $G$ is not a proper circular arc graph.} By Theorem~\ref{B:thm:structure}, (b)$\Rightarrow$(a), $G$ has a homogeneous pair of cliques $(A,B)$ with a crossing $(a_1,a_2,b_1,b_2)$. Let $G',G''$ be as in Lemma~\ref{B:lem:reduction}. By parts (a)--(d) of that lemma, $G'$ and $G''$ are in $\mathcal C$
and have fewer than $N$ vertices. Let $H=G'$ if $\sum_{a\in A}\mu(a)\le\sum_{b\in B}\mu(b)$, and $H=G''$ otherwise. By part (e),
\[
X_{\blow G\mu}=\sum_kw_k\,X_{\blow H{\nu_k}}\qquad\text{with rational }w_k>0,\quad\sum_kw_k=1,
\]
and multiplicity vectors $\nu_k$ on $V(H)$. By the induction hypothesis $\mathcal P(|V(H)|)$ each $\blow H{\nu_k}$ is $e$-positive. The coefficients with respect to the basis $(e_\lambda)$ are linear \EXT{Sym}, so $c_\lambda(\blow G\mu)=\sum_kw_k\,c_\lambda(\blow H{\nu_k})\ge0$ for every $\lambda$.

This proves $\mathcal P(N)$. The last statement of the theorem is the case $\mu\equiv1$, where $\blow G\mu\cong G$.
\end{proof}

\section{The role of the hypotheses in Part~B}
\label{B:sec:hyp}

For each hypothesis we give a graph which satisfies the other three and for which the implication (b)$\Rightarrow$(a) of Theorem~\ref{B:thm:structure} fails. Each of these graphs has no induced $C_4$. So in each of them (c) holds trivially, and (b) holds as well, because a crossing yields an induced $C_4$. It then only has to be shown that the graph is not PCA.
We use the following remark on arcs, valid for arcs $I,J$ of a PCA representation belonging to distinct vertices.
\begin{equation}\label{B:eq:end}
\text{If $I$ and $J$ meet, then $J$ contains an end point of $I$.}
\end{equation}
Indeed $J\not\subseteq I$ and $J\cap I\ne\emptyset$, so the connected set $J$ contains points of $I$ and points outside $I$, and hence a boundary point of $I$.

\begin{example}[claw-freeness cannot be omitted]\label{B:ex:claw}
Let $G=K_{1,4}$. It is connected, has no triangle and hence no induced net, $\alpha(G)=4$, and it has no cycle. It is not PCA: if $I$ is the arc of the centre and $J_1,J_2,J_3$ are the arcs of three leaves, then by \eqref{B:eq:end} each $J_k$ contains one of the at most two end points of $I$, so two of the $J_k$ meet, a contradiction.
The conclusion of Theorem~\ref{B:thm:B} also fails. Set $x_3=x_4=\dots=0$. Then $e_3=e_4=e_5=0$, while $e_1$ and $e_2$ remain algebraically independent \EXT{Sym}, and $X_G$ becomes $x_1x_2^4+x_1^4x_2=e_2(e_1^3-3e_1e_2)$. So $c_{(2,2,1)}(G)=-3$.
\end{example}

\begin{example}[net-freeness cannot be omitted]\label{B:ex:net}
Let $G$ be the graph with vertices $p,q,r,x,y,z,x'$ and edges $pq,pr,qr,px,qy,rz,xx'$, that is, a net with one leaf extended by a further vertex. It is connected. It has no induced claw: the neighbourhoods of $p$, $q$, $r$, $x$ are $\{q,r,x\}$, $\{p,r,y\}$, $\{p,q,z\}$, $\{p,x'\}$, and none of them contains three pairwise non-adjacent vertices. The set $\{p,x',y,z\}$ is stable, so $\alpha(G)\ge4$. The only cycle is the triangle $pqr$, so there is no induced $C_4$.
It is not PCA, because its induced subgraph, the net $\netof{p,q,r}{x,y,z}$, is not (Lemma~\ref{B:lem:pca-sub}). To see this, let $I_v$ be arcs of a PCA representation of the net. The arcs $I_x,I_y,I_z$ are pairwise disjoint, so the complement of their union consists of three open arcs, namely one gap $\Gamma_{xy}$ between $I_x$ and $I_y$, one gap $\Gamma_{yz}$ between $I_y$ and $I_z$, and one gap $\Gamma_{xz}$ between $I_x$ and $I_z$. The connected set $I_p$ meets $I_x$ and is disjoint from
$I_y\cup I_z$, so it is contained in $\Gamma_{xz}\cup I_x\cup\Gamma_{xy}$. It does not contain $I_x$, so it does not meet both $\Gamma_{xz}$ and $\Gamma_{xy}$. The connected set $I_q$ meets $I_y$ and is disjoint from $I_x\cup I_z$, so it is contained in $\Gamma_{xy}\cup I_y\cup\Gamma_{yz}$. The connected set $I_r$ meets $I_z$ and is disjoint from $I_x\cup I_y$, so it is contained in $\Gamma_{xz}\cup I_z\cup\Gamma_{yz}$. Now $I_p$ meets $I_q$, and a common point must lie in $\Gamma_{xy}$; and
$I_p$ meets $I_r$, and a common point must lie in $\Gamma_{xz}$. So $I_p$ meets both gaps, a contradiction.

The conclusion of Theorem~\ref{B:thm:B} also fails: $c_{(4,3)}(G)=-2$. To see this, recall the expansion in power sums (\cite[Theorem~2.5]{Stanley95}; it is used in this example only, and in no proof): by inclusion--exclusion over the set $F$ of edges whose ends receive equal colours, $X_G=\sum_{F\subseteq E}(-1)^{|F|}\prod_{K}p_{|K|}$, the product being over the components $K$ of the graph $(V,F)$ and $p_k=\sum_ix_i^k$. Apply the ring homomorphism from the ring of symmetric functions to $\Q[e_3,e_4]$ (with rational coefficients) which fixes $e_3$ and $e_4$ and sends the other $e_i$, $i\ge1$, to $0$; it exists because the $e_i$ are algebraically independent generators of that ring \EXT{Sym}. In degree $7$ the only surviving $e_\lambda$ is $e_4e_3$. Newton's identities, in the form $\sum_{k\ge1}(-1)^{k-1}p_kt^k/k=\log\sum_{k\ge0}e_kt^k$ (the logarithm of $\sum_{k\ge0}e_kt^k=\prod_i(1+x_it)$), become
$\sum_{k\ge1}(-1)^{k-1}p_kt^k/k=\log(1+e_3t^3+e_4t^4)$ after the homomorphism is applied, and we get $p_1,p_2,p_5\mapsto0$, $p_3\mapsto3e_3$, $p_4\mapsto-4e_4$, $p_7\mapsto-7e_3e_4$. So only sets $F$ with $(V,F)$ connected, or with two components of sizes $3$ and $4$, contribute. The connected ones contain the four edges $px,xx',qy,rz$ and at least two edges of the triangle; there is one with $7$ edges and there are three with $6$ edges, contributing $(-1+3)(-7)=-14$. Two components of sizes $3$ and $4$ are possible only as
$\{p,x,x'\}$ and $\{q,r,y,z\}$, with $F=\{px,xx',qr,qy,rz\}$, contributing $(-1)\cdot3\cdot(-4)=12$. The sum is $-2$.
\end{example}

\begin{example}[$\alpha\ge4$ and connectedness cannot be omitted in Theorem~\ref{B:thm:structure}]\label{B:ex:alpha}
Let $H$ be the graph with vertices $w_0,\dots,w_4,h,x$ in which $w_0w_1w_2w_3w_4$ is an induced $C_5$, $h$ is adjacent to $w_0,\dots,w_4$, $x$ is adjacent to $w_0$ and $w_1$, and there are no other edges. It has $12$ edges.
\begin{itemize}
\item \emph{$H$ is connected and has no induced claw.} $N(h)$ induces a $C_5$ and has no stable set with three elements. $N(w_0)=\{w_1,w_4,h,x\}$ is covered by the cliques $\{w_4,h\}$, $\{w_1,x\}$; $N(w_1)=\{w_0,w_2,h,x\}$ is covered by $\{w_2,h\}$, $\{w_0,x\}$; the other neighbourhoods have the form $\{w_{i-1},w_{i+1},h\}$ with $h\sim w_{i-1}$ or are $\{w_0,w_1\}$.
\item \emph{$H$ has no induced net.} A net has $6$ vertices and $6$ edges, so an induced net would arise by deleting a vertex of degree $12-6=6$ from $H$, but the largest degree in $H$ is $5$.
\item \emph{$\alpha(H)=3$.} The set $\{x,w_2,w_4\}$ is stable. A stable set containing $h$ has at most two elements, and a stable set not containing $h$ has at most two elements among the $w_i$, so at most three in total.
\item \emph{$H$ has no induced $C_4$.} In an induced $C_4$ every vertex has two non-adjacent neighbours. So $x$ is in none, because $w_0\sim w_1$. If $h$ were in one, then the opposite vertex would be a non-neighbour of $h$, that is, $x$. And $w_0,\dots,w_4$ induce a $C_5$.
\item \emph{$H$ is not PCA.} Suppose it is, with arcs $I_v$. The arcs of $h,w_2,w_3,w_4$ are disjoint from $I_x$. Identify the complement of $I_x$ with an open interval $(0,\ell)$ of $\R$. The arc $I_{w_0}$ meets $I_x$; it contains neither $I_x$ nor (as $w_0\nadj w_2$) the whole complement of $I_x$, and it is not contained in $I_x$. So $I_{w_0}\setminus I_x$, as a subset of $(0,\ell)$, has the form $(0,a]$ or $[a,\ell)$ with $0<a<\ell$; reversing
the orientation if necessary, we may assume that it is $(0,a]$. The arc $I_{w_1}$ meets $I_x$, contains neither $I_x$ nor (as $w_1\nadj w_3$) the complement of $I_x$, and is not contained in $I_x$. So $I_{w_1}\setminus I_x$ has the form $(0,b]$ or $[b,\ell)$. The first form is impossible: $w_4$ is adjacent to $w_0$ and not to $w_1$, so $b<a$, whereas $w_2$ is adjacent to $w_1$ and not to $w_0$, so $a<b$. So $I_{w_1}\setminus I_x=[b,\ell)$. The
closed interval $I_{w_3}\subset(0,\ell)$ meets neither $I_{w_0}$ nor $I_{w_1}$, so $a<b$ and $I_{w_3}\subset(a,b)$. The closed interval $I_h\subset(0,\ell)$ meets $(0,a]$ and $[b,\ell)$, so it contains $[a,b]\supset I_{w_3}$, contrary to condition (i).
\end{itemize}
So $H$ satisfies all hypotheses of Theorem~\ref{B:thm:structure} except $\alpha\ge4$, and (b) and (c) hold but (a) fails.

Let $2H$ be the disjoint union of two copies of $H$. It has no induced claw and no induced net, because these graphs are connected and $H$ contains neither; $\alpha(2H)=6$; it has no induced $C_4$, because $C_4$ is connected; and it is not PCA by Lemma~\ref{B:lem:pca-sub}. So it satisfies all hypotheses of Theorem~\ref{B:thm:structure} except connectedness, and (b) and (c) hold but (a) fails.
\end{example}

These two graphs show that the dichotomy on which the proof of Theorem~\ref{B:thm:B} rests, namely that $G$ is a proper circular arc graph or has a crossing homogeneous pair of cliques, fails if the hypothesis $\alpha(G)\ge4$ is omitted ($H$) and fails if connectedness is omitted ($2H$). They do not show that the conclusion of Theorem~\ref{B:thm:B} fails, either for the graphs themselves or for their blow-ups. Let $\mu$ be a multiplicity vector on $V(H)$. Two copies $(v,i)$, $(v,j)$ of one vertex are adjacent in $\blow H\mu$ and have the same neighbours among the other vertices. No two adjacent vertices of the claw, and no two adjacent vertices of the net, have the same neighbours among the other vertices of that graph. So an induced claw or net of $\blow H\mu$ contains at most one copy of each vertex of $H$, and the vertices of $H$ whose copies it contains induce a claw or a net in $H$; there is none. A stable set of $\blow H\mu$ also contains at most one copy of each vertex, so $\alpha(\blow H\mu)\le\alpha(H)=3$. Hence $\blow H\mu$ is $e$-positive by Theorem~A. A blow-up of $2H$ is the disjoint union of two blow-ups of $H$, so it is $e$-positive by Lemma~\ref{B:lem:mult}(b).

\section{Proof of the main theorem}
\label{B:sec:assembly}

\begin{lemma}\label{B:lem:mult}
\begin{enumerate}[label=\textup{(\alph*)}]
\item If $G$ is the disjoint union of graphs $G_1$ and $G_2$, then $X_G=X_{G_1}X_{G_2}$.
\item If $G_1$ and $G_2$ are $e$-positive, then so is their disjoint union.
\end{enumerate}
\end{lemma}
\begin{proof}
\Step{1} \emph{(a).} There is no edge between $V(G_1)$ and $V(G_2)$. So $\kappa\mapsto(\kappa|_{V(G_1)},\kappa|_{V(G_2)})$ is a bijection from the proper colourings of $G$ to the pairs of proper colourings of $G_1$ and $G_2$, and the monomial of $\kappa$ is the product of the monomials of its two restrictions.

\Step{2} \emph{(b).} The coefficients $c_\lambda$ are defined through \EXT{Sym}. By definition $e_\lambda=\prod_ie_{\lambda_i}$, so $e_\lambda e_\mu=e_{\lambda\cup\mu}$, where $\lambda\cup\mu$ is the partition whose multiset of parts is the union, with multiplicities, of those of $\lambda$ and $\mu$. So a product of two linear combinations of the $e_\lambda$ with non-negative coefficients is again such a linear combination, and (a) applies.
\end{proof}

\begin{theorem}[Main theorem; Theorem~\ref{F:thm:main}]\label{B:thm:main}
Assume that every proper circular arc graph is $e$-positive \EXT{V}. Then every graph with no induced claw and no induced net is $e$-positive.
\end{theorem}
\begin{proof}
\Step{1} \emph{Components.} Let $G$ be a graph with no induced claw and no induced net. If $G$ has no vertices, then $X_G=1=e_\emptyset$. Otherwise let $G_1,\dots,G_r$ be its connected components. Each $G_i$ is an induced subgraph of $G$, so it has no induced claw and no induced net \hCLAW{} \hNET. By Lemma~\ref{B:lem:mult}(b) and induction on $r$ it suffices to show that each $G_i$ is $e$-positive.

\Step{2} \emph{Components with $\alpha(G_i)\le3$.} Theorem~A states that every graph with no induced claw, no induced net and independence number at most $3$ is $e$-positive. So $G_i$ is $e$-positive. This case does not use \EXT{V}.

\Step{3} \emph{Components with $\alpha(G_i)\ge4$.} $G_i$ is connected, so Theorem~\ref{B:thm:B} with $\mu\equiv1$ shows that $G_i$ is $e$-positive. This case uses \EXT{V}, through Case~1 of the proof of Theorem~\ref{B:thm:B}.

Since $\alpha(G_i)\le3$ or $\alpha(G_i)\ge4$ for every $i$, the proof is complete.
\end{proof}

\part*{Formalization}

\section{The Lean formalization}\label{L:sec:lean}

\makeatletter
\def\Lchar#1#2{\expandafter\gdef\csname u8:\detokenize{#1}\endcsname{\ensuremath{#2}}}
\makeatother
\Lchar{ℕ}{\N}\Lchar{ℚ}{\Q}\Lchar{κ}{\kappa}\Lchar{∑}{\textstyle\sum}\Lchar{∏}{\textstyle\prod}%
\Lchar{∀}{\forall}\Lchar{∃}{\exists}\Lchar{→}{\to}\Lchar{↔}{\leftrightarrow}\Lchar{∧}{\wedge}%
\Lchar{¬}{\neg}\Lchar{≠}{\neq}\Lchar{≤}{\le}\Lchar{∈}{\in}

The conclusion of Theorem~\ref{F:thm:main} has also been proved in the proof assistant Lean~4 \cite{Lean4}, on top of the
library Mathlib \cite{Mathlib}. In that proof the external input \EXT{V} is not a hypothesis: it is supplied by
Vailaya's own Lean formalization \cite{Vailaya26}, which is imported. This section says what the formal statement is and how
the development is built; Appendix~\ref{L:sec:appendix} gives the details of how it was checked and of where the formal proof differs from Parts~A and~B.

\subsection{The formal statement}\label{L:sec:statement}

The definitions are in \texttt{TheoremA/TheoremA/Statement.lean}; file names are those of the accompanying archive (Section~\ref{L:sec:summary}). The following is copied from that file, without
comments, without the line that makes classical logic available for the \texttt{if}, and without the definitions \texttt{arcLift} and \texttt{IsPCA} and two instance declarations, which do not occur in the statement of \texttt{fhm}.
{\small
\begin{verbatim}
def chromSym {V : Type*} [Fintype V] [DecidableEq V] (N : ℕ) (G : SimpleGraph V) :
    MvPolynomial (Fin N) ℚ :=
  ∑ κ : V → Fin N, if ∀ u v, G.Adj u v → κ u ≠ κ v then ∏ v, X (κ v) else 0

def EPositive {V : Type*} [Fintype V] [DecidableEq V] (G : SimpleGraph V) : Prop :=
  ∃ P : MvPolynomial ℕ ℚ, (∀ d, 0 ≤ P.coeff d) ∧
    ∀ N, aeval (fun j : ℕ => esymm (Fin N) ℚ (j + 1)) P = chromSym N G

def claw : SimpleGraph (Fin 4) :=
  SimpleGraph.fromRel fun i j => (i, j) ∈ [((0 : Fin 4), (1 : Fin 4)), (0, 2), (0, 3)]

def net : SimpleGraph (Fin 6) :=
  SimpleGraph.fromRel fun i j =>
    (i, j) ∈ [((0 : Fin 6), (1 : Fin 6)), (1, 2), (0, 2), (0, 3), (1, 4), (2, 5)]

def HasInduced {W V : Type*} (H : SimpleGraph W) (G : SimpleGraph V) : Prop :=
  ∃ f : W → V, Function.Injective f ∧ ∀ i j, H.Adj i j ↔ G.Adj (f i) (f j)

def ClawFree {V : Type*} (G : SimpleGraph V) : Prop := ¬HasInduced claw G
def NetFree {V : Type*} (G : SimpleGraph V) : Prop := ¬HasInduced net G
\end{verbatim}
}
\noindent The final theorem, in \texttt{FHM/final/FHMFinal.lean}, is
{\small
\begin{verbatim}
theorem fhm (V : Type) [Fintype V] [DecidableEq V] (G : SimpleGraph V)
    (hc : ClawFree G) (hn : NetFree G) : EPositive G
\end{verbatim}
}
\noindent Its full name is \texttt{FHM.fhm}. In ordinary language:
\begin{itemize}[itemsep=1pt,topsep=3pt]
\item \texttt{chromSym N G} is the polynomial $X_G(x_1,\dots,x_N)=\sum_\kappa\prod_vx_{\kappa(v)}$ over $\Q$, summed over
the proper colourings of $G$ with $N$ colours. The colours are numbered from $0$, which is only a relabelling.
\item \texttt{EPositive G} says that there is \emph{one} polynomial $P\in\Q[y_0,y_1,\dots]$ with non-negative
coefficients such that for \emph{every} $N\ge0$ the substitution $y_j=e_{j+1}(x_1,\dots,x_N)$ turns $P$ into
$X_G(x_1,\dots,x_N)$.
\item \texttt{fromRel} makes a relation symmetric and removes loops, so \texttt{claw} has the edges $01,02,03$ and
\texttt{net} is the triangle $012$ with the pendant edges $03,14,25$.
\item \texttt{HasInduced H G} says that there is an injective map from the vertices of $H$ to those of $G$ which
preserves adjacency and non-adjacency, that is, that $H$ is isomorphic to $G[S]$ for some $S$.
\item \texttt{fhm}: every finite simple graph with no induced claw and no induced net satisfies \texttt{EPositive}. No
other hypothesis (connectedness, independence number, non-emptiness) occurs.
\end{itemize}

\paragraph{Equivalence with Definition~\ref{F:def:epos}.}
Lemma~\ref{F:lem:bridge} proves that \texttt{EPositive} implies $e$-positivity. The reason is that $P$ is fixed before
$N$: if $N\ge|V|$ is larger than every index $j+1$ with $y_j$ in $P$, then $e_1,\dots,e_N$ are algebraically independent,
so $P$ must be the polynomial obtained from $\sum_\lambda c_\lambda(G)e_\lambda$ by writing $y_{j}$ for $e_{j+1}$.
Conversely, if all $c_\lambda(G)\ge0$, that polynomial is a valid $P$. Both directions have been proved in Lean as well, in
two files of the directory \texttt{audit/} of the archive (see Appendix~\ref{L:sec:audit}). There $X_G$ and $e_\lambda$ are formal power series in
infinitely many variables (\texttt{Check5.XG}, \texttt{Check5.eInf}, \texttt{Check5.eLam}), and
\texttt{Check5.IsExpansion G c} says $X_G=\sum_\lambda c_\lambda e_\lambda$, the sum being over the partitions of $|V|$.
The theorem \texttt{Check5.bridge} (\texttt{audit/Bridge5.lean}) states that \texttt{EPositive G} implies that such a family $c$
exists, is unique, and has all $c_\lambda\ge0$; \texttt{AuditFHM.epositive\_iff} (\texttt{audit/FinalStatement.lean}) states that
\texttt{EPositive G} holds if and only if a non-negative expansion exists.

\paragraph{Other forms of the statement.}
The vertex type in \texttt{fhm} ranges over \texttt{Type}, the lowest universe of Lean. This excludes no finite graph up to
isomorphism, since a graph with $n$ vertices is isomorphic to one on \texttt{Fin n}, and \texttt{chromSym} is invariant
under isomorphism (\texttt{AuditFHM.chromSym\_iso}). Three further forms are derived from \texttt{fhm} in \texttt{audit/FinalStatement.lean}:
\texttt{fhm\_unfolded}, with every definition of the project written out; \texttt{fhm\_textbook},
{\small
\begin{verbatim}
theorem fhm_textbook {V : Type*} [Fintype V] (G : SimpleGraph V)
    (h1 : ¬(completeBipartiteGraph (Fin 1) (Fin 3)).IsIndContained G)
    (h2 : ¬net.IsIndContained G) :
    (∃! c, IsExpansion G c) ∧ ∀ c, IsExpansion G c → ∀ l, 0 ≤ c l
\end{verbatim}
}
\noindent for a finite vertex type in any universe, with Mathlib's $K_{1,3}$ and Mathlib's induced containment; and
\texttt{fhm\_manuscript}, where the hypotheses read ``no $G[S]$ is isomorphic to the claw (the net)'', as in
Definition~\ref{F:def:clawnet}.

\subsection{Structure, and what is not ours}\label{L:sec:structure}

There are three Lake projects, named here by their directories in the archive.
\begin{enumerate}[itemsep=1pt,topsep=3pt]
\item \texttt{TheoremA}: the definitions above and Theorem~A, \texttt{FHM.theoremA}; 18 modules, 5{,}010 lines, of which
five modules (1{,}208 lines) with finite case checks are generated by a script (\path{TheoremA/gen/gen_finite.py}). The script need not be trusted, because its
output is checked like any other Lean source.
\item \texttt{FHM}: Theorem~B and the assembly; 22 modules, 3{,}803 lines. Fourteen component statements are proved in
separate files and combined to \texttt{FHM.conditionalMain}, which says: if every graph satisfying \texttt{IsPCA} is
\texttt{EPositive}, then every finite graph with no induced claw and no induced net is \texttt{EPositive}. This is the formal
counterpart of Theorem~\ref{F:thm:main}, and it uses no theorem of the library in item~3 and imports none of its files.
\item \texttt{FHM/final}: one file of 59 lines, which combines \texttt{FHM.conditionalMain} with the third-party library
\texttt{ProperCircularArc} and proves \texttt{FHM.fhm}.
\end{enumerate}
The line counts leave out the short files that only import modules or print axioms. The archive contains in addition the directory
\texttt{audit/} with three files, \texttt{Bridge5.lean}, \texttt{DefTests.lean} and \texttt{FinalStatement.lean} (614 lines), which prove the forms of the statement given in Section~\ref{L:sec:statement}; \texttt{FHM.fhm} does not depend on them, and they are compiled separately. All three projects use Lean~4.34.0
and the same commit of Mathlib:
\begin{center}\path{5ed2965256430c3649e86755f9576b54eca72435}.\end{center}

The library \texttt{ProperCircularArc} (35 modules and a root file that imports them, directly or indirectly, 10{,}479 lines in all) is Vailaya's formalization accompanying
\cite{Vailaya26}. We use the repository \path{github.com/goombamaui/ProperCircularArcGraphs} at the commit
\begin{center}\texttt{9c0f9ab3b479150f811577d9d851c03d122e938f}.\end{center} We did not write it and have not audited it line by line; it is compiled from source
and its proofs are checked by the kernel like ours. One theorem of it is used,
\path{ProperCircularArc.pca_graph_epositive_infinite}: if $G$ is a proper circular arc graph in the sense of the library,
then an explicit polynomial has non-negative coefficients and specializes to $X_G(x_1,\dots,x_N)$ for every $N$. Two short
lemmas connect it with our definitions. \texttt{chromSym\_eq\_lib} proves that the two definitions of
$X_G(x_1,\dots,x_N)$ agree. \texttt{isPCA\_to\_lib} proves that our \texttt{IsPCA} implies the library's: both ask for real
numbers $s_v$ and $0\le\ell_v<1$ such that no closed arc $[s_v,s_v+\ell_v]$ of $\R/\Z$ contains another and distinct
vertices are adjacent exactly when their arcs meet; the library stores the data in a structure, ours is an existential
statement. The definitions \texttt{chromSym} and \texttt{IsPCA} are copied from the file \path{comparator/Challenge.lean} of Vailaya's repository, \texttt{EPositive} is the conclusion of the theorem \texttt{pca\_epositive} stated in that file (Remark~\ref{F:rem:formal}), and the proofs of the two lemmas follow its file \path{comparator/Solution.lean}. That \texttt{IsPCA} is equivalent to Definition~\ref{F:def:pca} was proved in Lean separately; that proof is not part of the archive.

\subsection{Checks, and differences from the text}\label{L:sec:summary}

The development compiles with no \texttt{sorry}, no added axiom and no \texttt{native\_decide}. The Lean sources are in the accompanying archive, which is publicly available at
\href{https://doi.org/10.5281/zenodo.25544627}{\nolinkurl{10.5281/zenodo.25544627}} under the Apache~2.0 license. They are built with the following versions:
\begin{center}
\begin{tabular}{@{}ll@{}}
Lean toolchain & 4.34.0\\
Mathlib, commit & \texttt{5ed2965256430c3649e86755f9576b54eca72435}\\
\texttt{ProperCircularArc}, commit & \texttt{9c0f9ab3b479150f811577d9d851c03d122e938f}
\end{tabular}
\end{center}
The checks described in this section and in Appendix~\ref{L:sec:audit} were made on 22~December 2026, on these sources before they were arranged as the archive. The directory layout was different then, and the \texttt{.lean} files were the same as in the archive except for one comment in \path{FHM/FHM/B/Components.lean}. The procedure in the archive, and what its documentation states about it, is described in Appendix~\ref{L:sec:audit}.
For these sources the command
\texttt{\#print axioms FHM.fhm} printed
\begin{center}\texttt{'FHM.fhm' depends on axioms: [propext, Classical.choice, Quot.sound]}\end{center}
in the build on the second machine; the builds on the first machine, made earlier from the same \texttt{.lean} files, printed the same line. An export of
\texttt{FHM.fhm} with everything it depends on was accepted by nanoda, an independent implementation of Lean's kernel
(31{,}931 declarations), and the build was repeated from a fresh checkout on a second machine. Appendix~\ref{L:sec:audit} describes these checks, their negative controls and their limits.

The formal proof is not a line-by-line formalization of Parts~A and~B. It proves Theorems~A and~B and the main theorem with
the same strategy, but a number of steps are carried out differently, and some statements of the text have no formal
counterpart. Appendix~\ref{L:sec:departures} lists the known differences.

\subsection{What the formalization establishes}\label{L:sec:scope}

A kernel checks that a proof proves a given formal statement. It does not check that the formal statement is the intended
one. For \texttt{FHM.fhm} this has to be judged by reading a short list of definitions: \texttt{chromSym}, \texttt{EPositive},
\texttt{claw}, \texttt{net}, \texttt{HasInduced}, \texttt{ClawFree} and \texttt{NetFree}, all displayed above, together with
the Mathlib notions they use (simple graphs, \texttt{fromRel}, finite types, polynomials and their coefficients,
\texttt{aeval}, \texttt{esymm}, finite sums and products). The definition of proper circular arc graphs is not on this list,
because it does not occur in the statement of \texttt{FHM.fhm}. What must be trusted for the proof is a kernel, the three axioms and the
programs that run them.

The formal proof does not certify each sentence of Parts~A and~B, by Appendix~\ref{L:sec:departures}. The
two results also differ in their hypotheses. In the text, Theorems~\ref{F:thm:B} and~\ref{F:thm:main} are conditional on
\EXT{V}, which rests on a preprint whose written proof we have not verified. In Lean the corresponding conditional statement is
\texttt{FHM.conditionalMain}, and \texttt{FHM.fhm} has no such hypothesis; its proof depends instead on the
imported formal proof of Vailaya's theorem, which is not our work.

\appendix

\section{Details of the formal verification}\label{L:sec:appendix}

This appendix supplements Section~\ref{L:sec:lean}.

\subsection{How it was checked}\label{L:sec:audit}

\begin{itemize}[itemsep=2pt,topsep=3pt]
\item \emph{Builds.} \texttt{FHM} was built from a clean copy of the sources twice, the second time in a separate audit of the development, called the build audit below (8{,}965 build jobs each). The build audit also built \texttt{FHM/final}
(9{,}003 jobs), with the third-party library compiled from a fresh clone at the pinned commit. The SHA-256 sums of the 55
source and configuration files that were audited equal those of the sources from which the archive was later prepared. A search of the sources found no
\texttt{sorry}, no added axiom, no \texttt{native\_decide} and no other device that bypasses the kernel.
\item \emph{Axioms.} \texttt{\#print axioms FHM.fhm} lists \texttt{propext}, \texttt{Classical.choice} and
\texttt{Quot.sound}, the standard axioms of Lean and Mathlib.
\item \emph{A second kernel.} The checker nanoda, an independent implementation of Lean's kernel, accepted an export of
\texttt{FHM.fhm} with everything it depends on, including the parts of Mathlib and of the third-party library that are
used: ``Checked 31931 declarations with no errors''. It was set to reject any axiom other than the three above. A second
export, with the forms of Section~\ref{L:sec:statement} and their dependencies, also passed (55{,}089 declarations).
\item \emph{Replay.} The tool \texttt{leanchecker}, which passes compiled declarations to Lean's own kernel again, succeeded
on 77 files: the 76 modules that contain declarations (18 of \texttt{TheoremA}, 22 of \texttt{FHM}, 35 of the third-party library, and \texttt{FHMFinal}), and the root file of the third-party library, which contains only imports. The root files \texttt{TheoremA} and \texttt{FHM} of our two projects, which also contain only imports, are not among the 77. The three files named \texttt{Audit.lean}, which print axioms, are not among them either, and neither are the three files of \texttt{audit/}. It was not run on Mathlib. The figure 77 describes this run of 22~December 2026, made before the archive was prepared. In the procedure of the archive, \texttt{leanchecker} is run on 79 modules: the same 76 modules and the three modules of \texttt{audit/}; none of the three import-only root files is passed to it. The documentation of the archive gives ``79 modules ok, 0 failed'' as the expected result of this step, and a measured running time for it.
\item \emph{Negative controls.} With one component proof replaced by \texttt{sorry}, the axiom list shows \texttt{sorryAx}
and nanoda refuses the export. With the edge $25$ deleted from \texttt{net}, the proof no longer compiles (two auxiliary lemmas about the net fail first and had to be adapted before the failure of the proof itself was seen), and the modified statement is proved false (\texttt{weak\_net\_false}): the net itself is claw-free, does not contain the modified graph as an induced subgraph, and is not $e$-positive. The modified hypothesis is not a weakening of the original one. The net and the modified graph are non-isomorphic graphs on six vertices, so neither contains the other as an induced subgraph, and the two hypotheses are incomparable. If either hypothesis of \texttt{fhm} is dropped, the resulting statement is refuted in Lean
(\texttt{hyps\_used}), because the claw and the net are proved not to be \texttt{EPositive}. A further control, in which the injectivity condition was removed from \texttt{HasInduced}, was void: its log shows only syntax errors, so it tested nothing.
\item \emph{A limit of the axiom list.} A false proof of \texttt{False} was stored with the kernel check switched off. The
command \texttt{\#print axioms} then reports no axioms at all, according to the report of the build audit (this output was not logged), while nanoda rejects the export (logged). So the output of
\texttt{\#print axioms} alone is not sufficient evidence, and the result of the second kernel is the one to rely on.
\item \emph{An audit of the statement.} A separate document examines the definitions
and the statement, not the proof. It finds the unfolded statement to be the full conjecture and gives the verdict
``faithful with caveats''. The main caveat was that it had not been given the files defining \texttt{IsExpansion} and the
two test graphs \texttt{C8} and \texttt{P7}. These were then located and inspected: \texttt{IsExpansion} is as described
in Section~\ref{L:sec:statement}; \texttt{C8} and \texttt{P7} are defined in \texttt{audit/DefTests.lean} by their lists of edges, and they were proved to be the cycle $0,1,\dots,7$ and the path $0,1,\dots,6$ in a separate file, which is not in the archive. The $e$-expansions
that this document states for the claw, the net, $P_7$ and $C_8$ were recomputed exactly by a different method and agree.
\end{itemize}

\paragraph{Limits.}
All checks listed here, except the audit of the statement, which was carried out separately, were made on one day (22~December 2026), on one machine apart from the build described in the next paragraph. The figures in the documentation of the archive do not come from these checks. The procedure of the archive does not include nanoda or the negative controls; of the latter, only the theorems \texttt{weak\_net\_false} and \texttt{hyps\_used} are in the archive. The run of nanoda on \texttt{FHM.fhm} was made once, in the build audit. The later statements about \texttt{IsExpansion}, \texttt{C8} and \texttt{P7} were checked by Lean's own kernel only. Mathlib and the packages
it depends on were used in compiled form and not recompiled, with one exception: ten Mathlib modules that define notions
occurring in the statement were compiled again from source, and the results were identical byte for byte. The Mathlib
\emph{proofs} on which \texttt{fhm} depends were re-checked by nanoda. The authenticity of the Lean, nanoda and exporter
binaries was not checked, nor was the source code of these programs audited.

\paragraph{A build on a second machine.}
A workflow repeats the build from a fresh checkout on a machine
hosted by GitHub. The archive contains it as \path{.github/workflows/lean.yml}, adapted to the directory layout of the archive and with additional steps for \texttt{audit/}; the two runs described in this paragraph were made with the earlier version, on the sources before they were arranged as the archive, and their figures describe those runs. It installs the pinned toolchain, fetches Mathlib and the third-party library at the pinned commits
(Mathlib in compiled form), builds the three projects, prints the axioms of \texttt{FHM.fhm} and fails unless they are exactly
the three standard ones, and runs \texttt{leanchecker} on compiled modules of the four code bases; which modules these were in each run is said below.
It was run twice on 22~December 2026. In the first run the three builds and the axiom check succeeded, and the run then
ended with a failure: the machine was shut down while \texttt{leanchecker} was processing the root file \texttt{TheoremA}, which contains only two import lines; this is inferred: the workflow builds a sorted list in which that file comes first, and the log reports no module before the shutdown.
The same call also exhausted the memory of our own machine; that output was not saved. The list of that run had 79 files: the 76 modules with declarations and the three import-only root files \texttt{TheoremA}, \texttt{FHM} and \texttt{ProperCircularArc}. (These are not the 79 modules of the archive's procedure, in which the three further modules are those of \texttt{audit/}.) The workflow was changed to check that these three files contain only imports and to
pass the remaining 76 modules to \texttt{leanchecker}. These are the same 76 modules as in the replay on the first machine, which in addition covered the root file of the third-party library. The second run succeeded in all steps: three builds
(8{,}943, 8{,}965 and 9{,}003 jobs), the expected axiom list, and 76 modules accepted by \texttt{leanchecker}. This run did not use nanoda.
It was not started or evaluated by a second party, so it is a build on a second machine and not an independent check.

\subsection{Where the formal proof departs from the text}\label{L:sec:departures}

The formal proof is not a line-by-line formalization of Parts~A and~B. It proves Theorems~A and~B and the main theorem with the same strategy,
but a number of steps are different, and some statements of the text have no formal counterpart. The formal proof of
Theorem~A follows an earlier internal write-up on which Part~A is based. The known differences are these.

{\small
\setlength{\tabcolsep}{4pt}
\begin{longtable}{@{}>{\raggedright\arraybackslash}p{2.5cm}>{\raggedright\arraybackslash}p{5.9cm}>{\raggedright\arraybackslash}p{6.7cm}@{}}
\toprule
item & text & formal proof\\
\midrule
\endhead
\bottomrule
\endfoot
Heaps (Section~\ref{A:sec:heaps}) & acyclic orientations with a unique sink; a general formula for $-\log\mathcal J$ & functions
assigning a level to each piece; only the square-zero form of the identity that is needed, without the logarithm\\\addlinespace
$i_3\le s_3^2$ (Lemma~\ref{A:lem:i3}) & comparison of coefficients in a table with five types & a finite search over adjacency
patterns on six vertices, evaluated by the kernel; it does not use claw-freeness\\\addlinespace
Big pieces (Definition~\ref{A:def:Mheap}) & as many copies of a $6$-set as the coefficient says & one piece for each $6$-tuple of vertices,
with a non-negative rational weight\\\addlinespace
Weighted insertion (Section~\ref{A:sec:insertion}) & weights of whole insertion paths, bounded below by Lemma~\ref{A:lem:out} and above by a random removal
process (Lemma~\ref{A:lem:in}) & one insertion at a time: an inequality from $(b,d)$ to $(b+1,d+1)$, in which the weight of a
state is divided equally among its peelable pairs, is iterated\\\addlinespace
Averaging (Theorem~\ref{B:thm:avg}) & count of $j$-matchings; weights indexed by sizes $k$ & a sum over all permutations of $B$; weights indexed by
subsets of $A$. Steps~1--3 of the text are not formalized\\\addlinespace
Blow-ups of PCA graphs (Lemmas~\ref{B:lem:pca-sub}, \ref{B:lem:pca-blow}) & delete vertices, then add one twin at a time; small shifts exist by
compactness & a blow-up is given by a map $W\to V$; all copies are placed at once, with an explicit distance bound; deletion needs no
separate step\\\addlinespace
$C_4$ lemma (Lemma~\ref{B:lem:C4}) & a full alternative (I)/(II) & the alternative is not formalized as stated, in particular not
$\alpha(G)=4$ in type~II; only the parts used later are proved, and one incidence count replaces the cases of Step~6\\\addlinespace
Forced closure (Lemma~\ref{B:lem:closure}) & the graphs of incomparable pairs on $A$ and on $B$ are connected & every division
of $A$, or of $B$, into two non-empty parts is crossed by an incomparable pair\\\addlinespace
Linking graph (Lemma~\ref{B:lem:linking}) & ``connected with all degrees at most $2$, so a path or a cycle'' is stated without proof & proved, from a
path with the largest number of vertices\\\addlinespace
Arc model (proof of Proposition~\ref{B:prop:arc}) & $\varepsilon_i=(i-f(i))/(n+1)$ with an auxiliary function $f$; each class is sorted by a
total preorder & $\varepsilon_i=(i-R(i)+n)/(n+1)$, without $f$; each class is sorted by a count of neighbours, so transitivity is
not used\\\addlinespace
Structure theorem (Theorem~\ref{B:thm:structure}) & three equivalent conditions & only (b)$\Rightarrow$(a), the implication
used for Theorem~B\\\addlinespace
Reduction (Lemma~\ref{B:lem:reduction}) & $\alpha(G')=\alpha(G)$, by four cases & only that independence number at least $4$ is inherited, by one
uniform replacement\\\addlinespace
\end{longtable}
}

In two places an earlier draft of the text contained a faulty sentence, which has been corrected. The formal proof was written before the correction, and neither sentence has a counterpart in it.
\begin{itemize}[itemsep=1pt,topsep=3pt]
\item \emph{Lemma~\ref{B:lem:reduction}, Step~5.} The earlier draft said that the collapsing map $\theta$ sends walks to walks.
The formal proof uses the same map (\texttt{coll}) but not that sentence: \texttt{coll\_adj} states that adjacent vertices
have equal or adjacent images, and \texttt{redSet\_connected} deduces by induction along a walk of $G$ that the images of
connected vertices are connected in $G'$, with a separate case for equal images. This agrees with the repaired text.
\item \emph{Lemma~\ref{A:lem:in}, Step~1.} The earlier draft contained an inaccurate and unused remark on the states
reached by the removal process. The formal proof has no removal process and no such remark; its inequality
\texttt{step\_ineq} concerns a single insertion.
\end{itemize}


\section*{Use of AI systems}\label{U:sec:ai}

Some of the proofs, the Lean formalization and the computations in this paper
were developed using Anthropic's Claude and OpenAI's ChatGPT, under the
direction of the authors, who take responsibility for the contents of
the paper.

\end{document}